\documentclass[11pt,reqno]{amsart}
\usepackage[a4paper,margin=28mm]{geometry}
\usepackage[T1]{fontenc}
\usepackage{amsmath,amssymb,amsthm,mathtools}
\usepackage{mathrsfs,microtype}
\usepackage[colorlinks=true,linkcolor=blue,citecolor=blue,urlcolor=blue]{hyperref}
\hypersetup{
  pdftitle={Cyclic and pericyclic coefficients: from local F1-points to Fontaine theory and topological cyclic homology},
  pdfauthor={Alain Connes and Caterina Consani}
}
\newcommand{\Fone}{\mathbb F_1}
\newcommand{\Pt}{{\rm Pts}}
 
\newcommand{\spz}{\Spec\Z}
\newcommand{\spzf}{(\Spec\Z)_{\mathbb{F}_{1}}}
\newcommand{\Sph}{\mathbb S}
\newcommand{\T}{\mathbb T}
\newcommand{\Z}{\mathbb Z}
\newcommand{\Q}{\mathbb Q}
\newcommand{\OC}{\mathcal O_C}
\newcommand{\OF}{\mathcal O_F}
\newcommand{\Ainf}{A_{\mathrm{inf}}}
\newcommand{\Sp}{\mathrm{Sp}}
\newcommand{\CAlg}{\mathrm{CAlg}}
\newcommand{\Fun}{\mathrm{Fun}}
\newcommand{\THH}{\mathrm{THH}}
\newcommand{\TCm}{\mathrm{TC}^{-}}
\newcommand{\TP}{\mathrm{TP}}
\newcommand{\op}{\mathrm{op}}
\newcommand{\cy}{\mathrm{cy}}
\newcommand{\cL}{\mathscr L_\Lambda}
\newcommand{\Ac}{A^{\mathrm{cyc}}}
\DeclareMathOperator{\Spec}{Spec}
\DeclareMathOperator{\Proj}{Proj}
\DeclareMathOperator{\im}{im}

\newcommand{\R}{\mathbb R}
\newcommand{\Fin}{\mathrm{Fin}_*}
\newcommand{\GSet}{\Gamma\text{-}\mathrm{Set}}
\newcommand{\GSp}{\Gamma\text{-}\mathrm{Space}}
\newcommand{\spfun}{\operatorname{sp}}
\newcommand{\HG}{H_{\Gamma}}
\DeclareMathOperator{\Nat}{Nat}
\DeclareMathOperator{\Map}{Map}
\DeclareMathOperator{\Hom}{Hom}
\newcommand{\N}{\mathbb N^{\times}}
\newcommand{\F}{\mathcal F}
\newcommand{\cS}{\mathscr S}
\newcommand{\cC}{\mathscr C}
\newcommand{\cE}{\mathscr E}
\newcommand{\cJ}{\mathscr J}
\newcommand{\cK}{\mathscr K}
\newcommand{\cQ}{\mathscr Q}
\newcommand{\cO}{\mathscr O}
\newcommand{\cX}{\mathscr X}
\newcommand{\cP}{\mathscr P}
\newcommand{\M}{\mathcal M}
\newcommand{\TC}{\mathrm{TC}}
\newcommand{\id}{\mathrm{id}}
\newcommand{\can}{\mathrm{can}}
\newcommand{\epi}{\widetilde\Lambda}
\newcommand{\para}{\Lambda_\infty}
\newcommand{\RF}{\mathcal{RF}}
\newcommand{\SRF}{S'\mathcal{RF}}
\newcommand{\Cyc}{\mathrm{CycSp}}
\newcommand{\Cycgen}{\mathrm{CycSp}^{\mathrm{gen}}}
\newcommand{\Sus}{\Sigma^\infty_+}
\DeclareMathOperator{\map}{map}
\DeclareMathOperator{\Mod}{Mod}
\DeclareMathOperator{\Fr}{Fr}
\theoremstyle{plain}

\newtheorem{theorem}{Theorem}[section]
\newtheorem{lemma}[theorem]{Lemma}
\newtheorem{proposition}[theorem]{Proposition}
\newtheorem{corollary}[theorem]{Corollary}
\theoremstyle{definition}
\newtheorem{definition}[theorem]{Definition}
\newtheorem*{remarkx}{Remark}
\newtheoremstyle{italicremark}
  {12pt plus 2pt minus 2pt} 
  {12pt plus 2pt minus 2pt} 
  {\itshape}               
  {}                       
  {\normalfont\bfseries}   
  {.}                      
  { }                      
  {}

\theoremstyle{italicremark}
\newtheorem{remark}[theorem]{Remark}
\numberwithin{equation}{section}

\title[Cyclic and pericyclic coefficients]
{Cyclic and pericyclic coefficients: from local $\Fone$-points to Fontaine theory and topological cyclic homology}
\author{Alain Connes}
\author{Caterina Consani}

\begin{document}
\begin{abstract}
We relate the perfectoid-valued \emph{local points} of the combinatorial
$\Fone$-structure on $\Spec\Z$ to Fontaine's ring $A_{\mathrm{inf}}$, through
its known description in cyclic theory. To a ring spectrum $A$ we attach a
cyclic coefficient, a diagram of spectra on the cyclic category whose derived
sections are negative topological cyclic homology $\TCm(A)$. For the valuation
ring $\mathcal O_C$ of an algebraically closed perfectoid field $C$ of
characteristic zero and residue characteristic $p$, the completed sections give
$A_{\mathrm{inf}}$ in degree zero, with its specialization map, and the
cyclotomic structure of topological Hochschild homology supplies its Witt
Frobenius. The stalk at $p$ of the structure sheaf over $\Fone$, with scalars
extended to $\mathcal O_C$, is again perfectoid after completion. The
characters of the nontrivial local points then act by evaluation of Witt
vectors, and they send a single explicit element $\eta$ to the distinguished
elements which define the corresponding marked untilts. Through the classical
Fargues--Fontaine construction, the Frobenius orbits of the ideals so obtained
are the closed points of the curve, and its completed local rings are given by
the powers of the images of $\eta$.

In the second part we show that the passage from $\TCm$ to topological cyclic
homology $\TC$ is the passage from the cyclic category to the discrete
pericyclic category $\Pi$. For every connective associative ring spectrum $A$,
we construct a pericyclic coefficient with values the genuine fixed points of
$\THH(A)$ under the finite cyclic groups. Its restriction to the cyclic
category is the cyclic coefficient, its derived sections over $\Pi$ are
naturally equivalent to $\TC(A)$, and restriction to the cyclic direction is
the canonical map $\TC(A)\to\TCm(A)$. More generally, for an arbitrary genuine
cyclotomic spectrum, the sections over $\Pi$ compute the mapping spectrum from
the genuine cyclotomic sphere, without completion or a boundedness hypothesis.
For the stalk at $p$, with scalars extended to $\mathcal O_C$, the map which a
character induces on degree-zero $p$-completed cyclic sections determines the
character, whereas on degree-zero $p$-completed sections over $\Pi$ every
character induces the identity of $\Z_p$.
\end{abstract}
\maketitle

\section{Introduction}\label{sec:introduction}

Seventy years have passed since J.~Tits, at the colloquium on algebra
held in Brussels in December 1956, introduced the idea of a ``field of
characteristic one'' \cite{Tits}. His starting point was the study of
the geometries associated with Chevalley groups. Over this hypothetical
algebraic structure, a projective space of dimension $n$ consists of
$n+1$ points, with all subsets playing the role of linear varieties
and all permutations of the points acting as projectivities.
More generally, the geometry associated with a Chevalley group over
the finite field $\mathbb F_q$ admits, at $q=1$, a combinatorial
counterpart governed by its Weyl group. Remarkably, the proceedings
of the very same colloquium also contain the paper \cite{Krasner}
in which M.~Krasner developed the notion of hyperfield, to which
we shall return in Section~\ref{sec:statement}.

The search for the algebraic and geometric frameworks embodying Tits'
combinatorial insight, now commonly associated with the symbol $\Fone$,
began much later and has since developed in a variety of directions. Early on, M.~Kapranov and A.~Smirnov
related it to the reciprocity laws for number fields \cite{KapranovSmirnov}, and
Y.~Manin gave it an arithmetic and motivic direction \cite{Manin}. Among the theories which have been proposed since then, we just mention
\cite{Soule,Deitmar,Haran,TV}; we refer to
\cite{LPL} for an overview of the developments known in 2009 and of their relations.
Without trying to survey this intricate landscape of conceptions of $\Fone$, we aim to explain the choice of structure on which this
 paper is based and the geometric possibilities it opens up.

A widely used formulation of $\Fone$-geometry takes commutative monoids
as its starting point, retaining from a ring its multiplicative structure.
In our work, the basic objects are Segal's $\Gamma$-rings \cite{CC1},
namely $\Gamma$-sets endowed with an associative and unital multiplication
for the smash product, whose definition
we recall below.
This framework encompasses both monoids and rings in a faithful manner:
the categories of commutative pointed monoids and of commutative rings
embed as full subcategories of the category of $\Gamma$-rings
\cite{CC1,CC9}. 
What plays a key role for us is a further
property of $\Gamma$-rings.
The analogue of the Dold--Kan correspondence, whereby one passes to
simplicial objects to develop homological algebra, leads naturally
to the theory of ring spectra. In this passage, the base $\Fone$
gives way to the sphere spectrum, making the powerful tools of stable
homotopy theory, and in particular topological cyclic homology,
available for the study of absolute geometry.

A theory of analytic spaces over $\Fone$ and its relation to the
Fargues--Fontaine curve were proposed  by
F.~Bambozzi, O.~Ben-Bassat, and K.~Kremnizer. In \cite{BBK} these authors develop an analytic
geometry over $\Fone$ based on sets endowed with norms, and 
obtain the Fargues--Fontaine curves of certain
perfectoid fields of characteristic $p$ by base change to $\Q_p$ from
analytic stacks defined over $\Fone$ \cite[Theorem 6.18]{BBK}. For one of
these fields, the completed perfection of $\mathbb F_p((t))$, the
construction starts from the group $\Z[1/p]$ endowed with a
family of norms. Its submonoid $\Z[1/p]_{\ge0}$, which appears in
\cite[Corollary 6.6]{BBK}, is also the one which determines the stalk at $p$ of the
structure sheaf over $\Fone$ on $\Spec\Z$ defined in \cite{CC4} and used in this paper.
However, these two approaches (\cite{BBK} and ours) differ in a substantial manner. For instance, in \cite{CC4} the perfectoid field is the tilt of an
algebraically closed field of mixed characteristic, and the closed points of
its curve are obtained from the points of a geometric object over $\Fone$. In the
present paper these points are related to Fontaine's ring $\Ainf$ through
its known description in cyclic theory. 

The combinatorial $\Fone$-structure $\spzf$ on $\Spec\Z$
defined in \cite{CC4} describes the closed points of the
Fargues--Fontaine curve through perfectoid-valued \emph{local
points}. The purpose of Part~I in this paper is to show that this description, and the
description of Fontaine's ring $\Ainf$ by cyclic theory, are related by the
functoriality of that theory: the characters which define the local points
induce maps of cyclic coefficients, and on degree-zero completed derived
sections these maps are evaluations of Witt vectors
(Theorem~\ref{thm:intro}).

The cyclic description of Fontaine's period rings is already
explained in  \cite[Sections 3--4]{Hesselholt22},
building on \cite{BMS,NS,FF} and the crystalline Chern character of \cite{AMMN}. It includes the identification
of degree-zero $p$-completed negative topological cyclic homology with
$A_{\mathrm{inf}}$, Fontaine's specialization map, and the graded
perfectoid calculation. It also obtains the filtered field
$B_{\mathrm{dR}}$ by Bott inversion and Nygaard completion, and the
ring $B_e$ of an affine complement from topological cyclic homology;
the crystalline Chern character gives the map
$B_e\to B_{\mathrm{dR}}$. 

The formula for the distinguished element attached
to a nontrivial local point, and the corresponding marked untilt, are already contained
in \cite[Proposition 3.12]{CC4}. What is added here is that this assignment is
realized inside cyclic theory, by the maps which the same characters induce.

The cyclotomic structure used to obtain Witt Frobenius also raises a
categorical question. The cyclic category accounts for the circle action
on topological Hochschild homology, and its derived sections give
$\TCm$. Can one describe the further operations of cyclotomic theory by
enlarging the indexing category, so that $\TC$ itself becomes a spectrum
of derived sections? In Part~II of this paper we answer this question using the
pericyclic category of \cite{CC8}. The relation between the two parts is
the restriction of the pericyclic coefficient to the cyclic direction
(Proposition~\ref{prop:cyclic-restriction}). The arithmetic
comparison of Part~I and the limit theorem of Part~II (Theorem~\ref{thm:gen}) do
not depend on each other. The two parts meet in Section~\ref{sec:TC}: for the rings of
Part~I we compute the degree-zero homotopy of the $p$-completed sections over
$\Pi$, and the local
points, which the cyclic direction distinguishes, are no longer distinguished
there (Proposition~\ref{prop:local-pericyclic}). This is the reason why the
arithmetic of Part~I is read on the cyclic category.
Before turning to the statements, we discuss the three general ideas
that guide our construction. \vspace{.05in}

\noindent\textbf{Three general ideas.}
\par\nobreak
\noindent The three
general
ideas underling our construction are: extension of scalars,
the passage from a category to its simplicial objects, and the passage
from algebras to cyclic modules. All three have classical origins,
with the second taking a distinctive form over the combinatorial
base $\Fone$.\vspace{.05in}

\noindent\emph{Extension of scalars.}\label{sec:idea-scalars}
In one version of Grothendieck's theory, a scheme is defined as a functor
$X$ from the category of commutative rings to the category of sets,
satisfying suitable conditions.
In particular, one can consider the set $X(k)$ of points of
$X$ over a commutative ring $k$. The choice of $k$ provides more than
this set: restricting the functor $X$ to $k$-algebras yields a new
scheme $X_k=X\times\Spec k$, obtained from $X$ by extension of
scalars, whose structure sheaf is a sheaf of $k$-algebras. The points
of $X$ over $k$ are the points of $X_k$ over $k$, that is, the sections
of $X_k\to\Spec k$. To take the points of a geometric
object over $k$ is thus, automatically, to consider its extension of
scalars to $k$.

This principle applies to our context as follows. Let $C$ be an
algebraically closed perfectoid field of mixed characteristic $(0,p)$.
In \cite{CC4} the closed points of the associated Fargues--Fontaine
curve were obtained from the points of a new geometric object:
the space $\Spec\Z$ endowed with a structure sheaf defined over the
combinatorial $\Fone$. The stalk of this sheaf at $p$ is $\Fone[M_p]$,
where $M_p$ is the additive monoid $\Z[1/p]_{\ge0}$, and a local point at $p$ is a
character of $M_p$ with values in the principal units $1+\mathfrak m_C$ (where
$\mathfrak m_C$ is the maximal ideal of $\OC$), hence
in the multiplicative monoid of the valuation ring $\OC$. The
nontrivial local points, taken modulo the natural action of
$\Q_p^\times$, are in canonical bijection with the closed points of the
curve; see \eqref{eq:point-bijection} below.

In view of the principle just recalled, it becomes important to
understand the extension of scalars of this $\Fone$-geometry on
$\Spec\Z$ to the valuation ring $\OC$. This is the problem from which
the present paper starts. We treat it at the level of the stalk at $p$.
There, a character $M_p\to(\OC,\cdot)$ is the same thing as a
morphism of $\OC$-algebras $\OC[M_p]\to\OC$, so that the local points are among the points over $\OC$ of the extension of scalars
$\OC[M_p]$ of $\Fone[M_p]$: they are those which satisfy the locality condition of
\cite{CC4}. What has to be explained is in what sense
$\OC[M_p]$ is a tensor product of $\Fone[M_p]$ with $\OC$ over $\Fone$,
and which invariants of $\OC$ this extension of scalars brings in. The
next two ideas answer these two questions.\vspace{.05in}

\noindent\emph{Homological algebra through simplicial objects.}
\label{sec:idea-simplicial}
Homological algebra for abelian groups is usually formulated with
complexes, that is, with graded groups endowed with a differential.
The Dold--Kan correspondence identifies the complexes in
nonnegative degrees with the simplicial abelian groups. Simplicial
objects make sense in any category, whereas complexes do not. This suggests a
general method for doing homological algebra starting from a category
which need not be abelian, namely to replace it by the category of its
simplicial objects, the usual theory, in nonnegative
degrees, being the special case of abelian groups. There is a subtlety: the new
category has to be endowed with a model structure in the sense of Quillen, which
specifies the weak equivalences, the fibrations, and the cofibrations, and
hence the fibrant and cofibrant objects. It is
only after inverting the weak equivalences that one obtains the
analogue of the derived category.

The need for such a structure over $\Fone$ was already noted by Kapranov and
Smirnov. For them a vector space over $\Fone$ is a pointed set, and they
observe that the category of the finite-dimensional ones is non-linear, so
that the natural replacement of homological algebra would be the theory of
Quillen; they add that this category does not seem to carry a model
structure, and they define only rudiments of one
\cite[Section 2]{KapranovSmirnov}.

The combinatorial $\Fone$ is the unit for the smash product of $\Gamma$-sets,
that is, of pointed functors from finite pointed sets to pointed sets.
A $\Gamma$-set is thus a pointed set in the sense of Kapranov and Smirnov,
but in the topos of the covariant functors from the small category of the
finite pointed sets $k_+=\{*,1,\ldots,k\}$ to sets, and subject to the condition that it
sends the one-point set to a point. It is after this change of topos, and
the passage to simplicial objects, that a model structure is available.
Applied to this category, the general method leads immediately to
the $\Gamma$-spaces, introduced by G.~Segal, which are nothing but the
simplicial $\Gamma$-sets. With the stable equivalences as weak
equivalences, their homotopy theory is that of connective spectra
(Appendix~\ref{app:subsec:dold-kan}). We then work with all spectra, since the
invariants used below also have homotopy in negative degrees.

This derived point of view has a price and a benefit. The price is a
loss of information. The basic invariants of a connective spectrum are its stable homotopy groups, which are abelian groups, so that the
passage to spectra has the effect of a group completion. One loses the
information on norms, such as the one encoded by the
$\Gamma$-sets describing the Gromov norm \cite{CC2}, and the
information carried by an addition without opposites, as in characteristic
one: the spectrum associated with a semiring whose addition is
idempotent is zero (Appendix~\ref{app:subsec:unit-rings}). The combinatorial
objects thus retain a structure of their own, which their spectra do not see.

The benefit is that the base $\Fone$ is replaced by the sphere spectrum
$\Sph$, and that one lands in the very rich theory of spectra. First,
extension of scalars acquires the required meaning. Let $M$ be a commutative monoid, unpointed and discrete. At the level
of $\Gamma$-sets, the product of $\Fone[M]$ with the $\Gamma$-ring of an ordinary
ring $R$ is in general not the $\Gamma$-ring of $R[M]$. For the associated
spectra, however, one has
\[
 HR\otimes_\Sph\Sph[M]\simeq H(R[M])
\]
(Proposition~\ref{app:prop:monoid}). Here $H$ denotes the Eilenberg--Mac~Lane
spectrum, $\Sph[M]=\Sigma^\infty_+M$ is the spherical monoid algebra, and
$\otimes_\Sph$ is the derived smash product. Second, the theory of
spectra is known to be the natural framework for cyclic
homology \cite{HN,NS}. Cyclic homology was first defined for ordinary
rings, but the tensor powers over $\Z$ behave poorly with respect to
the cyclic permutations of the factors. The analogue of the diagonal
of a set would be, for $V$ in the derived category of abelian groups, a
natural map from $V$ to the Tate construction $(V^{\otimes p})^{tC_p}$ of its
$p$-th derived tensor power under the cyclic group $C_p$ of order $p$, that is, the
cofiber of the norm map from homotopy orbits to homotopy fixed points; but every
such natural map induces zero in homology
\cite[Theorem III.1.10]{NS}. For spectra the situation becomes
remarkably simple: there is a canonical map, the Tate diagonal
\[
 V\longrightarrow(V^{\otimes_\Sph p})^{tC_p},
\]
and when $V$ is bounded below, it identifies the right-hand side with the
$p$-completion of $V$ \cite[Theorem III.1.7]{NS}. In other words, up to
$p$-completion, what the Tate construction retains of the
$p$-th tensor power under cyclic permutation is $V$ itself. This is the
source of the cyclotomic Frobenius used below.\vspace{.05in}

\noindent\emph{From algebras to cyclic modules.}\label{sec:idea-cyclic}
The category of algebras is very far from being abelian: the sum of two
homomorphisms of algebras is not, in general, a homomorphism.
The third idea is to use the functor which associates with an algebra
$A$ the cyclic module
\[
 A^\natural:\Lambda^{\op}\longrightarrow\mathrm{Ab},\qquad
 [n]\longmapsto A^{\otimes(n+1)},
\]
formed of its successive tensor powers. Here $\Lambda$ is the
cyclic category \cite{C}; the faces are given by the product of $A$, the
degeneracies by its unit, and the cyclic operators permute the
factors. One passes in this way from the category of algebras to the abelian
category of $\Lambda$-modules, that is, of functors $\Lambda^{\op}\to\mathrm{Ab}$. There,
cyclic cohomology is given by the derived functors
$\operatorname{Ext}^n$ \cite{C}, and cyclic homology similarly by the functors $\operatorname{Tor}_n$.

We have found in several instances that the cyclic category itself
should be refined. The epicyclic category, due to T.~Goodwillie, takes into account the $\lambda$-operations on the cyclic homology of commutative
algebras, which enter into the cyclic interpretation of Serre's
archimedean local factors \cite{CC6}, and it has a natural description in
terms of projective geometry in characteristic one \cite{CC7}. A
further refinement is the pericyclic category \cite{CC8}. Its combinatorial structure contains the arrows which index the restriction and
Frobenius maps between the fixed points of the finite cyclic groups; together with the
Verschiebung, these are the ingredients of the Witt
construction. In Part~I we restrict to the cyclic category $\Lambda$,
using the canonical cyclotomic structure of topological Hochschild
homology to obtain the Frobenius of the scalar coefficients. Part~II
gives a description of the full topological cyclic homology by derived
sections over the pericyclic category, incorporating restriction and
Frobenius maps together with the circle action.

Combined with the second idea, the same construction applies to a
connective commutative ring spectrum $A$, with tensor powers taken over $\Sph$. The
abelian category of $\Lambda$-modules is then replaced by the stable
$\infty$-category $\Fun(\Lambda^{\op},\Sp)$ of functors from $\Lambda^{\op}$ to spectra. The
cyclic object $[n]\mapsto A^{\otimes_\Sph(n+1)}$ generates a cyclic local system
$X_A$, all of whose values are the topological Hochschild homology
$\THH_\Sph(A)$. This construction needs only an associative ring spectrum $A$; commutativity
serves for the multiplicative structure of $X_A$ and for the tensor products of Part~I. The derived sections of $X_A$, that is, its homotopy limit over
$\Lambda^{\op}$, give the negative topological cyclic homology $\TCm(A)$ (Appendix~\ref{app:sec:cyclic}).\vspace{.08in}

\noindent\textbf{The three ideas combined.}
\par\nobreak
\noindent
The functor $A\mapsto X_A$ is compatible with tensor products. The extension
of scalars from $\Fone$ to an ordinary commutative ring $R$ therefore
takes, for the monoid algebra of a commutative monoid $M$, the form
\[
 X_{H(R[M])}\simeq X_{HR}\otimes_{\mathbf1}X_{\Sph[M]},
 \qquad \mathbf1\simeq X_{\Sph}.
\]
Here the tensor product is pointwise and $\mathbf1$ is the constant sphere local system.
The second factor comes from the combinatorial side. The first one is
the coefficient through which the ring $R$ enters: at the level of cyclic local
systems, before completion and passage to derived sections, extending scalars
from $\Fone$ to $R$ means tensoring with $X_{HR}$. For $R=\OC$ we can now make use of known results
relating negative topological cyclic homology, topological cyclic
homology, and Fontaine's theory \cite{BMS,Hesselholt22}. They show
that, after $p$-completion, the degree-zero derived sections of $X_{HR}$
form
Fontaine's ring $\Ainf(\OC)=W(\mathcal O_{C^\flat})$, denoted $A_F$ below, and that the cyclotomic structure
gives its Frobenius. Thus the coefficient which
implements the extension of scalars from $\Fone$ to $\OC$ already contains, in its
completed derived sections, the ring from which the Fargues--Fontaine curve is
constructed.

The content of Part~I is to combine these known results with the
fundamental geometric object that we propose, the space $\Spec\Z$ with its
combinatorial structure sheaf over $\Fone$. The mechanism is the following.
The stalk at $p$ of the structure sheaf is $\Fone[M_p]$, where
$M_p=\Z[1/p]_{\geq0}$. After extension of scalars to $\OC$ it becomes the
algebra $\OC[M_p]$ of polynomials in all the $p$-power roots of a variable $T$,
and the $p$-adic completion $S$ of this algebra is again an integral
perfectoid ring. The known calculation therefore applies to it as it does to
$\OC$: the degree-zero completed derived sections of its coefficient form the
ring $W(S^\flat)$ of Witt vectors of the tilt of $S$. A character of $M_p$
with values in $\OC$, such as those which define the local points, is a map of
rings $\OC[M_p]\to\OC$, and the map which it induces on these sections is the
evaluation
\[
 W(S^\flat)\longrightarrow A_F,\qquad [t^a]\longmapsto[x^a],
\]
where $t\in S^\flat$ is given by the compatible roots of $T$ and
$x\in\mathcal O_{C^\flat}$ by the values of the character on them
(Proposition~\ref{prop:local}). This identification is the central statement
of Part~I. It gives at once that the single element
$\eta=\sum_{i=0}^{p-1}[t^{i/p}]$, the $p$-th cyclotomic polynomial evaluated at
$[t^{1/p}]$, is sent to the distinguished element $\xi_x$ of \cite{CC4}, which
determines the marked untilt and the closed point of the curve attached to a
nontrivial local point $x$. The general constructions are recalled in
Appendix~\ref{app:spectral}, and the passage from these coefficient data to the
curve and its local rings uses the classical Fargues--Fontaine period-ring
construction (Section~\ref{sec:curve}).

\subsection{The arithmetic comparison}\label{sec:statement}

Fix a prime $p$ and an algebraically closed complete nonarchimedean
field $C$ of mixed characteristic $(0,p)$, with nontrivial rank-one
valuation.  Write
\begin{equation}\label{notation}
 R=\OC,\qquad F=C^\flat,\qquad A_F=W(\OF),
\end{equation}
where $C^\flat$ is the tilt of $C$,  $\OF$ is its valuation ring,
and $W(-)$ denotes the ring of $p$-typical Witt vectors. The absolute arithmetic curve $\spzf=(\spz,\mathscr F)$ constructed in
\cite{CC4} is the Zariski space $\Spec\Z$ equipped with
the sheaf of $\Fone$-algebras
\[
\mathscr F:=\Theta^*(\Fone[T]),
\]
where $\Theta$ is the geometric morphism to the arithmetic
topos defined there. Here $\Fone$ is understood
as the commutative
$\Gamma$-ring in the sense of G.~Segal  associated with the
pointed monoid $\{0,1\}$. The stalk of the sheaf $\mathscr F$ at a prime $p$ is
\[
\mathscr F_p\cong\Fone[M_p],
\qquad M_p=\Z[1/p]_{\geq0},
\]
with monoid symbols $T^a$, $a\in M_p$, satisfying $T^aT^b=T^{a+b}$.
The values of a local point on the compatible roots $T^{1/p^n}$ of $T$ form an element of the tilt $F$, the parameter $x$ of this local point. Locality selects $1+\mathfrak{m}_F$, while removing the trivial local point gives the punctured disk $D_F^{\times}$ defined below. 

Let $X_{F,\Q_p}$ denote the schematic Fargues--Fontaine
curve associated with $F$ and the coefficient field $\Q_p$. Write $\Pt_p(\spzf,C)$ for the set of $C$-valued local points
of $\spzf$ at $p$.
The local-point correspondence of
\cite[Theorem 3.9(ii)]{CC4} identifies
\[
 \Pt_p(\spzf,C)\cong D_F:=1+\mathfrak m_F.
\]
Let $\chi_{\mathrm{triv}}$ denote the trivial
local point, corresponding to $1\in D_F$, and put
\[
 \Pt_p^\times(\spzf,C)
 :=\Pt_p(\spzf,C)\setminus\{\chi_{\mathrm{triv}}\}
\]
and $D_F^\times:=D_F\setminus\{1\}=\{x\in F:0<|x-1|<1\}$.
The resulting correspondence of nontrivial
local points induces canonical bijections
\cite[Corollary 3.15]{CC4}
\begin{equation}\label{eq:point-bijection}
 \mathbb Q_p^\times\backslash\Pt_p^\times(\spzf,C)
 \;\cong\;
 \mathbb Q_p^\times\backslash D_F^\times
 \;\cong\;
 |X_{F,\mathbb Q_p}|_{\mathrm{cl}}.
\end{equation}
Here $|X_{F,\mathbb Q_p}|_{\mathrm{cl}}$
denotes the set of closed points of the curve.
The symmetry action of $\mathbb Q_p^\times$
on the nontrivial local points corresponds to exponentiation
on $D_F^\times$.
For $x\in D_F$ and $a=p^{-n}b$, with $n\ge0$ and $b\in\Z_p$,
we define
\[
x^a:=\bigl(x^{1/p^n}\bigr)^b,
\]
using the unique $p^n$-th root in the perfect field $F$
and continuous $\Z_p$-exponentiation on $1+\mathfrak m_F$. This definition is independent of the chosen expression
$a=p^{-n}b$.\vspace{.03in}

We will make \eqref{eq:point-bijection} compatible with the
Fontaine ring $A_F$, its Witt Frobenius, and the specialization
ideals defining the marked untilts. We first recall the cyclic
coefficient notation needed to state this comparison.\vspace{.03in}

Let $\Sph$ denote the sphere spectrum and
$\T=S^1$ the circle group.
The commutative $\Gamma$-ring $\Fone[M_p]$
has spectral realization
\[
 \Sph[M_p]=\Sigma^\infty_+M_p,
\]
the spherical monoid algebra of $M_p$. For a connective associative ring spectrum $A$, let $E_A\in\Fun(B\T,\Sp)$ be its absolute topological Hochschild homology with the canonical circle action. If $j:\Lambda^{\mathrm{op}}\to B\T$ denotes groupoid completion, let $X_A=j^* E_A$ be the \emph{cyclic local system} with fiber $\THH_{\Sph}(A)$. Here, $\Lambda$ is the cyclic category \cite{C}, and
$\Sp$ denotes the $\infty$-category of spectra.
When $A$ is commutative, both $E_A$ and $X_A$ carry 
natural commutative algebra structures, and the circle
action respects these structures.
Section~\ref{sec:dictionary} recalls the notation needed here;
the general construction is given in Appendices~\ref{app:sec:realization}--\ref{app:sec:cyclic}.

We denote by $HR$ the Eilenberg--Mac~Lane commutative ring spectrum of an ordinary commutative ring  $R$. Throughout the paper we abbreviate
$\TCm(HR;\Z_p)$ and $\TP(HR;\Z_p)$
to $\TCm(R;\Z_p)$ and $\TP(R;\Z_p)$, respectively. Furthermore, tensor products of spectra are derived and taken
over $\Sph$, unless another base is indicated.
Limits of spectra are taken in the full $\infty$-category
$\Sp$, rather than in its subcategory of connective
spectra. For a spectrum $E$, we write
\begin{equation}\label{pcompl}
E^\wedge_p:=\varprojlim_{n\geq1} E/p^n,
 \qquad
E/p^n:=\operatorname{cofib}(p^n:E\to E),
\end{equation}
for its derived $p$-completion. Completion of cyclic local
systems is performed objectwise.\footnote{For indexed objects, we write $(X_A)^{\wedge}_p$
and $(E_A)^{\wedge}_p$ to make explicit that
$p$-completion applies to the entire object.} 

We write $X_R=X_{HR}$ and set
\begin{equation}\label{Acyc}
  \mathcal T_R=R\Gamma_\Lambda\bigl((X_R)^{\wedge}_p\bigr),
 \qquad
 \Ac_R=\pi_0\mathcal T_R.
\end{equation}
For any cyclic object
$X:\Lambda^{\mathrm{op}}\to\Sp$, we define
its derived sections by
\[
 R\Gamma_\Lambda(X):=
 \varprojlim_{\Lambda^{\mathrm{op}}}X,
\]
where the limit is taken in $\Sp$.
 For a cyclic local
system of type $X=j^*E$, restriction along the groupoid-completion
map $j$ induces a
canonical equivalence
\[
 R\Gamma_\Lambda(j^*E)
 \simeq \varprojlim_{B\T}E
 =E^{h\T}.
\]
Since completion is performed objectwise, this gives
\[
 \mathcal T_R
 \simeq
\bigl(\mathrm{THH}_{\Sph}(HR)^\wedge_p\bigr)^{h\T}
 =\mathrm{TC}^{-}(R;\Z_p).
\]
Although $\mathrm{THH}_{\Sph}(HR)$ is connective,
its homotopy fixed points need not be; we retain the
full spectrum $\mathcal T_R$, including its negative
homotopy groups. In particular, $\Ac_R$ (as in  \eqref{Acyc}) is the degree-zero homotopy ring of
$p$-completed negative topological cyclic homology. 
According to the context, the word \emph{coefficient} denotes the cyclic local system
$X_R$, its completed derived sections $\mathcal T_R$, or their degree-zero ring $\Ac_R$.
Evaluation of derived global sections at the object
$[0]$ of the cyclic category induces a canonical map
\[
 \varepsilon: \mathcal T_R
  \longrightarrow \bigl((X_R)^{\wedge}_p\bigr)([0])
 \simeq \THH_{\Sph}(HR)^{\wedge}_p.
\]
The spectrum $\THH_{\Sph}(HR)$ is connective, with
$\pi_0\THH_{\Sph}(HR)\cong R$. Since $R=\mathcal O_C$
is $p$-torsion-free and $p$-adically complete, derived
$p$-completion gives
\[
 \pi_0\bigl(\THH_{\Sph}(HR)^{\wedge}_p\bigr)
 \cong \varprojlim_{n\geq1}R/p^nR
 \cong R.
\]
Taking degree-zero homotopy groups of the evaluation
map $\varepsilon$ therefore defines a ring homomorphism
\begin{equation}\label{eq:intro-evaluation}
\varepsilon_R:\Ac_R\longrightarrow R.
\end{equation}

To construct the Frobenius endomorphism of $\Ac_R$, we use the canonical cyclotomic
structure on $\THH_{\Sph}(HR)$, in addition to its circle
action. Write
\[
 \TP(R;\Z_p):=
 \bigl(\THH_{\Sph}(HR)^{t\T}\bigr)^{\wedge}_p,
\]
where $(-)^{t\T}$ denotes the circle Tate construction. Derived $p$-completion commutes with homotopy fixed
points, so
\[
 \TCm(R;\Z_p)
 \simeq
 \bigl(\THH_{\Sph}(HR)^{h\T}\bigr)^{\wedge}_p.
\]
There are two natural multiplicative maps
\[
 \mathrm{can},\ \varphi_{\mathrm{cyc}}:
 \TCm(R;\Z_p)\longrightarrow\TP(R;\Z_p).
\]
Here $\mathrm{can}$ is the canonical comparison from
homotopy fixed points to the Tate construction, after
$p$-completion. The map $\varphi_{\mathrm{cyc}}$ is
induced by cyclotomic Frobenius and the Tate comparison
of \cite[Lemma II.4.2]{NS}; its bounded-below hypothesis
holds because $\THH_{\Sph}(HR)$ is connective.\vspace{.03in}

On the arithmetic side, let
\[
 \theta_C:A_F=W(\mathcal O_F)\longrightarrow
 R=\mathcal O_C
\]
denote Fontaine's canonical homomorphism.
It is characterized by
$\theta_C([a])=a^\sharp$ for $a\in\mathcal O_F$,
where $[a]$ is the Teichm\"uller representative
and $(-)^\sharp:\mathcal O_F\to\mathcal O_C$
is the multiplicative untilting map associated
with $F=C^\flat$.

The main comparison identifies the map induced by each original
local point on degree-zero completed derived cyclic sections.
The fixed field $C$ supplies the scalar coefficients, while a nontrivial local
point selects a marked untilt $C_x$, which need not be the fixed
marked untilt $C$. The specialization statement is proved in
Section~\ref{sec:points}; its geometric consequences follow in
Section~\ref{sec:curve} from the classical Fargues--Fontaine
construction. For an integral perfectoid ring $S$, we write
\[
 S^\flat:=\varprojlim_{y\mapsto y^p}S/pS
\]
for its tilt. For $S=\mathcal O_C$ this construction is due to
Fontaine; see \cite[no.~2.1]{Fontaine82} and the earlier references given there. In its second form, the tilt consists of
the sequences $(x^{(n)})_{n\geq0}$ in $S$ such that $(x^{(n+1)})^p=x^{(n)}$,
with termwise multiplication and with the addition
\[
 (x+y)^{(n)}=\lim_{m\to\infty}\bigl(x^{(n+m)}+y^{(n+m)}\bigr)^{p^m}.
\]
In \cite[Section 2]{CC5} an analogous
process, which keeps the multiplication, is applied to the field of real
numbers, where it coincides with dequantization. There the pointwise limit of
the additions is not associative, and it is the limit of their graphs which
yields a hyperfield \cite[Theorem 2.1]{CC5}. Hyperfields were
introduced by M.~Krasner \cite{Krasner} in order to relate the Galois
theories of valued fields of unequal characteristics. The universal
thickening of $\R$ constructed in \cite{CC5} from the above hyperfield is
related in \cite[Section 6.6]{BBK} to the archimedean counterpart of the
Fargues--Fontaine curve, obtained in \cite[Section 6.4]{BBK} by base change
from $\Fone$ to $\R$.

\begin{theorem}[Sections~\ref{sec:points} and~\ref{sec:curve}]
\label{thm:intro}
 For $x\in D_F^\times$, let
\[
 \chi_x:M_p\longrightarrow (R,\cdot),
 \qquad a\longmapsto (x^a)^\sharp,
\]
be the associated monoid character, where
$(-)^\sharp:\mathcal O_F\to R$ is the multiplicative
untilting map for the fixed field $C$.
The induced map on degree-zero completed derived sections,
identified in Section~\ref{sec:points} with
\[
 W(S^\flat)\longrightarrow A_F,
 \qquad [t^a]\longmapsto[x^a],
\]
sends
\[
 \eta:=\sum_{i=0}^{p-1}[t^{i/p}]
 \quad\text{to}\quad
 \xi_x:=\sum_{i=0}^{p-1}[x^{i/p}].
\]
Here $S$ is the $p$-adic completion of $R[M_p]$,
$t\in S^\flat$ is the element represented by the
compatible sequence $(T,T^{1/p},T^{1/p^2},\ldots)$,
and brackets denote Teichm\"uller representatives.

Set $I_x=(\xi_x)\subset A_F$. 
The quotient $A_F/I_x$ is canonically the valuation ring
$\mathcal O_{C_x}$ of the characteristic-zero perfectoid
untilt equipped with a marking $C_x^\flat\simeq F$
associated with $x$ in \cite[Proposition 3.12]{CC4}.
Although $\chi_x$ takes values in the fixed ring
$R=\mathcal O_C$, the ideal $I_x$ need not equal
$\ker\theta_C$, and the marked untilt $C_x$ need not
coincide with the fixed marked untilt $C$.

Let $X_F^{\mathrm{cyc}}$ denote the scheme obtained by
applying the classical annular period-ring construction
of Section~\ref{sec:curve} to the recovered coefficients.
Then
$X_F^{\mathrm{cyc}}\cong X_{F,\Q_p}$,
compatibly with~\eqref{eq:point-bijection}.
Let $\eta_x\in\Ac_R$ be the image of $\eta$ under the local point $x$; it
corresponds to $\xi_x$. There are canonical isomorphisms
\[
 \widehat{\mathcal O}_{X_F^{\mathrm{cyc}},z_x}
 \cong
 \varprojlim_{n\geq1}
 \bigl((\Ac_R/(\eta_x)^n)[1/p]\bigr)
 \cong B_{\mathrm{dR}}^+(C_x),
\]
and, for $R_x=\mathcal O_{C_x}$ and $I_{R_x}=\ker\varepsilon_{R_x}$, the middle
ring is also
\[
 \varprojlim_{n\geq1}
 \bigl((\Ac_{R_x}/I_{R_x}^{\,n})[1/p]\bigr).
\]
Here $z_x$ is the closed point represented by
$x$, and the hat denotes completion at the
maximal ideal. The comparison uses the chosen
marked untilt $C_x$ and the identification
$(\Ac_{R_x},I_{R_x})\cong(A_F,I_x)$.
The powers $I_{R_x}^{\,n}$ are the multiplication
images described in Theorem~\ref{thm:main},
applied to $R_x$.
All quotients and inverse limits in these displays
are taken in ordinary commutative rings, with
$p$ inverted at each finite stage.

\end{theorem}

The formula for $\xi_x$ and its marked untilt in this theorem
is that of \cite[Proposition 3.12]{CC4}. The comparison realizes
it through the map on cyclic coefficients induced by $\chi_x$.
The assertions about the curve and its completed local rings
transport this compatibility through the classical period-ring
construction of \cite{FF}.

The coefficient identifications used here are summarized in the
following theorem. It assembles the scalar-extension formalism of
Section~\ref{app:sec:coefficient}, the perfectoid calculation of
 \cite{BMS}, and the cyclotomic formalism of
 \cite{NS}. These are the established inputs to
Theorem~\ref{thm:intro}; the relation with Fontaine's period rings
is explained in \cite[Sections 3--4]{Hesselholt22}.

\begin{theorem}[Sections~\ref{sec:dictionary}--\ref{sec:fontaine}]
\label{thm:main}
With the preceding notation, the following statements hold.
\begin{enumerate}
\item
For every connective commutative ring spectrum $A$,
extension of scalars along $\Sph\to HR$ gives,
before completion and derived sections, a natural
equivalence of commutative algebra objects in
$\Fun(\Lambda^{\op},\Sp)$:
\[
 X_{A\otimes_{\Sph}HR}
 \simeq X_A\otimes_{\mathbf1}X_R,
 \qquad \mathbf1\simeq X_{\Sph}.
\]
Here the tensor product is pointwise and
$\mathbf1$ is the constant sphere local system.
Under the equivalence between cyclic local
systems and spectra with a coherent circle
action, this corresponds to
\[
 E_{A\otimes_{\Sph}HR}
 \simeq E_A\otimes E_{HR},
\]
with diagonal circle action.
All tensor products are derived; no flatness
hypothesis is required.

\item The completed derived sections of the scalar coefficient satisfy
$\mathcal T_R\simeq\TCm(R;\Z_p)$, compatibly with evaluation.

\item  Let $I_R=\ker\varepsilon_R$.
For the perfectoid ring $R=\mathcal O_C$, the map
\[
 \pi_0\mathrm{can}:
 \Ac_R\longrightarrow\pi_0\TP(R;\Z_p)
\]
is an isomorphism. The map
\[
 \Phi_R:=
 (\pi_0\mathrm{can})^{-1}
 \circ\pi_0\varphi_{\mathrm{cyc}}:
 \Ac_R\longrightarrow\Ac_R
\]
is an automorphism,\footnote{The automorphism $\Phi_R$ is an automorphism of the
coefficient ring; it need not preserve the specialization
ideal $I_R$.} and there is a natural
identification
\begin{equation}\label{eq:intro-package}
\bigl(\Ac_R,I_R,\varepsilon_R,\Phi_R\bigr)
 \ \cong\
 \bigl(A_F,\ker\theta_C,\theta_C,\varphi\bigr),
\end{equation}
where $\varphi$ is Witt Frobenius.  
\item The specialization ideal and
its powers are intrinsic multiplication images:\footnote{Here the tensor product is the ordinary tensor product
of $\Ac_R$-modules, the arrow is induced by multiplication
on the ring spectrum $\mathcal T_R$, and the image is
taken in the category of $\Ac_R$-modules.}
\[
 I_R^n=\im\left(
 \pi_{2n}\mathcal T_R\otimes_{\Ac_R}\pi_{-2n}\mathcal T_R
 \longrightarrow\Ac_R\right)\qquad(n\geq1).
\]
\end{enumerate}
\end{theorem}

For $R=\mathcal O_{\mathbb C_p}$, where $\mathbb C_p$ is the
completion of an algebraic closure of $\Q_p$, the isomorphism
$\pi_0\TCm(R;\Z_p)\cong A_{\mathrm{inf}}(R)$ of
\cite[Theorem 1.6]{BMS}, on which assertion~(3) rests,
is due, for $p$ odd, to Hesselholt \cite{Hesselholt05}.

Assertion~(4) is the generator-independent formulation of the
multiplication relation $uv=\xi$ in the known graded presentation
of $\pi_*\TCm(R;\Z_p)$. We use this formulation to express the
ideal-adic completions in Theorem~\ref{thm:intro}, applying it to
the varying valuation ring $R_x=\mathcal O_{C_x}$. The fixed
coefficient $\mathcal T_R$ describes $\ker\theta_C$ in this way. The other
specialization ideals are the ideals $(\eta_x)$ of its degree-zero ring $\Ac_R$
generated by the images of $\eta$ under the local points, and their powers are
described in the same way by the coefficients $\mathcal T_{R_x}$.

\subsection{The pericyclic comparison}

Topological cyclic homology $\TC(A)$, introduced by B\"okstedt, Hsiang, and
Madsen \cite{BHM}, uses more of the structure of $\THH(A)$ than $\TCm(A)$: it also
uses the restriction and Frobenius maps which relate the fixed points of
$\THH(A)$ under the finite cyclic groups $C_a\subset\T$. We show that $\TC(A)$
is, in the same way, the spectrum of derived sections of a coefficient on a
small category.

This category is the pericyclic category $\Pi$ of \cite{CC8}. Its objects
are the pairs $(n,a)$ of a cyclic degree $n\geq0$ and an integer $a\geq1$ which
records the level of the fixed points. It is the fiber product
\begin{equation}\label{eq:Pi}
 \Pi=\epi^{\,\op}\times_{B\N}\RF
\end{equation}
of the opposite of the epicyclic category $\epi$ and of the category $\RF$ of
restrictions and inclusions of fixed points. Here $\N$ is the monoid of positive
integers under multiplication, $B\N$ is the category with one object defined by
$\N$, and the functors to $B\N$ are the degree and the index of the inclusion
(Section~\ref{sec:pi}).

\begin{theorem}[Section~\ref{sec:TC}]\label{thm:pericyclic}
Let $A$ be a connective associative ring spectrum. There is a functor
$\cP_A:\Pi\to\Sp$, natural in $A$, with values
\[
 \cP_A(n,a)\simeq\THH(A)^{C_a}\qquad(\text{genuine fixed points}),
\]
in which the arrows of $\Pi$ act, through $\RF$ and up to the action of $\T$, by
the restriction maps $R_r$ and the Frobenius maps $F_s$. There is a natural
equivalence
\[
 \varprojlim_{\Pi}\cP_A\simeq\TC(A).
\]
Restriction along $\Lambda^{\op}\to\Pi$, $n\mapsto(n,1)$, corresponds to the
canonical map $\TC(A)\to\TCm(A)$.
\end{theorem}

Here $\THH(A)^{C_a}$ denotes the genuine fixed points of the genuine cyclotomic
spectrum which corresponds to $\THH(A)$ by \cite[Theorem II.6.9]{NS}; their
relation to the classical fixed point spectra is discussed in
Section~\ref{sec:TC}.

Thus the derived sections of $\cP_A$ over $\Lambda^{\op}$ give $\TCm(A)$, and
those over the larger category $\Pi$ give $\TC(A)$. The restriction to
$\Lambda^{\op}$ identifies with the realized cyclic local system $X_A$ of
Part~I, as made explicit in Proposition~\ref{prop:cyclic-restriction}. The theorem is a consequence of a more
general statement, which requires no connectivity. Let $\Cycgen$ be the
$\infty$-category of genuine cyclotomic spectra \cite[Definition II.3.3]{NS};
the action of $\N$ which enters its definition is made precise in Appendix~\ref{app:genuine}.

\begin{theorem}[Sections~\ref{sec:limit} and~\ref{sec:pi}]\label{thm:gen}
Let $X$ be a genuine cyclotomic spectrum and let $\cP_X:\Pi\to\Sp$,
$\cP_X(n,a)\simeq X^{C_a}$, be the functor of Definition~\ref{def:coefficient}.
There is a natural equivalence
\[\varprojlim_{\Pi}\cP_X\simeq\map_{\Cycgen}(\Sph,X),\] where $\Sph$ is the
genuine cyclotomic sphere defined in Section~\ref{sec:limit}.
\end{theorem}

\subsection{The pericyclic description and earlier work}
The idea of combining restriction, Frobenius, and the whole circle in a single
limit is Goodwillie's. His notes
\cite[Definitions 9.2 and 12.1]{Goodwillie} define $\TC$ as a homotopy limit over a
topological category $S\RF$. According to \cite[Remark 6.2.3.5]{DGM} they prove
that this definition agrees with the integral $\TC$ of
\cite[Definition 6.4.3.1]{DGM}, a homotopy pullback formed with the homotopy
fixed points of the circle and the $p$-completed theories at all primes
\cite[Proposition 14.2]{Goodwillie}; they also compare it, after profinite
completion, with the limit over $\RF$ without the circle
\cite[Proposition 14.1]{Goodwillie}. An enriched homotopy limit of this kind is also recalled in \cite{DK}, and
a ``corrected version'', which is not described, is mentioned in
\cite[Section II.4]{NS}. The composition law of $S\RF$ printed in
\cite[Definition 9.2]{Goodwillie} and in \cite[Remark 6.2.3.5]{DGM} is corrected
in \cite[Section 7.1]{CC8}, where the resulting category is denoted
$\SRF$. The same law, with the two indices exchanged, was given earlier by
Schlichtkrull \cite[Example 2.8]{Schlichtkrull}, who defines $\TC$ by the homotopy
limit over the corresponding category \cite[Definition 5.3]{Schlichtkrull}. Blumberg
and Mandell \cite[Theorems 6.15 and 6.16]{BM} describe the limit of the fixed
points over the discrete category $\RF$, without the circle, by maps from a
homotopy colimit of the orbits $\T/C_a$, and compare it with maps from the sphere
after finite completion. For $X$ bounded below, Nikolaus and Scholze identify, without completion, the maps
from the sphere with Goodwillie's integral $\TC$, defined there by a pullback
square \cite[Theorem II.4.11 and Remark II.6.10]{NS}. Theorem~\ref{thm:SRF}
identifies directly the limit over $\SRF$ with the maps from the sphere, and
requires neither completion nor boundedness. With respect to Goodwillie's
description, Theorem~\ref{thm:pericyclic} replaces the topological category by
the discrete category $\Pi$ (Proposition~\ref{prop:initial}).

The epicyclic category was introduced by Goodwillie in a letter to Waldhausen
\cite[Section 6]{GoodwillieLetter}, and
is described in \cite{BFG}. Its combination with $\RF$ in a discrete category is
due to Kaledin. His \emph{extended cyclotomic category}
\cite[Definition 1.7]{Kaledin} is the opposite of $\Pi$, once his cyclotomic
category is identified with the epicyclic category; see
\cite[Section 6.2]{CC8}, which uses the definition given in his later work \cite{Kaledin19}. Kaledin works with cyclotomic complexes $M$ of
abelian groups, for which he defines $\TC(M)$ by a limit over $\RF$ without the
circle. He shows that maps from $\Z$ to $M$ are computed by the cohomology of
$\Pi$ with coefficients in a functor attached to $M$, and that they agree with
$\TC(M)$ when $M$ is profinitely complete \cite[Theorem 6.5]{Kaledin}. He also
remarks that, without this completeness, the comparison requires one to modify the
definition of $\TC$, by taking homotopy fixed points for the residual action of the
circle, and leaves open the topological meaning of this change. Theorems~\ref{thm:pericyclic}
and~\ref{thm:gen} are statements of this kind for spectra, without completion,
the first for the integral topological cyclic homology of \cite{NS}, the second for
the maps from the genuine cyclotomic sphere.

\subsection{Organization of the paper}
Part~I introduces the cyclic coefficients and their derived sections
(Section~\ref{sec:dictionary}), proves compatibility with scalar extension
(Section~\ref{sec:extension}), and identifies the Fontaine coefficient
ring, specialization ideals, and Frobenius (Section~\ref{sec:fontaine}).
Section~\ref{sec:points} establishes the explicit specialization associated
with each local point, and Section~\ref{sec:curve} deduces the geometric
comparison. In our framework, the identification of the entire curve as
a scalar extension of a global ringed $\Fone$-space remains a further
question.

Part~II begins with the restriction of the pericyclic coefficient to the
cyclic category and the comparison of the derived sections of the two coefficients
(Section~\ref{sec:bridge}). Sections~\ref{sec:orbits}--\ref{sec:limit}
use the geometry of the orbits of the circle to compute the limit over
the topological category $\SRF$. Section~\ref{sec:pi} passes from that
category to the discrete category $\Pi$. In Section~\ref{sec:TC} we obtain
integral topological cyclic homology, and make the comparison with the
Fontaine coefficients of Part~I explicit. Appendices~\ref{app:spectral}
and~\ref{app:genuine} give the spectral realization and cyclic constructions,
and the details of the action of the positive integers on genuine spectra,
respectively.

\part{Local \texorpdfstring{$\Fone$}{F1}-points and Fontaine coefficients}\vspace{.08in}

\section{Absolute cyclic coefficients and derived sections}
\label{sec:dictionary}

We summarize the constructions of Appendix~\ref{app:spectral}
needed for the arithmetic application. All tensor products of spectra are derived,
and all limits are taken in the full category $\Sp$ of spectra.

\subsection{Spectral realization of monoid algebras}

For a discrete commutative monoid $M$, let $M_+$ be obtained by
adjoining a disjoint absorbing basepoint. The combinatorial algebra
$\Fone[M]$ sends a finite pointed set $K$ to $M_+\wedge K$.
Its spectral realization and extension to an ordinary commutative
ring $R$ are
\begin{equation}\label{eq:spherical}
 \Fone[M]\rightsquigarrow\Sph[M]=\Sigma^\infty_+M,
 \qquad HR\otimes_\Sph\Sph[M]\simeq H(R[M]).
\end{equation}
The last equivalence is one of commutative $HR$-algebras
by Proposition~\ref{app:prop:monoid}. Indeed, its underlying
$HR$-module is $\bigvee_{m\in M}HR$, with multiplication
induced by the monoid law. This concrete identity is the
realization statement used for the stalk $\Fone[M_p]$.

\subsection{The cyclic bar and its realization}

For a connective commutative ring spectrum $A$, form the absolute
cyclic bar
\begin{equation}\label{cyclicbar}
 Y_A:\Lambda^{\op}\longrightarrow\Sp,
 \qquad Y_A([n])=A^{\otimes_\Sph(n+1)}.
\end{equation}
Faces multiply factors, degeneracies insert the unit, and cyclic
operators rotate factors. Let $j:\Lambda^{\op}\to B\T$ denote
the groupoid completion for which $j_!$ is the realization of cyclic objects
with its circle action; it sends the cyclic operator of the object $n$ to the
rotation $-\frac1{n+1}$ (Lemma~\ref{app:lem:orientation}). It is homotopic to the
restriction of the functor $\kappa^{\op}$ of Lemma~\ref{lem:kappa}, where
$(B\T)^{\op}$ is identified with $B\T$ by the identity; this functor is
used in the comparison of Part~II.
As in Section~\ref{app:sec:cyclic}, put
\begin{equation}\label{eq:three-objects}
 E_A:=j_!Y_A,\qquad X_A:=j^*E_A.
\end{equation}
The object $E_A$ is $\THH_\Sph(A)$ with its
canonical circle action. The diagram $X_A$ is a cyclic local
system: every morphism of $\Lambda^{\op}$ acts by an equivalence.
The reflector $j^*j_!$ and its universal property are described
in Proposition~\ref{app:prop:reflection}.
In particular, writing $U$ for the functor that forgets the
circle action, one has
\begin{equation}\label{eq:fibre}
 Y_A([0])=A,\qquad X_A([0])\simeq U(E_A)\simeq\THH_\Sph(A).
\end{equation}
Since $A$ is commutative, cyclic realization gives
$E_A\in\Fun(B\T,\CAlg(\Sp))$ and
$X_A\in\Fun(\Lambda^{\op},\CAlg(\Sp))$.
Their multiplication will be essential in recovering the
specialization ideal and its powers.

\subsection{Derived sections and evaluation}\label{sect2.3}

We identify the category $\cL$ of cyclic local systems with
$\Fun(B\T,\Sp)$, with pointwise tensor product and constant
sphere unit $\mathbf1$. For a spectral diagram $X$, write
\[
 R\Gamma_\Lambda(X)=\varprojlim_{\Lambda^{\op}}X.
\]
For a cyclic local system, equation~\eqref{app:eq:limits} gives
\[
 R\Gamma_\Lambda(j^*E)\simeq E^{h\T}.
\]
We use the derived completion of \eqref{pcompl} and write
\[
 \TCm(A;\Z_p):=\bigl(\THH_\Sph(A)^{\wedge}_p\bigr)^{h\T}.
\]
This is also $\TCm(A)^{\wedge}_p$: each finite Moore spectrum
$\Sph/p^n$ is dualizable, so tensoring with it preserves limits,
and the inverse limit in $n$ commutes with homotopy fixed points.
This observation concerns completion of spectra, not ordinary
completion of their individual homotopy groups.

\begin{proposition}\label{prop:sections}
Let $A$ be a connective commutative ring spectrum. There is a
natural equivalence of commutative ring spectra
\begin{equation}\label{eq:sections}
 R\Gamma_\Lambda\bigl((X_A)^{\wedge}_p\bigr)
 \simeq\bigl(\THH_\Sph(A)^{\wedge}_p\bigr)^{h\T}
 =\TCm(A;\Z_p).
\end{equation}
Evaluation at $[0]$ corresponds to the canonical map from homotopy
fixed points to the underlying spectrum.
\end{proposition}

\begin{proof}
Objectwise completion commutes with restriction along $j$.
Apply the preceding comparison of limits to $(E_A)^{\wedge}_p$.
The comparisons preserve commutative ring structures, and the
component of the limiting cone at $[0]$ is evaluation at the
basepoint of $B\T$.
\end{proof}

The full spectrum of sections is retained: even for connective
$A$, it can have negative homotopy groups. These groups enter the
multiplication formula for ideal powers in
Corollary~\ref{cor:ideal}.

\begin{remark}
Evaluation at $[0]$ is a component of a limiting cone, not an
assertion that $[0]$ is terminal. It also differs from evaluation
along a monoid character in Section~\ref{sec:points}.
The coefficient used in \eqref{eq:sections} is the realized
local system $X_A=j^*j_!Y_A$, not the raw cyclic bar $Y_A$.
The latter would give $(j_*Y_A)^{h\T}$, involving right Kan
extension, and cannot in general replace $X_A$.
\end{remark}

\section{Scalar extension for absolute cyclic coefficients}
\label{sec:extension}

We keep the notation and conventions of
Section~\ref{sec:dictionary}. For a commutative ring spectrum $A$,
$Y_A$ denotes the absolute cyclic bar \eqref{cyclicbar},
$E_A=j_!Y_A$ its realization with circle action,
and $X_A=j^*E_A$ the corresponding cyclic local system \eqref{eq:three-objects}.
We identify cyclic local systems with objects of
$\cL=\Fun(B\T,\Sp)$, equipped with its pointwise tensor
product and unit $\mathbf1$.\vspace{.03in}

We specialize the symmetric monoidality of absolute cyclic
coefficients from equation~\eqref{app:eq:cyclic-monoidal}.
The following proposition records that the assignment
$A\mapsto X_A$, for connective commutative ring spectra
$A$, preserves tensor products and the unit.
Here, the tensor product in the source is taken over
$\Sph$, while that of cyclic local systems is computed
pointwise, and the unit in the target is the constant
sphere local system $\mathbf 1$.
Applied to extension of scalars along $\Sph\to HR$,
it identifies the coefficient implementing scalar extension with
$X_R=X_{HR}$. These statements concern the coefficients
before $p$-completion and passage to derived sections.

\begin{proposition}\label{prop:tensor}
The assignment $A\mapsto X_A$ defines a symmetric
monoidal functor from connective commutative
ring spectra to commutative algebra objects in
the category of cyclic local systems.
Under the identification of cyclic local systems
with $\cL=\Fun(B\T,\Sp)$, its monoidal structure
is given, for connective commutative ring spectra
$A$ and $B$, by natural equivalences
\begin{equation}\label{eq:tensor}
 X_{A\otimes_\Sph B}\simeq X_A\otimes_{\mathbf1}X_B,
 \qquad
 X_\Sph\simeq\mathbf1.
\end{equation}
These equivalences are compatible with
associativity, symmetry, and units.
The tensor product on the right is pointwise,
with diagonal circle action.

For the fixed ring\footnote{No perfectoid property of $R$ is used in this proposition. The statement applies to $HR$ for any ordinary commutative ring $R$.} $R=\mathcal O_C$, write $X_R=X_{HR}$.
Under these equivalences, extension of scalars along
$\Sph\to HR$ gives
\begin{equation}\label{eq:extension}
 X_{A\otimes_\Sph HR}
 \simeq X_A\otimes_{\mathbf1}X_R.
\end{equation}
Moreover, the map induced by $A\to A\otimes_\Sph HR$
corresponds to the scalar-extension map
$X_A\to X_A\otimes_{\mathbf1}X_R$.
\end{proposition}

\begin{proof}
The multiplicative comparison of Appendix~\ref{app:sec:coefficient}
is obtained by rearranging cyclic tensor powers, then using
\begin{equation}\label{natmap}
 \operatorname*{colim}_{\Delta^{\op}}(Y_A\otimes_\Sph Y_B)
 \xrightarrow{\;\sim\;}
 \left(\operatorname*{colim}_{\Delta^{\op}}Y_A\right)
 \otimes_\Sph
 \left(\operatorname*{colim}_{\Delta^{\op}}Y_B\right).
\end{equation}
The tensor product preserves colimits separately, and the
simplicial diagonal is final. Cyclic realization makes this
comparison circle-equivariant, with diagonal action, and it
respects multiplication and all monoidal coherences.
Restriction along $j$ gives \eqref{eq:tensor}; the sphere has
constant cyclic coefficient. Taking $B=HR$ gives
\eqref{eq:extension}, and naturality in $\Sph\to HR$ identifies
the corresponding scalar-extension map.
\end{proof}    

\begin{remark} Proposition~\ref{prop:tensor} identifies $X_R=X_{HR}$
as the coefficient object implementing scalar extension
in the category of cyclic local systems. Its fiber is
$\THH_{\Sph}(HR)$, and its local-system structure
encodes the canonical circle action.

Although $A\otimes_\Sph HR$ is naturally an
$HR$-algebra, the cyclic construction used here is
absolute: its tensor powers are taken over $\Sph$.
Using tensor powers over $HR$ instead would define
relative topological Hochschild homology over $HR$.
In particular, the relative cyclic bar of $HR$ over
itself is constant, so
\[
 \THH_{HR}(HR)\simeq HR
\]
with trivial circle action. This is a different
coefficient object from the absolute cyclic
coefficient used here.
\end{remark}

Let $M$ be a discrete commutative monoid, as in
Section~\ref{sec:dictionary}. Its cyclic nerve is
the cyclic set
\[
 B^{\cy}_\bullet M:\Lambda^{\op}\longrightarrow
 \mathrm{Set},
 \qquad B^{\cy}_nM=M^{n+1},
\]
whose faces multiply adjacent entries, whose
degeneracies insert the identity element, and whose
cyclic operators rotate the entries. Write
$B^{\cy}M$ for the geometric realization of its
underlying simplicial set, equipped with the
canonical circle action.

The symmetric monoidality of $\Sigma^\infty_+$
identifies the cyclic bar of $\Sph[M]$ degreewise
with $\Sigma^\infty_+B^{\cy}_\bullet M$.
Since $\Sigma^\infty_+$ preserves geometric
realizations, this gives a natural equivalence
\[
 \THH_{\Sph}(\Sph[M])
 \simeq \Sigma^\infty_+B^{\cy}M
\]
compatible with multiplication and the circle action.
Combining this identification with
\eqref{eq:spherical} and Proposition~\ref{prop:tensor}
gives
\begin{equation}\label{eq:monoid}
 \THH_{\Sph}\bigl(H(R[M])\bigr)
 \simeq
 \THH_{\Sph}(HR)\otimes_\Sph
 \Sigma^\infty_+B^{\cy}M.
\end{equation}
This is an equivalence of commutative ring spectra
with circle action, where the right-hand side
carries the diagonal action.
It separates the absolute Hochschild coefficient
of $R$ from the cyclic construction associated with $M$.

Equations~\eqref{eq:tensor}, \eqref{eq:extension}, and~\eqref{eq:monoid}
describe the coefficients before $p$-completion and
passage to derived sections. These subsequent
operations retain commutative ring structures and
their functoriality, but they do not in general
preserve the tensor products appearing in those
equivalences. Thus the displayed tensor decompositions
do not by themselves give tensor decompositions
of $\TCm$.
Nevertheless, the inclusion of constants $R\to R[M]$
induces a natural map of commutative ring spectra
\[
 \TCm(R;\Z_p)\longrightarrow\TCm(R[M];\Z_p).
\]
Likewise, a monoid homomorphism
$\chi:M\to(R,\cdot)$ induces the $R$-algebra map
\[
 \operatorname{ev}_{\chi}:R[M]\longrightarrow R,
 \qquad
 \sum_m r_m e_m\longmapsto\sum_m r_m\chi(m),
\]
where $e_m$ denotes the monoid basis element
corresponding to $m$. Functoriality then gives
\[
 \TCm(R[M];\Z_p)\longrightarrow\TCm(R;\Z_p).
\]
These are the maps on completed derived sections
used in the point-specialization construction of
Section~\ref{sec:points}.

\section{Fontaine coefficients, specialization, and Frobenius}
\label{sec:fontaine}

We retain the arithmetic notation of the Introduction, in particular
$R=\mathcal O_C$, $F=C^\flat$, and $A_F=W(\mathcal O_F)$.
The completed derived sections $\mathcal T_R$ and their
degree-zero ring $\Ac_R$ were defined in \eqref{Acyc},
and the evaluation map
$\varepsilon_R:\Ac_R\to R$ in
\eqref{eq:intro-evaluation}.

Section~\ref{sec:dictionary} provided the underlying
homotopical construction; in particular,
Proposition~\ref{prop:sections}, applied to $A=HR$,
identifies $\mathcal T_R$ with $\TCm(R;\Z_p)$,
compatibly with evaluation.\vspace{.03in}

This section applies the established perfectoid calculation
\cite{BMS}, as recalled in \cite[Section 3]{Hesselholt22}, to
prove assertions~(3) and~(4) of Theorem~\ref{thm:main}.
Theorem~\ref{thm:fontaine} identifies the coefficient
ring and its evaluation map with Fontaine's ring
and specialization map.
Corollary~\ref{cor:ideal} recovers the specialization
ideal and its powers from graded multiplication.
Finally, Proposition~\ref{prop:frobenius} constructs
the endomorphism $\Phi_R$ from the cyclotomic comparison
maps and identifies it with Witt Frobenius, completing
the identification of the coefficient data of
\eqref{eq:intro-package}.

\subsection{The coefficient ring and the specialization ideal}

Set
\begin{equation}\label{eq:evaluation}
 I_R:=\ker\bigl(\varepsilon_R:\Ac_R\longrightarrow R\bigr),
\end{equation}
where $\varepsilon_R$ is the evaluation map
of~\eqref{eq:intro-evaluation}.

On the arithmetic side, the identification
$R=\mathcal O_C$ gives
\[
 R^\flat:=\varprojlim_{x\mapsto x^p}R/pR
 \cong\mathcal O_F.
\]
Using this identification, we write
\[
 \Ainf(R):=W(R^\flat)=A_F,
 \qquad
 \theta_R=\theta_C:\Ainf(R)\longrightarrow R.
\]
Thus $\theta_R$ denotes the same Fontaine
homomorphism as in the Introduction, with
notation emphasizing the valuation ring $R$.\vspace{.03in}

The following theorem establishes the ring and
specialization-map comparison in assertion~(3)
of Theorem~\ref{thm:main}. It also records the graded
homotopy calculation needed to recover the ideal
and its powers in assertion~(4).
The comparison is an application of the perfectoid
calculation of Bhatt--Morrow--Scholze to the
coefficient construction of Section~\ref{sec:dictionary}.\vspace{.03in}

The classes $u$ and $v$ appearing below are
generators of the degree $2$ and degree $-2$
homotopy groups. Their product relates these
two degrees to the specialization ideal in
degree zero.

\begin{theorem}
\label{thm:fontaine}
For $R=\mathcal O_C$, there is a canonical isomorphism
of rings $\Ac_R\cong\Ainf(R)$ under which
$\varepsilon_R$ agrees with Fontaine's homomorphism
$\theta_R$. Equivalently, there is an isomorphism
\begin{equation}\label{eq:pair}
 (\Ac_R\xrightarrow{\varepsilon_R}R)
 \cong
 (\Ainf(R)\xrightarrow{\theta_R}R),
\end{equation}
whose component on $R$ is the identity.

After choosing generators
$u\in\pi_2\mathcal T_R$ and
$v\in\pi_{-2}\mathcal T_R$ as $\Ainf(R)$-modules, their product
$\xi:=uv\in\Ainf(R)$ is a non-zero-divisor generating
$\ker\theta_R$. With these choices,
\begin{equation}\label{eq:graded}
 \pi_*\mathcal T_R
 \cong \Ainf(R)[u,v]/(uv-\xi),
 \qquad |u|=2,\quad |v|=-2.
\end{equation}
\end{theorem}

The relation $uv=\xi$ expresses how multiplication
between these two homotopy groups recovers that ideal.
The generators $u$, $v$, and $\xi$ are not canonical;
the multiplication pairing and its image are intrinsic.

\begin{proof}
Proposition~\ref{prop:sections}, applied to $A=HR$,
gives a natural equivalence of commutative ring spectra
\[
 \mathcal T_R\simeq\TCm(R;\Z_p).
\]
Under this equivalence, evaluation at $[0]$ becomes
the canonical map
\[
 \TCm(R;\Z_p)\longrightarrow
 \THH_{\Sph}(HR)^{\wedge}_p
\]
from homotopy fixed points to the underlying spectrum.
The induced map on degree-zero homotopy groups is precisely
$\varepsilon_R$, using the identification
$\pi_0(\THH_{\Sph}(HR)^{\wedge}_p)\cong R$.

Since $R=\mathcal O_C$ is perfectoid, the calculation
of \cite[Theorem 6.1 and Proposition 6.2]{BMS} applies.
In the notation of that reference, $\THH(R;\Z_p)$
denotes the spectrum $\THH_{\Sph}(HR)^{\wedge}_p$
used here. The calculation provides a canonical
identification
\[
 \pi_0\TCm(R;\Z_p)\cong\Ainf(R)
\]
under which the degree-zero map to
$\pi_0\THH(R;\Z_p)=R$ is Fontaine's homomorphism
$\theta_R$. Transporting this identification along
the preceding equivalence proves \eqref{eq:pair}.

More precisely, compatible choices of generators
give presentations
\[
 \pi_*\TCm(R;\Z_p)
 \cong\Ainf(R)[u,v]/(uv-\xi),
 \qquad
 \pi_*\THH(R;\Z_p)\cong R[\bar u],
\]
where $|u|=|\bar u|=2$, $|v|=-2$, and $\xi$
generates $\ker\theta_R$. In these presentations,
the evaluation map acts by
\[
 a\longmapsto\theta_R(a)\quad(a\in\Ainf(R)),
 \qquad u\longmapsto\bar u,\qquad v\longmapsto0.
\]
The generator $\xi$ is a non-zero-divisor, as holds
for every generator of the kernel of Fontaine's map for the perfectoid
valuation ring $R$.
Transporting the graded presentation to
$\pi_*\mathcal T_R$ proves~\eqref{eq:graded} for these generators.
By the presentation, these modules are free of rank one on $u$ and $v$,
so any other generators of the $\Ainf(R)$-modules $\pi_2\mathcal T_R$
and $\pi_{-2}\mathcal T_R$ are of the form $\alpha u$ and $\beta v$,
with $\alpha,\beta$ units of $\Ainf(R)$. Their product
$\alpha\beta\xi$ still generates $\ker\theta_R$ and is a
non-zero-divisor, and \eqref{eq:graded} holds with
$\alpha\beta\xi$ in place of $\xi$.
\end{proof}

Using the identification of Theorem~\ref{thm:fontaine},
we may write elements of $\Ac_R$ as Witt vectors.
Since $R^\flat$ is perfect, every element of
$\Ainf(R)=W(R^\flat)$ has a unique $p$-adically
convergent expansion
\[
 a=\sum_{n\geq0}p^n[a_n],\qquad a_n\in R^\flat,
\]
where $[a_n]$ denotes the Teichm\"uller representative.
Under this identification, evaluation is given by
\[
 \varepsilon_R(a)
 =\theta_R(a)
 =\sum_{n\geq0}p^n a_n^\sharp.
\]
Here $(-)^\sharp:R^\flat\to R$ is the multiplicative
untilting map associated with the fixed field $C$.
The sum on the right converges in the $p$-adically
complete ring $R$.

The map $\varepsilon_R$ was constructed from evaluation
of derived sections before making this identification
with Witt vectors. The theorem identifies that map
with specialization to the fixed untilt $R=\mathcal O_C$.

\begin{remark} The full spectrum-valued coefficient is essential to
this comparison. If $(X_R)^{\wedge}_p$ were replaced
by the constant cyclic local system with value $HR$,
its derived sections would be $(HR)^{h\T}$ for the
trivial circle action. Their degree-zero homotopy
group would be
\[
 \pi_0\bigl((HR)^{h\T}\bigr)
 \cong H^0(B\T;R)
 \cong R.
\]
Thus this replacement would recover $R$ in degree
zero, rather than
$\Ainf(R)=W(R^\flat)=W(\mathcal O_F)$.

For the actual coefficient, the homotopy fixed point
spectral sequence has terms
\[
 E_2^{s,t}
 =H^s\bigl(B\T;\pi_t(\THH_{\Sph}(HR)^{\wedge}_p)\bigr),
\]
with total homotopy degree $t-s$.
Consequently, positive-degree homotopy groups of
$\THH_{\Sph}(HR)^{\wedge}_p$ can contribute to
degree-zero homotopy fixed points through terms
with $t=s$. The perfectoid calculation determines
the resulting filtration, extensions, and
multiplication. Passing to degree-zero coefficients
before taking derived sections would discard this
information.
\end{remark}

The graded calculation now identifies the specialization
ideal and its powers directly from multiplication on
$\mathcal T_R$. The following corollary proves
assertion~(4) of Theorem~\ref{thm:main};
it also gives an exact sequence presenting the
specialization map.

\begin{corollary}
\label{cor:ideal}
Let $I_R=\ker\varepsilon_R$. Multiplication on
$\mathcal T_R$ induces an exact sequence of ordinary
$\Ac_R$-modules
\begin{equation}\label{eq:ideal}
 0\longrightarrow
 \pi_2\mathcal T_R\otimes_{\Ac_R}\pi_{-2}\mathcal T_R
 \xrightarrow{\mathrm{mult}}\Ac_R
 \xrightarrow{\varepsilon_R}R\longrightarrow0,
\end{equation}
where $R$ is regarded as an $\Ac_R$-module through
$\varepsilon_R$.
For every $n\geq1$,
\begin{equation}\label{eq:powers}
 I_R^n=\im\left(
 \pi_{2n}\mathcal T_R\otimes_{\Ac_R}\pi_{-2n}\mathcal T_R
 \xrightarrow{\mathrm{mult}}\Ac_R
 \right).
\end{equation}
The tensor products are ordinary module tensor products.
The multiplication maps and their images are defined
without choosing generators.
\end{corollary}

\begin{proof}
Use Theorem~\ref{thm:fontaine} to identify
$\Ac_R$ with $\Ainf(R)$ and $\varepsilon_R$ with
$\theta_R$. Choose a graded presentation as in
\eqref{eq:graded}. Then $I_R=(\xi)$.

For each $n\geq1$, the homogeneous components in
degrees $2n$ and $-2n$ are
\[
 \pi_{2n}\mathcal T_R=\Ainf(R)\,u^n,
 \qquad
 \pi_{-2n}\mathcal T_R=\Ainf(R)\,v^n.
\]
Indeed, the relation $uv=\xi$ reduces every monomial
of degree $2n$ to a scalar multiple of $u^n$, and
every monomial of degree $-2n$ to a scalar multiple
of $v^n$; the graded presentation shows that these
components are free of rank one.

Their ordinary tensor product is therefore free
of rank one, generated by $u^n\otimes v^n$.
Multiplication sends this generator to
\[
 u^nv^n=(uv)^n=\xi^n.
\]
Its image is consequently
$(\xi^n)=I_R^n$, proving \eqref{eq:powers}.

For $n=1$, this multiplication map identifies with
multiplication by $\xi$ on $\Ainf(R)$. It is
injective because $\xi$ is a non-zero-divisor,
and its image is $\ker\theta_R$.
Since Fontaine's map $\theta_R$ is surjective,
the sequence \eqref{eq:ideal} is exact.

Finally, the multiplication maps are defined by
the ring spectrum $\mathcal T_R$ itself. The chosen
generators are used only to compute their images
and verify exactness; the maps and their images
are independent of these choices.
\end{proof}

The specialization map $\varepsilon_R$ therefore
defines a closed immersion
\[
 \Spec R\hookrightarrow\Spec\Ac_R.
\]
Under the coefficient comparison, its defining ideal
$I_R$ is generated by the non-zero-divisor $\xi$;
hence this closed immersion is an effective Cartier
divisor. Corollary~\ref{cor:ideal} recovers both
$I_R$ and its powers from multiplication on the
graded homotopy ring of $\mathcal T_R$, without
choosing a generator. Thus the completed derived
cyclic coefficient determines the specialization
divisor together with its ideal-adic filtration.

The exact sequence \eqref{eq:ideal} is a statement
about ordinary $\Ac_R$-modules. It does not assert
a fiber sequence involving $\mathcal T_R$ and its
individual homotopy groups.

\subsection{Cyclotomic structure and the Frobenius endomorphism} 

The circle action on absolute topological Hochschild homology
suffices for the construction of $\mathcal T_R$ and the
specialization ideal discussed above. To construct the
endomorphism $\Phi_R$ appearing in Theorem~\ref{thm:main}, we also use the canonical cyclotomic structure.\vspace{.03in}

We use the Tate-diagonal construction of cyclotomic Frobenius
and the completed comparison of Sections~\ref{app:sec:frobenius}--\ref{app:sec:comparison};
the underlying results are
\cite[Definition II.1.1, Lemma II.4.2, Section III.2, and Construction IV.2.1]{NS}.
For $E=\THH_\Sph(HR)$ and the subgroup $G_p\subset\T$ of
order $p$ (the group $C_p$ of the Introduction), cyclotomic Frobenius is a map
\[
 \varphi_p:E\longrightarrow E^{tG_p}.
\]
The residual $\T/G_p$-action on the target is transported to
$\T$ by $[z]\mapsto z^p$; with this convention the map is
equivariant. The construction is multiplicative and natural,
so the scalar-extension and point-evaluation maps are compatible with it.

Because $HR$ is connective, $E$ is bounded below. The Tate
comparison therefore identifies
\[
 \TP(R;\Z_p):=(E^{t\T})^{\wedge}_p
 \simeq (E^{tG_p})^{h\T}.
\]
Taking homotopy fixed points of $\varphi_p$ and factoring through
derived $p$-completion gives $\varphi_{\mathrm{cyc}}$.
Completing the canonical map $E^{h\T}\to E^{t\T}$ gives
$\mathrm{can}$. Thus there are natural maps of commutative ring
spectra
\[
 \mathrm{can},\ \varphi_{\mathrm{cyc}}:
 \TCm(R;\Z_p)\longrightarrow\TP(R;\Z_p).
\]
The first uses the circle action; the second uses the additional
cyclotomic structure. These are the maps used below.

\begin{remark} The bounded-below condition is required for the comparison in \cite[Lemma II.4.2]{NS}. Here it follows from connectivity of $HR$.
Only $\varphi_{\mathrm{cyc}}$ needs that comparison to reach
$\TP(R;\Z_p)$. This also distinguishes the two maps clearly: $\mathrm{can}$ comes from the fixed-point-to-Tate comparison, whereas $\varphi_{\mathrm{cyc}}$ uses the extra cyclotomic structure.
\end{remark}

The following proposition constructs the Frobenius
automorphism $\Phi_R$ announced in the Introduction.
Together with Theorem~\ref{thm:fontaine}, it completes
the identification of the coefficient data in
assertion~(3) of Theorem~\ref{thm:main}.
We use Proposition~\ref{prop:sections} to identify
$\Ac_R$ with $\pi_0\TCm(R;\Z_p)$.

\begin{proposition}
\label{prop:frobenius}
Let $R=\mathcal O_C$ as above. The canonical comparison
induces an isomorphism of rings
\[
 \pi_0\mathrm{can}:
 \Ac_R\xrightarrow{\;\sim\;}\pi_0\TP(R;\Z_p).
\]
Consequently, the cyclotomic structure defines a ring
endomorphism
\[
 \Phi_R:=
 (\pi_0\mathrm{can})^{-1}
 \circ\pi_0\varphi_{\mathrm{cyc}}:
 \Ac_R\longrightarrow\Ac_R.
\]
Under the canonical identification
$\Ac_R\cong \Ainf(R)=W(R^\flat)$
of Theorem~\ref{thm:fontaine}, this endomorphism agrees
with Witt Frobenius. In particular, $\Phi_R$ is an
automorphism, and the identification extends to the
coefficient data in~\eqref{eq:intro-package}.
\end{proposition}

\begin{proof}
By Proposition~\ref{prop:sections}, we identify
$\Ac_R$ with $\pi_0\TCm(R;\Z_p)$.
The perfectoid calculation of
\cite[Propositions 6.2--6.3]{BMS} gives canonical
ring isomorphisms
\[
 \alpha_R:\Ac_R\xrightarrow{\;\sim\;}A_{\mathrm{inf}}(R),
 \qquad
 \beta_R:\pi_0\TP(R;\Z_p)
          \xrightarrow{\;\sim\;}A_{\mathrm{inf}}(R),
\]
where $\alpha_R$ is the identification in
Theorem~\ref{thm:fontaine}. With respect to these
identifications, the two maps satisfy
\[
 \beta_R\circ\pi_0\mathrm{can}=\alpha_R,
 \qquad
 \beta_R\circ\pi_0\varphi_{\mathrm{cyc}}
       =\varphi\circ\alpha_R,
\]
where $\varphi$ denotes Witt Frobenius on
$\Ainf(R)=W(R^\flat)$.

The first identity shows that $\pi_0\mathrm{can}$
is an isomorphism. Consequently, $\Phi_R$ is defined,
and the two identities give
\[
 \alpha_R\circ\Phi_R=\varphi\circ\alpha_R.
\]
Since $R^\flat$ is perfect, its Frobenius is an
automorphism. Witt Frobenius on $W(R^\flat)$ is
therefore also an automorphism, so the same holds
for $\Phi_R$.

Finally, Theorem~\ref{thm:fontaine} identifies
$\varepsilon_R$ with $\theta_R$, and hence $I_R$
with $\ker\theta_R$. Together with the Frobenius
compatibility just proved and the identification
$A_{\mathrm{inf}}(R)=A_F$, this gives
\eqref{eq:intro-package}. All these identifications
are natural.
\end{proof}

The automorphism $\Phi_R$ acts on the coefficient ring;
it is not required to preserve the specialization ideal
$I_R=\ker\varepsilon_R$. More precisely,
\[
 \Phi_R(I_R)
   =\ker\bigl(\varepsilon_R\circ\Phi_R^{-1}\bigr).
\]
Under the identification with $A_{\mathrm{inf}}(R)$,
this identity becomes
\[
 \varphi(\ker\theta_R)
   =\ker\bigl(\theta_R\circ\varphi^{-1}\bigr).
\]
Thus Frobenius transports the specialization ideal to
the ideal of the Frobenius-transformed specialization
map. The identification in~\eqref{eq:intro-package}
records both the specialization and Frobenius; it does
not assert that Frobenius preserves the specialization.

\begin{remark}
Frobenius need not preserve the specialization
ideal. Indeed, choose compatible $p$-power roots
of $p$ in $C$, and let $p^\flat\in R^\flat$
be the resulting element, so that
$(p^\flat)^\sharp=p$.
Then
\[
 \zeta:=[p^\flat]-p\in\ker\theta_R,
 \qquad
 \theta_R(\varphi(\zeta))=p^p-p\ne0.
\]
Thus $\varphi(\ker\theta_R)\ne\ker\theta_R$.
\end{remark}

The monoid endomorphism $T^a\mapsto T^{pa}$ of $M=M_p$ induces
an $HR$-algebra endomorphism
\[
 f:H(R[M])\longrightarrow H(R[M]).
\]
If $i:HR\to H(R[M])$ denotes the scalar inclusion,
then $f\circ i=i$. Write $i_*$ and $f_*$ for the maps induced by
functoriality of $\TCm(-;\Z_p)$.
The identity $f\circ i=i$ gives
\[
 f_*\circ i_*=i_*.
\]
Moreover, the augmentation $H(R[M])\to HR$ sending
every monoid element to $1$ is a retraction of $i$.
Consequently, $\pi_0 i_*$ identifies $\Ac_R$ with
a subring of $\pi_0\TCm(R[M];\Z_p)$, and $\pi_0 f_*$
acts as the identity on this subring.
Thus the monoid endomorphism alone does not produce
the Witt Frobenius $\Phi_R$ on the scalar coefficients;
the latter is obtained from the cyclotomic structure
as in Proposition~\ref{prop:frobenius}.

\subsection*{The Fontaine ring before taking \texorpdfstring{$\mathbf{TC}$}{TC}}

The completed derived sections of the cyclic coefficient $X_R$
give $\mathcal T_R$ and $\Ac_R=\Ainf(R)$. Taking the homotopy
equalizer of the canonical map and the cyclotomic Frobenius map gives
completed topological cyclic homology. By
Section~\ref{app:sec:comparison}, applied to the connective ring
spectrum $HR$, there is a fiber sequence of spectra
\[
 \mathrm{TC}(R;\Z_p)\longrightarrow\TCm(R;\Z_p)
 \xrightarrow{\ \mathrm{can}-\varphi_{\mathrm{cyc}}\ }
 \TP(R;\Z_p).
\]
Here $\mathrm{TC}(R;\Z_p)$ denotes derived $p$-completion of
integral topological cyclic homology.

The perfectoid calculation \cite[Propositions 6.2--6.3]{BMS}
gives $\pi_1\TP(R;\Z_p)=0$. Hence the long exact sequence,
together with Proposition~\ref{prop:frobenius}, identifies
\[
 \pi_0\mathrm{TC}(R;\Z_p)
 \cong\ker(1-\varphi:\Ainf(R)\to\Ainf(R))=\Z_p.
\]
For the last equality, uniqueness of the expansion
$\sum_{n\geq0}p^n[a_n]$ shows that Frobenius fixes a Witt vector
exactly when every $a_n$ satisfies $a_n^p=a_n$. In the domain
$\mathcal O_F$, these elements are precisely $\mathbb F_p$.
The induced map to cyclic sections is the inclusion
$\Z_p\hookrightarrow\Ainf(R)$, not a quotient of the Fontaine ring.

For the geometric construction we retain the cyclic coefficient,
its multiplication, and the cyclotomic comparison supplied by
$\THH$. Passing to $\mathrm{TC}$ is a further operation;
it does not replace these coefficient data. In particular, the statement
above does not identify the entire spectrum $\mathrm{TC}(R;\Z_p)$
with $H\Z_p$. In Part~II, the passage from $\TCm$ to $\TC$ is realized
as the passage from sections over $\Lambda^{\op}$ to sections over $\Pi$,
as in Corollary~\ref{cor:fontaine-pericyclic}.

\section{Cyclic coefficients of the original local points}
\label{sec:points}

This section proves the local-point compatibility at the center
of Theorem~\ref{thm:intro}. We retain the notation of the preceding
sections, in particular $R=\mathcal O_C$, $F=C^\flat$, and
$A_F=W(\mathcal O_F)$, and specialize to the local monoid $M_p$.
Proposition~\ref{prop:local} identifies
the degree-zero completed cyclic coefficients of
$R[M_p]$ with the Witt vectors of the tilt of its
$p$-adic completion, and describes the maps induced
by monoid characters.

We then construct an element $\eta$ whose evaluations
define the ideals $I_x\subset A_F$.
Theorem~\ref{thm:untilt} identifies the corresponding
quotients with the valuation rings of the marked
untilts associated with the nontrivial local points, and describes
the effects of the $\Z_p^\times$-action and
Frobenius on these ideals.
In this comparison, the fixed untilt $C$ supplies
the scalar coefficients, whereas the evaluated
ideals may define different marked untilts.

Set $M=M_p=\mathbb Z[1/p]_{\geq0}$, so that
$R[M]=R[T^{1/p^\infty}]$, where
\[
 R[T^{1/p^\infty}]
 :=\bigcup_{m\geq0}R[T^{1/p^m}].
\]
Define
\[
S:=\varprojlim_{n\geq1}R[M]/p^nR[M].
\]
We denote this $p$-adically completed monoid algebra
by $R\langle T^{1/p^\infty}\rangle$.
Thus the angle brackets signify $p$-adic completion
of the polynomial algebra containing all compatible
$p$-power roots of $T$.
This is a $p$-torsion-free integral perfectoid ring.
Moreover, $S$ is the ring of power-bounded elements of
$C\langle T^{1/p^\infty}\rangle:=S[1/p]$, the perfectoid Tate algebra of
\cite[Proposition 5.20]{Scholze}.
Its tilt is
\[
 S^\flat:=\varprojlim_{y\mapsto y^p}S/pS
 \cong\mathcal O_F\langle t^{1/p^\infty}\rangle.
\]
Here
\[
 t=(T\bmod p,\ T^{1/p}\bmod p,\
                  T^{1/p^2}\bmod p,\ldots)\in S^\flat.
\]
The angle brackets on the characteristic-$p$ side
denote the $\varpi_F$-adic completion of
$\mathcal O_F[t^{1/p^\infty}]$, where
$\varpi_F\in\mathcal O_F$ satisfies
$0<|\varpi_F|<1$. This completion is independent
of that choice, since all such elements define
the same topology.
The perfectoid property and the description of the
tilt follow from the standard perfectoid Tate-algebra
calculation \cite[Proposition 5.20]{Scholze}.

\begin{proposition}
\label{prop:local}
Let $R=\mathcal O_C$, let $M=M_p$, and let
$S=R\langle T^{1/p^\infty}\rangle$ be the
$p$-adic completion of $R[M]$.
The completion map $R[M]\to S$ induces an equivalence
of commutative ring spectra, and a canonical
identification of degree-zero rings,
\begin{equation}\label{eq:local}
 \TCm(R[M];\Z_p)\simeq\TCm(S;\Z_p),
 \qquad
 \pi_0\TCm(R[M];\Z_p)\cong W(S^\flat).
\end{equation}
Let $\chi:M\to(R,\cdot)$ be a unital monoid
homomorphism. It determines an element
\[
 x:=\bigl(\chi(1)\bmod p,\,
          \chi(1/p)\bmod p,\,
          \chi(1/p^2)\bmod p,\ldots\bigr)
 \in R^\flat=\mathcal O_F.
\]
The associated $R$-algebra map
$R[M]\to R$, given by $T^a\mapsto\chi(a)$,
extends uniquely to a continuous $R$-algebra map
\[
\operatorname{ev}_\chi:S\longrightarrow R.
\]
Its tilt is the continuous $\mathcal O_F$-algebra map
\[
 \operatorname{ev}_\chi^\flat:
 S^\flat\longrightarrow\mathcal O_F,
 \qquad t^a\longmapsto x^a
 \quad(a\in M).
\]
Under~\eqref{eq:local} and the canonical identification
$\pi_0\TCm(R;\Z_p)\cong A_F$, the map induced by
$\operatorname{ev}_\chi$ on degree-zero negative
topological cyclic homology is
\begin{equation}\label{eq:teich}
 W(\operatorname{ev}_\chi^\flat):
 W(S^\flat)\longrightarrow A_F,
 \qquad [t^a]\longmapsto[x^a].
\end{equation}
This is a homomorphism of $A_F$-algebras, where
the scalar structure on $W(S^\flat)$ is induced by
$\mathcal O_F\to S^\flat$.
Here brackets denote Teichm\"uller representatives.
\end{proposition}

\begin{proof}
Set $B=R[M]$. As recalled above, $S$ is an integral
perfectoid ring with
$S^\flat\cong\mathcal O_F\langle t^{1/p^\infty}\rangle$.

Since $B$ is free as an $R$-module and $R$ is
$p$-torsion-free, $B$ is $p$-torsion-free.
Its $p$-adic completion $S$ is also $p$-torsion-free,
and the completion map induces an isomorphism
\[
 B/pB\xrightarrow{\;\sim\;}S/pS.
\]
Consequently, the induced map of spectra $HB\to HS$
is an equivalence modulo $p$: its cofiber becomes
zero after tensoring with the Moore spectrum
$\Sph/p$.

Equivalences modulo $p$ are preserved by derived
tensor products and geometric realization.
Applying this observation degreewise to the absolute
cyclic bar constructions, and then realizing, shows
that
\[
 \THH_{\Sph}(HB)\longrightarrow\THH_{\Sph}(HS)
\]
is an equivalence modulo $p$, compatibly with the
circle actions. Derived $p$-completion therefore
gives an equivalence
\[
 \bigl(\THH_{\Sph}(HB)\bigr)^{\wedge}_p
 \xrightarrow{\;\sim\;}
 \bigl(\THH_{\Sph}(HS)\bigr)^{\wedge}_p.
\]
Taking homotopy fixed points yields an equivalence
\[
 \TCm(B;\Z_p)\xrightarrow{\;\sim\;}\TCm(S;\Z_p).
\]
These maps preserve the commutative ring structures.
The perfectoid calculation
\cite[Proposition 6.2]{BMS} gives the canonical
identification
\[
 \pi_0\TCm(S;\Z_p)\cong W(S^\flat),
\]
proving~\eqref{eq:local}.

The character $\chi$ induces an $R$-algebra map
$B\to R$. This map is $p$-adically continuous and
extends uniquely to $\operatorname{ev}_\chi:S\to R$,
since $R$ is $p$-adically complete.
By the definitions of $t$ and $x$, the induced
map on tilts sends $t$ to $x$ and, more generally,
$t^a$ to $x^a$. It fixes $\mathcal O_F$, since
$\operatorname{ev}_\chi$ is an $R$-algebra map.
The identification of \cite[Proposition 6.2]{BMS} is natural in the
perfectoid ring \cite[Theorem 1.6 and the proof of Proposition 6.2]{BMS}, so that the square
\[
 \begin{array}{ccc}
 \pi_0\TCm(S;\Z_p)&\longrightarrow&\pi_0\TCm(R;\Z_p)\\[2pt]
 \downarrow\scriptstyle{\cong}&&\downarrow\scriptstyle{\cong}\\[2pt]
 W(S^\flat)&\xrightarrow{\ W(\operatorname{ev}_\chi^\flat)\ }&A_F
 \end{array}
\]
commutes, where the upper arrow is induced by $\operatorname{ev}_\chi$. The
induced degree-zero map is therefore
$W(\operatorname{ev}_\chi^\flat)$.
This proves~\eqref{eq:teich} and its compatibility
with the $A_F$-algebra structures.
\end{proof}

\begin{remark} Here $p$-torsion-freeness has a specific role: it lets the ordinary quotient $B / p B$ compute the homotopy of the spectral cofiber $H B / p$, with no additional degree-one term. We do not need to assume that $B \rightarrow S$ is flat, because all spectral tensor products are derived.

The identification with Witt vectors and its naturality are supplied by the perfectoid calculation in \cite[Proposition 6.2]{BMS} and its proof.
\end{remark}

Recall from the Introduction that the local-point
parameters lie in
\[
 D_F=1+\mathfrak m_F,
 \qquad
 D_F^\times=D_F\setminus\{1\}.
\]
For $x\in D_F$, define the unital monoid character
\[
 \chi_x:M_p\longrightarrow(R,\cdot),
 \qquad a\longmapsto(x^a)^\sharp,
\]
where $(-)^\sharp:\mathcal O_F\to R$ is the
multiplicative untilting map for the fixed untilt $C$.
The element of $R^\flat=\mathcal O_F$ associated
with $\chi_x$ in Proposition~\ref{prop:local}
is precisely $x$.

The element which the local points evaluate is the following. Let
$\Phi_p(Y)=1+Y+\cdots+Y^{p-1}$ be the $p$-th cyclotomic polynomial. In an
integral domain of characteristic zero, an element $y$ with $\Phi_p(y)=0$ is a
primitive $p$-th root of unity. We apply $\Phi_p$ to the Teichm\"uller
element $[t^{1/p}]$: in the quotient of $A_F$ by the ideal which an evaluation of the resulting
element generates, the image of $[x^{1/p}]$ is then a root of $\Phi_p$, and for
$x\neq1$ this is how
the evaluations produce the untilts of Theorem~\ref{thm:untilt}. We thus
consider the element
\begin{equation}\label{eq:delta}
 \eta:=\Phi_p\bigl([t^{1/p}]\bigr)=\sum_{i=0}^{p-1}[t^{i/p}]
 \in W(S^\flat).
\end{equation}
Its image under the evaluation map
$W(\operatorname{ev}_{\chi_x}^\flat)$ is
\begin{equation}\label{eq:xi}
 \xi_x:=\sum_{i=0}^{p-1}[x^{i/p}]
 \in A_F,
 \qquad I_x:=(\xi_x)\subset A_F.
\end{equation}
The formula for $\xi_x$ is the one used in
\cite[Proposition 3.12]{CC4}. The comparison above realizes
these elements as evaluations of a single element of the local
cyclic coefficient ring, through the maps induced by the original
local-point characters.\vspace{.05in}

The following theorem establishes the marked-untilt
assertion of Theorem~\ref{thm:intro}: for
$x\in D_F^\times$, the evaluated ideal $I_x$
recovers the marked untilt associated with $x$.
It also identifies $I_x$ with the intrinsic
specialization ideal obtained by applying the cyclic
coefficient construction to that untilt, and describes
the effects of the $\Z_p^\times$-action and
Frobenius on these ideals.\vspace{.03in}

\begin{theorem}
\label{thm:untilt}
For $x\in D_F^\times$, let
\[
 \xi_x=\sum_{i=0}^{p-1}[x^{i/p}],
 \qquad I_x=(\xi_x)\subset A_F.
\]
The quotient
\[
 R_x:=A_F/I_x
\]
is the complete valuation ring of an algebraically
closed mixed-characteristic perfectoid field
$C_x:=R_x[1/p]$, equipped with a canonical marking
$C_x^\flat\simeq F$.
This is the marked untilt assigned to $x$ in
\cite[Proposition 3.12]{CC4}.

Let
\[
 q_x:A_F\longrightarrow R_x
\]
denote the quotient map. Under the marking
$C_x^\flat\simeq F$, this is Fontaine's
specialization map for $R_x$.
Applying the cyclic coefficient construction to $R_x$
gives a canonical isomorphism
\[
 \bigl(\Ac_{R_x}
       \xrightarrow{\varepsilon_{R_x}}R_x\bigr)
 \cong
 \bigl(A_F\xrightarrow{q_x}R_x\bigr),
\]
whose component on $R_x$ is the identity.
In particular, it identifies
$I_{R_x}:=\ker\varepsilon_{R_x}$ with $I_x$, giving
\[
 (\Ac_{R_x},I_{R_x})\cong(A_F,I_x).
\]

Moreover, with $\varphi$ denoting Witt Frobenius
on $A_F$, one has
\begin{equation}\label{eq:symmetry}
 I_{x^u}=I_x
 \quad(u\in\Z_p^\times),
 \qquad
 I_{x^{p^n}}=\varphi^n(I_x)
 \quad(n\in\mathbb Z).
\end{equation}
The fibers of the assignment $x\mapsto I_x$ on
$D_F^\times$ are precisely the
$\Z_p^\times$-orbits: for $x,y\in D_F^\times$,
\[
 I_x=I_y
 \quad\Longleftrightarrow\quad
 y=x^u\ \text{for some }u\in\Z_p^\times.
\]
\end{theorem}

\begin{proof}
Write the unique Teichm\"uller expansion
\[
 \xi_x=\sum_{n\geq0}p^n[c_n],
 \qquad c_n\in\mathcal O_F.
\]
Reduction modulo $p$ gives
\[
 c_0=\sum_{i=0}^{p-1}x^{i/p}
     =(x^{1/p}-1)^{p-1},
\]
using the identity
$\sum_{i=0}^{p-1}Y^i=(Y-1)^{p-1}$
in characteristic $p$. Since $x\in D_F^\times$,
\[
 0<|c_0|=|x-1|^{(p-1)/p}<1.
\]
Let $k_F=\mathcal O_F/\mathfrak m_F$.
Under $W(\mathcal O_F)\to W(k_F)$, each
$[x^{i/p}]$ maps to $1$, so $\xi_x$ maps to $p$.
Uniqueness of Teichm\"uller expansions implies
$\overline{c_1}=1$. Thus $c_1$ is a unit, and
$\xi_x$ is distinguished.

The untilting theorem
\cite[Proposition 16]{Lurie3} identifies
$R_x=A_F/(\xi_x)$ with the complete valuation ring
of a perfectoid field, canonically marked by
$C_x^\flat\simeq F$. Since $c_0\ne0$, $R_x$ is
$p$-torsion-free, and its fraction field
$C_x=R_x[1/p]$ has characteristic zero.
Under this marking, the quotient map
$q_x:A_F\to R_x$ is Fontaine's specialization map.
Moreover, $F$ is algebraically closed, so the tilting
equivalence for finite extensions implies that
$C_x$ has no nontrivial finite extensions.
Since $C_x$ has characteristic zero, it is
algebraically closed.

For $n\geq0$, put
\[
 \zeta_{p^n,x}:=q_x([x^{1/p^n}]).
\]
Multiplicativity of Teichm\"uller representatives gives
$\zeta_{p^{n+1},x}^{\,p}=\zeta_{p^n,x}$.
The equality $q_x(\xi_x)=0$ says
\[
 1+\zeta_{p,x}+\cdots+\zeta_{p,x}^{p-1}=0.
\]
Hence $\zeta_{p,x}^{\,p}=1$, while
$\zeta_{p,x}\ne1$ because $C_x$ has characteristic
zero. Consequently $\zeta_{1,x}=1$, and
$\zeta_{p^n,x}$ is a primitive $p^n$-th root of unity
for every $n\geq1$.
Under the marking, this compatible system represents
$x$ in the tilt. It gives the cyclotomic description
of the marked untilt associated with $x$ in
\cite[Proposition 3.12]{CC4}; see also
\cite[Proposition 2]{Lurie8}.

Compatible systems of primitive $p$-power roots
of unity in a fixed marked untilt form a torsor
under $\Z_p^\times$, acting by exponentiation.
Thus the marked untilts associated with $x$ and $y$
are isomorphic if and only if $y=x^u$ for some
$u\in\Z_p^\times$
\cite[Corollary 3]{Lurie8}.
By the classification of marked untilts by kernels
of Fontaine's map
\cite[Corollaries 17 and 18]{Lurie3}, this is equivalent
to $I_x=I_y$. This proves the fiber assertion
and the first equality in~\eqref{eq:symmetry}.

Witt Frobenius satisfies $\varphi([a])=[a^p]$
and is an automorphism of $A_F$. Therefore, for
every $n\in\mathbb Z$,
\[
 \varphi^n(\xi_x)
   =\sum_{i=0}^{p-1}[x^{i p^{n-1}}]
   =\xi_{x^{p^n}},
\]
which proves the second equality in~\eqref{eq:symmetry}.

Finally, apply Theorem~\ref{thm:fontaine} to
$R_x=\mathcal O_{C_x}$. It identifies
$\Ac_{R_x}$ with $W(R_x^\flat)$ and
$\varepsilon_{R_x}$ with Fontaine's map.
The marking identifies $W(R_x^\flat)$ with $A_F$,
and Fontaine's map with $q_x$. Hence
\[
 \bigl(\Ac_{R_x}
       \xrightarrow{\varepsilon_{R_x}}R_x\bigr)
 \cong
 \bigl(A_F\xrightarrow{q_x}R_x\bigr),
\]
with identity component on $R_x$.
Taking kernels gives
$(\Ac_{R_x},I_{R_x})\cong(A_F,I_x)$.
\end{proof}

\vspace{.05in}

All the characters $\chi_x$ take their values in the one ring
$R=\mathcal O_C$, and the maps $\operatorname{ev}_{\chi_x}:S\to R$ in the one
untilt $C$. The elements $\xi_x$ which they single out in $A_F$ nevertheless
define quotient maps
\[
 q_x:A_F\longrightarrow R_x=A_F/I_x
\]
which vary with $x$, and the Frobenius orbits of whose kernels are the closed
points of the curve (Theorem~\ref{thm:curve}). The map $q_x$ and Fontaine's map
$\theta_C:A_F\to\mathcal O_C$ have the same source, and the following remark
says when they have the same kernel.

\begin{remark}[The local points whose untilt is $C$]\label{rem:same-untilt}
Let $x\in D_F^\times$. Since $\theta_C([a])=a^\sharp$, one has
\[
 \theta_C(\xi_x)=\sum_{i=0}^{p-1}\chi_x(1/p)^i=\Phi_p\bigl(\chi_x(1/p)\bigr).
\]
Hence $\xi_x$ belongs to $\ker\theta_C$ if and only if $\chi_x(1/p)$ is a
primitive $p$-th root of unity of $C$. In that case $I_x=\ker\theta_C$
\cite[Corollary 17]{Lurie3}: the
map $\theta_C$ factors through a surjection $R_x\to\mathcal O_C$, whose kernel
is a prime ideal of the valuation ring $R_x$ of the perfectoid field $C_x$,
which is of rank one; this
kernel is not the maximal ideal, since $\mathcal O_C$ is not a field, and it is
therefore zero. Thus, by the classification of marked untilts by the kernels of Fontaine's map
\cite[Corollaries 17 and 18]{Lurie3}, $C_x$ is the untilt $C$ itself, as a marked untilt of
$F$, exactly when $\chi_x(1/p)$ is a primitive $p$-th root of unity, that is,
when the values $\chi_x(1/p^n)$ form a compatible system of primitive
$p^n$-th roots of unity of $C$. For example, if
$\epsilon=(1,\zeta_p,\zeta_{p^2},\ldots)\in D_F^\times$ is given by such a
system, then $\xi_\epsilon=\sum_{i=0}^{p-1}[\epsilon^{i/p}]$ generates
$\ker\theta_C$; for $p$ odd this is the generator
given in the introduction of \cite{Hesselholt05}. For $x=\epsilon^{p^n}$ with $n\neq0$, the ring $R_x$ is
$\mathcal O_C$ with its marking twisted by the $n$-th power of Frobenius, and
$x$ defines the same closed point of the curve as $\epsilon$. For the local
points outside the $\mathbb Q_p^\times$-orbit of $\epsilon$ the closed point is
another one, although $\chi_x$ takes its values in $C$.
\end{remark}

Likewise, let
\[
 \theta_S:W(S^\flat)\longrightarrow S
\]
be Fontaine's specialization map for the integral
perfectoid ring $S$. Since
$\theta_S([t^{i/p}])=T^{i/p}$, we have
\[
 \theta_S(\eta)=\sum_{i=0}^{p-1}T^{i/p}\ne0.
\]
In particular, $\eta$ does not belong to
$\ker\theta_S$. Its role is to provide, by
evaluation, the elements $\xi_x$ defining the
varying untilts.

For $x\in D_F^\times$, once $R_x$ has been
constructed, Corollary~\ref{cor:ideal} applied to
$R_x$ recovers $I_x$ and all its powers from
multiplication on $\pi_*\mathcal T_{R_x}$.
At the excluded parameter $x=1$, the same
evaluation formula gives $\xi_1=p$ and hence
$A_F/(\xi_1)=\mathcal O_F$, a characteristic-$p$
quotient.\vspace{.05in}

The decomposition
$\mathbb Q_p^\times=p^{\mathbb Z}\Z_p^\times$
now has a direct interpretation in terms of the
evaluated ideals. Passing to
$\Z_p^\times$-orbits forgets the choice of
compatible primitive $p$-power roots of unity in
a fixed marked untilt. The remaining
$p^{\mathbb Z}$-action corresponds to the action
of Witt Frobenius on the specialization ideal of that untilt.

More precisely, Theorem~\ref{thm:untilt} gives a
bijection
\[
 \mathbb Q_p^\times\backslash D_F^\times
 \xrightarrow{\;\sim\;}
 \{I_x:x\in D_F^\times\}/\varphi^{\mathbb Z},
 \qquad [x]\longmapsto[I_x].
\]
This establishes compatibility of the coefficient
construction with the orbit relation underlying
the local-point correspondence
in~\eqref{eq:point-bijection}.\vspace{.03in}

\section{Compatibility with the Fargues--Fontaine curve}
\label{sec:curve}

We retain the notation of
Sections~\ref{sec:fontaine} and~\ref{sec:points}.
The preceding comparisons identify $\Ac_R$ with $A_F$ and
$\Phi_R$ with Witt Frobenius, and realize the specialization ideals
$I_x$ associated with the original local points by evaluation: $I_x$ corresponds
to the ideal of $\Ac_R$ generated by the image $\eta_x$ of $\eta$ under the local
point $x$.

The purpose of this section is to show that these
identifications are compatible with the classical
Fargues--Fontaine construction. We use the
period rings and curve theorems of
\cite{FF}, as presented also in
\cite{Lurie6,Lurie8,Lurie9}.
The cyclic interpretation of the period rings describing a
closed point and its affine complement is explained in
\cite[Sections 3--4]{Hesselholt22}. Here we apply the classical
construction to the coefficient data identified above, retaining
compatibility with the original local points.
After the necessary notation is recalled,
Theorem~\ref{thm:curve} identifies the scheme
obtained from the recovered coefficient data
with $X_{F,\mathbb Q_p}$, compatibly with the
local-point correspondence. In particular, its
completed local rings are expressed directly
in terms of the cyclic coefficient rings and
the intrinsic ideal powers of
Corollary~\ref{cor:ideal}.

\subsection{Period-ring notation}

We recall the classical period rings needed below,
following \cite{Lurie6,Lurie8}.
Through the comparisons of the preceding sections,
we identify the recovered coefficient ring and
Frobenius with $A_F=W(\mathcal O_F)$ and its Witt
Frobenius $\varphi$.

Choose an absolute value $|\cdot|_F$ defining the
valuation topology of $F$, and
$\varpi\in\mathcal O_F$ with $0<|\varpi|_F<1$.
The weak topology on $A_F$ is the
$(p,[\varpi])$-adic topology. For every
$x\in D_F^\times$, it is also the $(p,I_x)$-adic
topology: indeed,
\[
 (p,I_x)=(p,[c_x]),
 \qquad
 c_x=\xi_x\bmod p=(x^{1/p}-1)^{p-1},
\]
and $0<|c_x|_F<1$.

Set
\[
 B_F^b:=A_F[1/p,1/[\varpi]].
\]
For $b\in B_F^b$, write its Teichm\"uller expansion
as $b=\sum_{n\geq n_0}[b_n]p^n$, with bounded
coefficients $b_n\in F$. The classical Gauss norms
are
\begin{equation}\label{eq:gauss}
 |b|_\rho:=\sup_{n\geq n_0}|b_n|_F\rho^n,
 \qquad 0<\rho<1.
\end{equation}
Let $B_F$ be the completion of $B_F^b$ for this
family of norms. This construction is independent
of $\varpi$ and of the normalization of
$|\cdot|_F$. Witt Frobenius extends continuously
to an automorphism of $B_F$. We put
\begin{equation}\label{eq:period}
 P_F:=\bigoplus_{d\geq0}B_F^{\varphi=p^d},
 \qquad
 B_F^{\varphi=p^d}
 :=\{b\in B_F:\varphi(b)=p^db\}.
\end{equation}
Multiplication in $B_F$ makes $P_F$ a graded
commutative $\mathbb Q_p$-algebra
\cite{Lurie6}.

For $x\in D_F^\times$, let $C_x$ be the marked
untilt determined by $I_x$, and write
$R_x=\mathcal O_{C_x}$. Its positive de Rham
period ring is
\[
 B_{\mathrm{dR}}^+(C_x)
 :=
 \varprojlim_{n\geq1}
 A_F[1/p]/I_x^nA_F[1/p].
\]
It is a complete discrete valuation ring with
residue field $C_x$ and maximal ideal
$I_xB_{\mathrm{dR}}^+(C_x)$
\cite[Construction 8 and Proposition 11]{Lurie8}.

On the cyclic side, the same ring is obtained in the fixed coefficient ring
$\Ac_R$ from the local point itself. Let
\begin{equation}\label{eq:eta-x}
 \eta_x\in\Ac_R
\end{equation}
be the image of the element $\eta$ of \eqref{eq:delta} under the map which
the character $\chi_x$ induces on degree-zero completed cyclic sections
(Proposition~\ref{prop:local}). Under the identification $\Ac_R\cong A_F$ it
is the element $\xi_x$ of \eqref{eq:xi}, so that
\[
 \varprojlim_{n\geq1}\bigl((\Ac_R/(\eta_x)^n)[1/p]\bigr)
 \cong B_{\mathrm{dR}}^+(C_x).
\]
The powers of the ideal $(\eta_x)$ also have an intrinsic description, through
the coefficient of the untilt $R_x$: set
\begin{equation}\label{eq:de-rham}
 D_x:=
 \varprojlim_{n\geq1}
 \bigl((\Ac_{R_x}/I_{R_x}^{\,n})[1/p]\bigr),
 \qquad I_{R_x}:=\ker\varepsilon_{R_x}.
\end{equation}
Here the powers are described intrinsically by
Corollary~\ref{cor:ideal}; the quotients and
inverse limit are taken in ordinary commutative
rings, with $p$ inverted before taking the limit.
The comparison
$(\Ac_{R_x},I_{R_x})\cong(A_F,I_x)$ of
Theorem~\ref{thm:untilt} gives a canonical
identification
\[
 D_x\cong B_{\mathrm{dR}}^+(C_x).
\]

\subsection{Geometric comparison for cyclic coefficients}

The following theorem proves the geometric
assertions of Theorem~\ref{thm:intro} and
also identifies the affine complements of
the corresponding closed points.
It applies the classical curve theorem
\cite[Theorem 6.5.2]{FF} to the coefficient
data recovered above, compatibly with the
local-point specialization of
Theorem~\ref{thm:untilt}.

\begin{theorem}
\label{thm:curve}
With the notation of the preceding subsection,
set
\[
 X_F^{\mathrm{cyc}}:=\Proj(P_F).
\]
By the coefficient and Frobenius comparisons, $P_F$ is the classical graded
algebra, so that $X_F^{\mathrm{cyc}}$ is canonically the curve
\[
 X_F^{\mathrm{cyc}}\cong X_{F,\mathbb Q_p}.
\]
The content of the theorem is in the following compatibilities with the local
points.

\begin{enumerate}
\item
For $x\in D_F^\times$, the period
$t_x=\log([x])\in B_F^{\varphi=p}$ is nonzero,
and $V_+(t_x)$ is a single reduced closed point
$z_x$. The assignment $x\mapsto z_x$ induces
a bijection
\[
 \mathbb Q_p^\times\backslash D_F^\times
 \xrightarrow{\;\sim\;}
 |X_F^{\mathrm{cyc}}|_{\mathrm{cl}},
\]
sending the orbit of $x$ to the point determined
by the Frobenius orbit of the specialization
ideal $I_x$.

\item
Let $\eta_x\in\Ac_R$ be the image of $\eta$ under the local point $x$, as in
\eqref{eq:eta-x}. The point $z_x$ corresponds to the orbit of the ideal
$(\eta_x)$ under $\Phi_R$, and there are canonical isomorphisms of complete
local rings
\begin{equation}\label{eq:local-ring-eta}
 \widehat{\mathcal O}_{X_F^{\mathrm{cyc}},z_x}
 \cong
 \varprojlim_{n\geq1}
 \bigl((\Ac_R/(\eta_x)^n)[1/p]\bigr)
 \cong B_{\mathrm{dR}}^+(C_x).
\end{equation}
For the marked untilt $C_x$ determined by $I_x$, with $R_x=\mathcal O_{C_x}$,
the same ring is
\begin{equation}\label{eq:local-ring}
 \widehat{\mathcal O}_{X_F^{\mathrm{cyc}},z_x}
 \cong
 \varprojlim_{n\geq1}
 \bigl((\Ac_{R_x}/I_{R_x}^{\,n})[1/p]\bigr)
 =D_x
 \cong B_{\mathrm{dR}}^+(C_x).
\end{equation}
Here the hat denotes completion at the maximal
ideal, and the powers $I_{R_x}^{\,n}$ are
described by Corollary~\ref{cor:ideal}.
These isomorphisms identify the residue field
with $C_x$ and the maximal ideal with
$I_{R_x}D_x$, corresponding to
$I_xB_{\mathrm{dR}}^+(C_x)$.

\item
The complement of $z_x$ is affine, with
\begin{equation}\label{eq:affine}
 X_F^{\mathrm{cyc}}\setminus\{z_x\}
 \cong\operatorname{Spec}(B_{e,x}),
 \qquad
 B_{e,x}:=\bigl(B_F[1/t_x]\bigr)^{\varphi=1}.
\end{equation}
The fixed ring in this formula is the ordinary
ring of Frobenius-invariant elements.
\end{enumerate}
\end{theorem}

\begin{proof}
Theorem~\ref{thm:fontaine} and
Proposition~\ref{prop:frobenius} identify the
recovered coefficient ring and Frobenius with
$A_F$ and Witt Frobenius. The valuation topology
is determined by $A_F/pA_F=\mathcal O_F$.
Consequently the period-ring construction of
the preceding subsection gives the classical
graded algebra $P_F$. Its projective spectrum
is therefore canonically $X_{F,\mathbb Q_p}$.

For the compatibility with points, the classical
logarithmic description identifies
$D_F=1+\mathfrak m_F$, with its multiplicative
group law and $\mathbb Q_p$-vector-space
structure, with $B_F^{\varphi=p}$ via
$x\mapsto\log([x])$
\cite[Corollary 9]{Lurie9}.
Moreover, the zeros of $t_x$ are precisely
the Frobenius orbit of the marked untilt
defined by $I_x$, each with multiplicity one
\cite[Example 3]{Lurie9}; see also \cite[Exemple 6.4.2]{FF}.
Together with
\cite[Theorem 6.5.2(3)--(5)]{FF},
this gives the asserted closed point and
bijection. Theorem~\ref{thm:untilt} identifies
this same ideal $I_x$ with the specialization
ideal obtained from the original local point,
which proves the required compatibility.

For the chosen marked untilt, the classical
local-ring comparison gives
\[
 \widehat{\mathcal O}_{X_{F,\mathbb Q_p},z_x}
 \cong B_{\mathrm{dR}}^+(C_x)
\]
\cite[Theorem 6.5.2(5)]{FF}.
On the cyclic side,
Theorem~\ref{thm:untilt} identifies
$(\Ac_{R_x},I_{R_x})$ with $(A_F,I_x)$.
It therefore identifies, compatibly with
reduction in $n$,
\[
 (\Ac_{R_x}/I_{R_x}^{\,n})[1/p]
 \cong A_F[1/p]/I_x^nA_F[1/p].
\]
Taking inverse limits gives
\eqref{eq:local-ring}, including the assertions
about maximal ideals and residue fields. By Proposition~\ref{prop:local} and
\eqref{eq:xi}, the identification $\Ac_R\cong A_F$ sends $\eta_x$ to $\xi_x$, and
$\Phi_R$ to Witt Frobenius; it therefore sends $(\Ac_R/(\eta_x)^n)[1/p]$ to
$A_F[1/p]/I_x^nA_F[1/p]$ and the orbit of $(\eta_x)$ to the Frobenius orbit of
$I_x$, which gives \eqref{eq:local-ring-eta}.

Finally, \eqref{eq:affine} is the classical
affine-complement description
\cite[Theorem 6.5.2(7)]{FF}, applied to the
period $t_x$ corresponding to the same
specialization ideal.
\end{proof}

\subsection{Affine gluing and the structure sheaf}

The comparison also specifies the ordinary structure sheaf.
For $x\in D_F^\times$, put $U_x=X_F^{\mathrm{cyc}}\setminus\{z_x\}$.
Theorem~\ref{thm:curve} and the standard construction of $\Proj$
\cite[Section 27.8]{Stacks} identify
\[
 U_x=D_+(t_x),\qquad
 \mathcal O(U_x)=(P_F[1/t_x])_0=B_{e,x}.
\]
For $x,y$ with $z_x\ne z_y$, these two affine opens cover the
curve. Since $t_x$ and $t_y$ have degree one,
$t_y/t_x$ is a regular function on $U_x$, and
\[
 U_x\cap U_y=D_{U_x}(t_y/t_x)=D_+(t_xt_y).
\]
The overlap rings and restriction maps are the ordinary
localizations
\[
 B_{e,x}\bigl[(t_y/t_x)^{-1}\bigr]
 \cong (P_F[1/(t_xt_y)])_0
 \cong B_{e,y}\bigl[(t_x/t_y)^{-1}\bigr].
\]
Thus the structure sheaf is obtained by gluing these affine
rings, and its completed stalks at the closed points are given by
\eqref{eq:local-ring-eta} and \eqref{eq:local-ring}. This recovers the ringed scheme after
the classical annular and graded-ring constructions.
It does not identify that sheaf with a global scalar extension
of $\mathscr F$ on $\Spec\Z$; that separate comparison remains
open, and no interchange of stalks with inverse limits is used.

Thus the cyclic specialization ideals determine
the closed points through their Frobenius
orbits, while their intrinsic powers recover
the completed local rings through
\eqref{eq:local-ring}. The passage from these
coefficient data to the scheme uses the
classical Fargues--Fontaine construction.

\part{Pericyclic coefficients and topological cyclic homology}\vspace{.08in}

\section{From cyclic to pericyclic coefficients}\label{sec:bridge}

The aim of this part is to prove Theorems~\ref{thm:pericyclic} and~\ref{thm:gen}
of the Introduction: the derived sections over the pericyclic category $\Pi$ of
the coefficient of a genuine cyclotomic spectrum $X$ are the maps from the
cyclotomic sphere to $X$, and for $X=\THH(A)$, with $A$ connective, they are
$\TC(A)$. The main step is Theorem~\ref{thm:SRF}, which computes the limit over
the category $\SRF$; Proposition~\ref{prop:initial} then passes from $\SRF$ to
$\Pi$. Here $\TC$ is the spectrum of maps from the sphere in cyclotomic
spectra, as in \cite{NS}; by \cite[Proposition II.1.9]{NS} it is the fiber of
the map formed with the canonical map and the cyclotomic Frobenius, which is
the description used in Part~I (Section~\ref{app:sec:comparison}). The values
$X^{C_a}$ of the coefficient are genuine fixed points, which are not homotopy
fixed points; Remark~\ref{rem:pullback} describes them at a prime in terms of
the data of Part~I. This part can be read independently of Part~I, which
enters only in the present section and in
Section~\ref{sec:TC}.

The scalar-extension construction of Part~I takes place at the level of
the realized cyclic coefficient $X_A=j^*j_!Y_A$, where $Y_A$ is the cyclic
bar of $A$ (see \eqref{eq:three-objects} and
\eqref{app:eq:cyclic-coefficient}). This coefficient contains the circle
action and, in the commutative case, the multiplication needed in the
arithmetic comparison. The pericyclic category $\Pi$ of \eqref{eq:Pi}
incorporates an additional index $a$ for the genuine fixed points under
$C_a$, together with the maps of restriction and Frobenius. We use the
functor
\[
 i:\Lambda^{\op}\longrightarrow\Pi,\qquad [n]\longmapsto(n,1),
\]
which takes a cyclic arrow to the arrow at level one. The relation between
the two coefficient systems may be formulated as follows.

\begin{proposition}
\label{prop:cyclic-restriction}
For every connective associative ring spectrum $A$, there is an
equivalence of spectral diagrams, natural in $A$,
\[
 i^*\cP_A\simeq X_A.
\]
Writing $R\Gamma_{\Pi}(\cP_A)=\varprojlim_{\Pi}\cP_A$, the restriction
map of derived sections fits into the commutative diagram of spectra
\[
 \begin{array}{ccc}
 R\Gamma_{\Pi}(\cP_A)&\longrightarrow&R\Gamma_{\Lambda}(X_A)\\
 \downarrow\scriptstyle{\sim}&&\downarrow\scriptstyle{\sim}\\
 \TC(A)&\longrightarrow&\TCm(A).
 \end{array}
\]
The bottom arrow is the canonical map. The diagram is also compatible
with derived $p$-completion, for every prime $p$.
\end{proposition}

The proof will follow from the construction of $\cP_A$ and the proof of
Theorem~\ref{thm:pericyclic} in Section~\ref{sec:TC}. Naturality applies
in particular to the scalar inclusion and to the evaluation maps
$H(R[M_p])\to HR$ associated with the original local-point characters.
After restriction to the cyclic direction and passage to completed derived sections,
these give precisely the maps used in Theorem~\ref{thm:intro}. Their effect on
the degree-zero homotopy of the $p$-completed sections over $\Pi$ is described in
Proposition~\ref{prop:local-pericyclic}.

The distinction between the two limits is especially relevant to the
arithmetic application. For $A=HR$ with $R=\mathcal O_C$, retaining the
completed cyclic sections gives the Fontaine coefficient $\mathcal T_R$ and its
degree-zero ring $\Ac_R$. Passing to pericyclic sections imposes the
additional cyclotomic compatibilities. Corollary~\ref{cor:fontaine-pericyclic}
below describes the resulting map in degree zero. Thus the pericyclic
coefficient provides a common setting for these two operations.

\subsection*{The idea of the proof of Theorems~\ref{thm:pericyclic} and~\ref{thm:gen}}
The multiplicative monoid $\N$ of positive integers acts on spaces with an action
of the circle: the integer $r$ sends $Y$ to the fixed points $Y^{C_r}$, on which
the circle acts through $\T\simeq\T/C_r$. Consider the orbits $\T/C_a$ and, as
arrows from $\T/C_a$ to $\T/C_b$ over $r$, the equivariant maps
$\T/C_b\to(\T/C_a)^{C_r}$. We observe in Lemma~\ref{lem:orbits} that the
topological category so obtained is the category $\SRF$ of \cite{CC8},
with its composition law. A genuine cyclotomic spectrum $X$ is by definition a
fixed point of the corresponding action of $\N$ on genuine spectra, so that maps
from orbits to $X$ form at once, with all coherences, a functor
\[
 D_X:\SRF\longrightarrow\Sp,\qquad
 D_X(a)=\map(\Sus\,\T/C_a,X)=X^{C_a}.
\]
The colimit of the orbits is the universal space for the finite subgroups, whose
suspension spectrum is the sphere. The limit of $D_X$ is therefore the spectrum
of maps from $\Sph$ to $X$ which are compatible with the action of $\N$, that is,
$\map_{\Cycgen}(\Sph,X)$ (Theorem~\ref{thm:SRF}). Finally, $\Pi$ maps to $\SRF$,
and the fibers are opposite to the paracyclic category, whose classifying space
is contractible. The limit is thus the same over $\Pi$ and over $\SRF$
(Proposition~\ref{prop:initial}): this is the step in which the cyclic category
replaces the circle. When $X$ is bounded below, a theorem of Nikolaus and Scholze
\cite[Theorem II.6.9 and Remark II.6.10]{NS} identifies $\map_{\Cycgen}(\Sph,X)$ with $\TC(X)$.

\subsection*{Conventions}
We write $\T=\R/\Z$ additively, and $C_a=\frac1a\Z/\Z$. For a monoid $M$ we denote
by $BM$ the $\infty$-category with one object and endomorphisms $M$, in which
$g\circ f$ is the product $gf$; its arrows are not inverted. The nerve of a
category is not mentioned in the notation. We write $\Sp$ for the $\infty$-category of
spectra, $\Sph$ for the sphere spectrum, $\Sus$ for the suspension spectrum of a
space with a disjoint basepoint, $\map$ for mapping spectra, and $\Map$ for mapping
spaces. Limits and colimits are taken in the sense of $\infty$-categories, that is,
they are homotopy limits and colimits, and the derived sections of a functor are
its limit. A functor $u:\mathscr A\to\mathscr B$ is called \emph{initial} if
restriction along $u$ does not change the limit of any functor on $\mathscr B$; this
holds if and only if $\mathscr A\times_{\mathscr B}\mathscr B_{/b}$ is weakly
contractible for all $b\in\mathscr B$, by the dual of
\cite[Theorem 4.1.3.1]{HTT}. A functor which has a right
adjoint is initial, since these categories then have a terminal object.

\section{The orbits of the circle and the category \texorpdfstring{$\SRF$}{S'RF}}
\label{sec:orbits}

The category $\RF$ has the integers $a\geq1$ as objects, and one arrow
$f_{r,s}:a\to b$ for each pair $r,s\geq1$ with $a=rbs$; the composition is
$f_{r,s}\circ f_{p,q}=f_{rp,sq}$. The topological category $\SRF$ of
\cite[(7.5)]{CC8} has the same objects. Its arrows $a\to b$ are the pairs
$(\theta,f_{r,s})$ with $\theta\in\T$ and $a=rbs$, and
\begin{equation}\label{eq:law}
 (\theta,f_{r,s})\circ(\tau,f_{p,q})=(q\theta+\tau,f_{rp,sq}).
\end{equation}

For a $\T$-space $Y$ and $r\in\N$, let $r_*Y$ be the space $Y^{C_r}$ on which
$t\in\T$ acts by $t/r$, which is well defined on $C_r$-fixed points. One has
$r_*(r'_*Y)=(rr')_*Y$, so that $\N$ acts on $\T$-spaces.

Let $O_a$ be the orbit $\T/C_a$. We use on it the coordinate $y=ax\in\T$, for
which $t\in\T$ acts by $y\mapsto y+at$. The points of $O_a$ are fixed by $C_r$ if
and only if $r$ divides $a$, and hence, in the same coordinate,
\begin{equation}\label{eq:orbits}
 r_*O_a=O_{a/r}\ \text{ if }r\mid a,\qquad r_*O_a=\emptyset\ \text{ otherwise.}
\end{equation}
There are $\T$-maps $O_b\to O_c$ if and only if $b$ divides $c$, and if $c=bs$
they are the maps
\begin{equation}\label{eq:maps}
 y\longmapsto\theta+sy,\qquad\theta\in\T.
\end{equation}

\begin{lemma}\label{lem:orbits}
Consider the topological category whose objects are the orbits $O_a$, whose arrows
$O_a\to O_b$ over $r\in\N$ are the $\T$-maps $O_b\to r_*O_a$, and in which the
composite of $g:O_b\to r_*O_a$ followed by $h:O_c\to u_*O_b$ is
$u_*(g)\circ h:O_c\to (ur)_*O_a$. This category is $\SRF$.
\end{lemma}
\begin{proof}
By \eqref{eq:orbits} and \eqref{eq:maps} there are arrows $O_a\to O_b$ over $r$ if
and only if $a=rbs$ for an integer $s$, and they are then the maps
$g(y)=\theta+sy$. We let $g$ correspond to $(\theta,f_{r,s})$. Let
$h(y)=\tau+vy$ correspond to $(\tau,f_{u,v}):b\to c$. Since $u_*$ does not change
the coordinate, the composite of $g$ followed by $h$ is
\[
 y\longmapsto\theta+s(\tau+vy)=(s\tau+\theta)+svy,
\]
which corresponds to $(s\tau+\theta,f_{ur,vs})$. This is the composite
$(\tau,f_{u,v})\circ(\theta,f_{r,s})$ given by \eqref{eq:law}.
\end{proof}

\section{The coefficient of a genuine cyclotomic spectrum}
\label{sec:coefficient}

\subsection{Spaces and genuine spectra with an action of the circle}
Let $\F$ be the family of the finite subgroups of $\T$. A $\T$-map is an
$\F$-equivalence if it induces weak equivalences on the $C_a$-fixed points for all
$a\geq1$. Let $\cS$ be the $\infty$-category of $\T$-spaces up to
$\F$-equivalence, and $\cO\subset\cS$ the full subcategory of the orbits $O_a$. By
Elmendorf's theorem \cite{Elmendorf}, in its form for the family $\F$ \cite[Theorems 2.2 and 2.4]{GMR}, $\cS$ is the $\infty$-category of presheaves
of spaces on $\cO$. Its terminal object is the universal space $E\F$, for which
$(E\F)^{C_a}$ is contractible for all $a$, and since the colimit of the
representable presheaves is terminal,
\begin{equation}\label{eq:E}
 \operatorname*{colim}_{\cO}O_a\simeq E\F\quad\text{in }\cS.
\end{equation}
The action of $\N$ on $\T$-spaces preserves $\F$-equivalences and gives an action
on $\cS$, with $r_*E\F\simeq E\F$.

Let $\cC$ be the $\infty$-category of $\F$-genuine $\T$-spectra
\cite[Sections II.2 and II.3]{NS}. The geometric fixed points $\Phi^{C_r}$, with
the circle acting through $\T\simeq\T/C_r$, give exact functors
$\Phi_r:\cC\to\cC$ and an action of $\N$ on $\cC$, and by definition
\[
 \Cycgen=\cC^{h\N}.
\]
Thus a genuine cyclotomic spectrum is an object $X$ of $\cC$ with equivalences
$c_r:\Phi_rX\simeq X$ and all their coherences. For $Y\in\cS$ and $X\in\cC$ we
write $\map(Y,X)$ for $\map_{\cC}(\Sus Y,X)$; in particular
$\map(O_a,X)=X^{C_a}$, the genuine fixed points.

Let $\cS^{\op}_{\N}\to B\N$ and $\cC^{\op}_{\N}\to B\N$ be the cocartesian
fibrations which classify the actions of $\N$ on $\cS^{\op}$ and on $\cC^{\op}$.
An arrow $Y\to Z$ of $\cS^{\op}_{\N}$ over $r$ is a map $Z\to r_*Y$ in $\cS$, and
similarly for $\cC$. By Lemma~\ref{lem:orbits} and Lemma~\ref{lem:full} below, $\SRF$ is the full
subcategory of $\cS^{\op}_{\N}$ on the orbits.

\begin{lemma}\label{lem:full}
The $\infty$-category defined by the topological category $\SRF$ is equivalent,
over $B\N$, to the full subcategory of $\cS^{\op}_{\N}$ on the orbits.
\end{lemma}
\begin{proof}
Let $\mathscr G$ be the topological category whose objects are the $\T$-spaces
which are cofibrant for the family $\F$ (the retracts of the complexes built
from the cells $O_a\times D^n$), whose space of arrows $Y\to Z$ is
$\coprod_{r\in\N}\Map_{\T}(Z,r_*Y)$, and whose composition is that of
Lemma~\ref{lem:orbits}. The functors $r_*$ preserve these objects by
\eqref{eq:orbits}, and by Lemma~\ref{lem:orbits} the category $\SRF$ is the full
subcategory of $\mathscr G$ on the orbits. Composition with the arrow
$Y\to r_*Y$ over $r$ given by the identity of $r_*Y$ is a homeomorphism from the
arrows $r_*Y\to Z$ over $u$ to the arrows $Y\to Z$ over $ur$. Hence the coherent
nerve $N(\mathscr G)\to B\N$ is a cocartesian fibration
\cite[Proposition 2.4.1.10]{HTT}, in which $r$ acts on the fiber by $r_*$.

Let $\mathscr G_0$ be the category underlying $\mathscr G$. The functor
$\mathscr G_0\to B\N$ is a cocartesian fibration, with the same cocartesian
lifts $Y\to r_*Y$. Let $W_0$ be the class of the arrows of $\mathscr G_0$ over $1$ which
are $\T$-homotopy equivalences. It contains the isomorphisms of the fiber, the
functors $r_*$ preserve it, and it is saturated: a map of $\F$-cofibrant
$\T$-spaces is a $\T$-homotopy equivalence if and only if it is an
$\F$-equivalence. With the identity as the only marked arrow of $B\N$,
\cite[Proposition 2.1.4]{Hinich} shows that the localization
$L(\mathscr G_0,W_0)\to B\N$ is a cocartesian fibration whose fiber is the
localization of the fiber; by its proof, $\mathscr G_0\to L(\mathscr G_0,W_0)$
preserves cocartesian arrows, and so does the functor induced on the
localizations by a functor of marked cocartesian fibrations which preserves
cocartesian arrows. The functor $N(\mathscr G_0)\to N(\mathscr G)$
sends $W_0$ to equivalences and preserves cocartesian arrows. Let $\cE^+_{\cS}$ be the category of Appendix~\ref{app:genuine} whose localization at its
class $\mathcal V$ is $\cS^{\op}_{\N}$; its objects are the pairs $(Y,f)$ of a
$\T$-space $Y$ and an integer $f\geq1$. The functor $Y\mapsto(Y,1)$ from
$\mathscr G_0$ to
$\cE^+_{\cS}$ sends $W_0$ to the class $\mathcal V$. It sends the cocartesian
arrow $Y\to r_*Y$ over $r$ to the composite of the cocartesian arrow
$(Y,1)\to(Y,r)$ with the unit $(Y,r)\to(r_*Y,1)$, which belongs to
$\mathcal V$, so that its image in $\cS^{\op}_{\N}$ is cocartesian. We obtain
functors
\[
 N(\mathscr G)\longleftarrow L(\mathscr G_0,W_0)\longrightarrow\cS^{\op}_{\N}
\]
over $B\N$ which preserve cocartesian arrows. On the fibers the first one is
the equivalence of \cite[Theorem 1.3.4.20]{HA} for the model category of
$\T$-spaces and $\F$-equivalences, in which every object is fibrant, and the
second one is an equivalence because the inclusion of the cofibrant objects
induces an equivalence of the localizations at the $\F$-equivalences. Both
functors are therefore equivalences \cite[Proposition 3.3.1.5]{HTT}. They send
$O_a$ to $O_a$, and the arrow of $\mathscr G_0$ defined by a $\T$-map
$g:Z\to r_*Y$ to the arrow defined by $g$ in $N(\mathscr G)$ and in
$\cS^{\op}_{\N}$. They induce the required equivalence between the full
subcategories on the orbits.
\end{proof}

\begin{proposition}\label{prop:susp}
Suspension spectra define a functor
$\Sus:\cS^{\op}_{\N}\to\cC^{\op}_{\N}$ over $B\N$ which preserves cocartesian
arrows. In particular $\Phi_r\Sus Y\simeq\Sus(r_*Y)$. Moreover $\Sus E\F\simeq\Sph$.
\end{proposition}
The proof, and the precise definition of the action of $\N$ on $\cC$, are given in
Appendix~\ref{app:genuine}.

\subsection{The functor \texorpdfstring{$D_X$}{D}}
Let $X$ be a genuine cyclotomic spectrum. For an arrow $Y\to Z$ of
$\cS^{\op}_{\N}$ over $r$, given by $g:Z\to r_*Y$, consider the composite
below, in which the second map is given by $c_r$ and by the equivalence
$\Phi_r\Sus Y\simeq\Sus(r_*Y)$ of Proposition~\ref{prop:susp}.
\begin{equation}\label{eq:DX}
 \map(Y,X)\xrightarrow{\ \Phi_r\ }\map_{\cC}(\Phi_r\Sus Y,\Phi_rX)
 \xrightarrow{\ c_r\ }\map(r_*Y,X)\xrightarrow{\ g^*\ }\map(Z,X).
\end{equation}

\begin{lemma}\label{lem:DX}
The maps \eqref{eq:DX} are the values on arrows of a functor
$D_X:\cS^{\op}_{\N}\to\Sp$ with $D_X(Y)=\map(Y,X)$, which is natural in $X$.
\end{lemma}
\begin{proof}
The object $X$ of $\cC^{h\N}$ is a cocartesian section
$x:B\N\to\cC^{\op}_{\N}$ of the projection $\pi:\cC^{\op}_{\N}\to B\N$. Let $\Fun^{v}(\Delta^1,\cC^{\op}_{\N})$ be the $\infty$-category of the arrows of
$\cC^{\op}_{\N}$ which lie over identities of $B\N$, and let
\[
 \cQ=B\N\times_{\cC^{\op}_{\N}}\Fun^{v}(\Delta^1,\cC^{\op}_{\N}),
\]
where the fiber product is formed with $x$ and with the source. Its objects are
the pairs $(c,\alpha)$ of an object $c$ of $\cC^{\op}_{\N}$ and an arrow
$\alpha:x(\pi(c))\to c$ lying over an identity of $B\N$, and the projection
$\cQ\to\cC^{\op}_{\N}$ is the target. The projection $\cQ\to\cC^{\op}_{\N}$ is a left fibration. Indeed, write
$\Map$ for the mapping spaces of $\cC^{\op}_{\N}$ and $\Map^{r}$ for the arrows
over $r$. For objects $(c,\alpha)$ and $(d,\beta)$ of $\cQ$, the definition of
$\cQ$ as a fiber product gives
\[
 \Map_{\cQ}\bigl((c,\alpha),(d,\beta)\bigr)\simeq
 \N\times_{\Map(x,d)}\Map(c,d),
\]
formed with $r\mapsto\beta\circ x(r)$ and $f\mapsto f\circ\alpha$. As
$x(r):x\to x$ is cocartesian, composition with $x(r)$ is an equivalence
$\Map^{1}(x,d)\to\Map^{r}(x,d)$. Hence, for an arrow $f:c\to d$ over $r$, one
has $f\circ\alpha\simeq\beta_f\circ x(r)$ for an arrow $\beta_f:x\to d$ over
the identity which is unique up to a contractible choice, and the fiber of
$\Map_{\cQ}((c,\alpha),(d,\beta))$ over $f$ is the space of paths from
$\beta_f$ to $\beta$ in $\Map^{1}(x,d)$. It follows that the fibers of
$\cQ\to\cC^{\op}_{\N}$ are $\infty$-groupoids and that every arrow of $\cQ$ is
cocartesian over $\cC^{\op}_{\N}$ \cite[Proposition 2.4.4.3]{HTT}, so that the
projection is a left fibration \cite[Proposition 2.4.2.4]{HTT}. The fiber of
$\cQ$ at $c$ is $\Map_{\cC^{\op}}(X,c)=\Map_{\cC}(c,X)$, and the transport
$\alpha\mapsto\beta_f$ along $f:c\to d$ is the analogue of \eqref{eq:DX}. This
gives a functor $c\mapsto\Map_{\cC}(c,X)$ from $\cC^{\op}_{\N}$ to spaces.

Let $\Gamma$ be the $\infty$-category of the cocartesian sections of $\pi$, so
that $\Gamma=(\Cycgen)^{\op}$. The same construction, with $\Gamma\times B\N$
and the evaluation $\Gamma\times B\N\to\cC^{\op}_{\N}$ in place of $B\N$ and
$x$, gives an $\infty$-category $\cQ'$ over $\Gamma\times\cC^{\op}_{\N}$ whose
fiber over $\{x\}\times\cC^{\op}_{\N}$ is the left fibration $\cQ$ attached to
$x$. An arrow $y\to x$ of $\Gamma$ acts on $\alpha:x\to c$ by composition, and
the same computation of mapping spaces shows that $\cQ'\to\Gamma$ is a
cartesian fibration, whose cartesian arrows are those with invertible image in
$\cC^{\op}_{\N}$. By straightening over $\Gamma$ \cite[Section 3.2]{HTT},
$\cQ'$ is classified by a functor from $\Gamma^{\op}$ to the left fibrations
over $\cC^{\op}_{\N}$, that is, by a functor from
$\Gamma^{\op}\times\cC^{\op}_{\N}=\Cycgen\times\cC^{\op}_{\N}$ to spaces. For
fixed $c$ it is the composite of the forgetful functor $\Cycgen\to\cC$, which
is exact, with $\Map_{\cC}(c,-)$, and it therefore preserves finite limits in
$X$. The $\infty$-category
$\Cycgen$ is stable, as a limit of stable $\infty$-categories and exact functors
\cite[Theorem 1.1.4.4]{HA}. The functor therefore lifts uniquely to a functor
with values in spectra which is exact in $X$ \cite[Corollary 1.4.2.23]{HA}. We compose it with the functor $\Sus$ of
Proposition~\ref{prop:susp}.
\end{proof}

On $\SRF$ the functor $D_X$ has the values $D_X(a)=X^{C_a}$. The arrows
$(\theta,f_{1,1})$ act by the residual action of the circle on $X^{C_a}$. The
arrow $(0,f_{1,s}):bs\to b$ is given by the projection $O_b\to O_{bs}$, and acts by
the inclusion of fixed points $F_s:X^{C_{bs}}\to X^{C_b}$. The arrow
$(0,f_{r,1}):rb\to b$ is given by the identity of $O_b=r_*O_{rb}$, and acts by
\[
 R_r:X^{C_{rb}}\longrightarrow(\Phi_rX)^{C_b}\simeq X^{C_b},
\]
the map from genuine to geometric fixed points followed by $c_r$, which is defined as the
restriction of \cite[Section II.4]{NS}, with which it coincides
when $r=p$ is a prime and $b$ is a power of $p$. Indeed, by the adjunction of
\cite[Proposition II.2.14 and the paragraph after Definition II.2.15]{NS} the map induced by $\Phi_r$ on the maps from an
orbit is the map from the genuine to the geometric fixed points.

\section{The limit over \texorpdfstring{$\SRF$}{S'RF}}\label{sec:limit}

The \emph{genuine cyclotomic sphere} is the sphere spectrum $\Sph$ of $\cC$ with
the equivalences $\Phi_r\Sph\simeq\Sph$ given by Proposition~\ref{prop:susp}; that
these define an object of $\Cycgen$ is shown in the third step of the proof
below.

\begin{theorem}\label{thm:SRF}
For every genuine cyclotomic spectrum $X$ there is a natural equivalence
\[
 \varprojlim_{\SRF}D_X\simeq\map_{\Cycgen}(\Sph,X).
\]
\end{theorem}
\begin{proof}
Let $\cJ\subset\cS^{\op}_{\N}$ be the full subcategory whose objects are the
orbits $O_a$ and $E\F$. It contains $\SRF$ as the full subcategory of the orbits.

\emph{First step: $\varprojlim_{\SRF}D_X\simeq\varprojlim_{\cJ}D_X$.} It suffices
to show that $D_X$ is on $\cJ$ the right Kan extension of its restriction to
$\SRF$. This is a condition at $E\F$. Let $\cK$ be the $\infty$-category of the arrows of $\cJ$ from
$E\F$ to orbits. We have to show that
\begin{equation}\label{eq:kan}
 \map(E\F,X)\longrightarrow\varprojlim_{\cK}D_X
\end{equation}
is an equivalence. An arrow from $E\F$ to $O_a$ over $r$ is a map
$O_a\to r_*E\F\simeq E\F$, and the space of these maps is contractible. The objects of
$\cK$ are thus the pairs $(r,a)$. Let $\cK_1\subset\cK$ be the full subcategory of
the objects with $r=1$; it is equivalent to $\cO^{\op}$. We claim that the
inclusion $\cK_1\subset\cK$ is initial. An object of $\cK_1$ over $(r,a)$ consists
of an integer $a'$ and of an arrow $O_{a'}\to O_a$ over $r$, that is, of a $\T$-map
$O_a\to r_*O_{a'}$. For every $\T$-space $Y$ the $\T$-maps $O_a\to r_*Y$ are the
points of $(r_*Y)^{C_a}=Y^{C_{ra}}$, that is, the $\T$-maps $O_{ra}\to Y$. The
category of the objects of $\cK_1$ over $(r,a)$ is therefore opposite to the
category of the arrows of $\cO$ with source $O_{ra}$. The latter has the initial
object $\id:O_{ra}\to O_{ra}$, and both are weakly contractible, which proves the
claim. Hence restriction is an equivalence
$\varprojlim_{\cK}D_X\simeq\varprojlim_{\cK_1}D_X
=\varprojlim_{\cO^{\op}}\map(O_a,X)$. Its composite with \eqref{eq:kan} is the map
\[
 \map(E\F,X)\longrightarrow\varprojlim_{\cO^{\op}}\map(O_a,X)
\]
given by the maps $O_a\to E\F$. These maps form the colimit cone of \eqref{eq:E},
and $\Sus:\cS\to\cC$ preserves colimits, being induced by a left Quillen
functor. The composite is thus an equivalence, and so is \eqref{eq:kan}.

\emph{Second step: $\varprojlim_{\cJ}D_X\simeq
\varprojlim_{B\N}\map_{\cC}(\Sph,X)$.} For an object $Z$ of $\cJ$, the arrows
$E\F\to Z$ over $r$ are the maps $Z\to r_*E\F\simeq E\F$, and form a contractible space.
Hence the projection $\cJ\to B\N$ induces equivalences from the mapping spaces
$\Map_{\cJ}(E\F,Z)$ to the mapping spaces of $B\N$. For $Z=E\F$ this shows that the full subcategory of $\cJ$ on $E\F$ is mapped
isomorphically to $B\N$; let $e:B\N\to\cJ$ be the inverse, a section of the
projection with value $E\F$. The equivalences above mean that $e$ is left
adjoint to the projection. It is therefore
initial, and the limit over $\cJ$ is the limit over $B\N$ of
$D_X\circ e$. By Proposition~\ref{prop:susp} the value of $D_X\circ e$ is
$\map_{\cC}(\Sph,X)$, and by \eqref{eq:DX} the integer $r$ acts on it by
\begin{equation}\label{eq:action}
 u\longmapsto\bigl(\Sph\simeq\Phi_r\Sph\xrightarrow{\ \Phi_r(u)\ }\Phi_rX
 \xrightarrow{\ c_r\ }X\bigr).
\end{equation}

\emph{Third step.} The section $e$ is cocartesian, since the arrow $E\F\to E\F$ over
$r$ is given by an equivalence $E\F\to r_*E\F$. By Proposition~\ref{prop:susp} the section $\sigma=\Sus\circ e$ of $\pi:\cC^{\op}_{\N}\to B\N$ is cocartesian. The object
of $\Cycgen$ which it defines is the sphere with the equivalences
$\Phi_r\Sph\simeq\Sph$ of Proposition~\ref{prop:susp}; this is the genuine
cyclotomic sphere, again denoted by $\Sph$. With the notation of the proof of
Lemma~\ref{lem:DX}, the functor $\Omega^\infty D_X\circ e$ from $B\N$ to spaces is
classified by the left fibration $\sigma^*\cQ\to B\N$, and its limit is the space of
sections of this fibration \cite[Section 3.3.3]{HTT}. By the definition of
$\cQ$, a section of $\sigma^*\cQ$ is
an arrow $x\to\sigma$ in the $\infty$-category
$\Fun_{B\N}(B\N,\cC^{\op}_{\N})$ of sections of $\pi$. The cocartesian sections
form the full subcategory $(\cC^{\op})^{h\N}=(\Cycgen)^{\op}$
\cite[Section 3.3.3]{HTT}, so that
\[
 \Omega^\infty\varprojlim_{B\N}D_X\circ e\simeq
 \Map_{\Fun_{B\N}(B\N,\cC^{\op}_{\N})}(x,\sigma)=\Map_{\Cycgen}(\Sph,X),
\]
naturally in $X$, by the two-variable form of $\cQ$ in the proof of
Lemma~\ref{lem:DX}. The functors $\varprojlim_{B\N}D_X\circ e$ and
$\map_{\Cycgen}(\Sph,X)$ of $X$ in $\Cycgen$ are exact, with values in
spectra, and a natural equivalence between their composites with
$\Omega^\infty$ lifts uniquely to an equivalence between them
\cite[Corollary 1.4.2.23]{HA}. Under this equivalence the projection of the
limit to the value $D_X(E\F)=\map_{\cC}(\Sph,X)$ is the map induced by the
forgetful functor $\Cycgen\to\cC$: after $\Omega^\infty$ it sends an arrow
$x\to\sigma$ of sections to its value at the object of $B\N$, and the two maps are
natural transformations between exact functors of $X$. On the underlying
objects the action of $r$ is \eqref{eq:action}.
\end{proof}

\begin{remark}
The rotations cannot be omitted. The limit over $\RF$, that is, over the orbits
without rotations, involves the colimit of the orbits $O_a$ for the divisibility
relation instead of $E\F$, and it is the comparison of the two which requires a
completion in \cite{BM}.
\end{remark}

\section{From the pericyclic category to \texorpdfstring{$\SRF$}{S'RF}}
\label{sec:pi}

\subsection{The epicyclic category}
We recall its definition in order to fix the indexing. A \emph{parasimplex} is a
totally ordered set $I$ with an action of $\Z$ by order automorphisms, written
$x\mapsto x+j$, which is isomorphic to $I_n=\frac1{n+1}\Z$ for an integer
$n\geq0$. For parasimplices $I,J$ and $k\geq1$, let $\M_k(I,J)$ be the set of the
nondecreasing maps $\phi:I\to J$ such that $\phi(x+1)=\phi(x)+k$ for all $x$. The
paracyclic category $\para$ has the parasimplices as objects and the elements of
$\M_1(I,J)$ as arrows. The epicyclic category $\epi$ has the same objects; its
arrows $I\to J$ of degree $k$ are the classes of the elements of $\M_k(I,J)$ modulo
$\phi\sim\phi+1$. The degree defines a functor $\Mod:\epi\to B\N$, and the arrows
of degree one form the cyclic category $\Lambda$. We write $n$ for the object
$I_n$.

Let $\mathscr W=\T\rtimes\N$ be the monoid of the maps $x\mapsto\theta+kx$ of $\T$ to
itself, with $\theta\in\T$ and $k\in\N$, so that
\begin{equation}\label{eq:W}
 (\theta,k)(\tau,l)=(\theta+k\tau,kl).
\end{equation}

\begin{lemma}\label{lem:kappa}
There is a functor $\kappa:\epi\to B\mathscr W$ of $\infty$-categories over $B\N$,
represented on a topological category $\cX$ equivalent to $\epi$, which is a cartesian fibration
with fiber $\para$. Its restriction $\Lambda\to B\T$ to the arrows of degree one
is a groupoid completion.
\end{lemma}
\begin{proof}
Let $\cX$ be the topological category with the parasimplices as objects, with
\[
 \cX(I,J)=\coprod_{k\geq1}\bigl(\M_k(I,J)\times\R\bigr)/\Z,
 \qquad j\cdot(\phi,t)=(\phi+j,t+j),
\]
and with the composition
$[\psi,t']\circ[\phi,t]=[\psi\phi,t'+kt]$ for $\psi\in\M_k(J,K)$, which is well
defined because $\psi(\phi+j)=\psi\phi+kj$. The group $\Z$ acts freely on
$\M_k(I,J)$, with quotient the set of arrows $I\to J$ of degree $k$ of $\epi$.
Forgetting the real coordinate is thus an equivalence $\cX\to\epi$: it is the
identity on objects, and on the spaces of arrows its fibers are copies of $\R$. By
\eqref{eq:W}, the map $[\phi,t]\mapsto(t\bmod\Z,k)$, for $\phi\in\M_k(I,J)$,
defines a functor from $\cX$ to $B\mathscr W$. This gives a functor
$\kappa_0:\epi\to B\mathscr W$, and we let $\kappa=\iota\circ\kappa_0$, where $\iota$ is
the automorphism $(\theta,k)\mapsto(-\theta,k)$ of $\mathscr W$, which is compatible with
\eqref{eq:W} and with the projection to $\N$. The sign is chosen for the
comparison with Part~I. The homomorphism
$\tau_n^i\mapsto[x+\frac i{n+1},\frac i{n+1}]$ lifts to $\cX$ the automorphisms
of $I_n$ in $\Lambda$, because $[\id+1,1]=[\id,0]$; hence $\kappa$ sends the
cyclic operator $\tau_n:x\mapsto x+\frac1{n+1}$ to the rotation $-\frac1{n+1}$.
As $\iota$ is an automorphism of $B\mathscr W$ over $B\N$, it suffices to prove the
assertions of the lemma for $\kappa_0$.

Let $kJ$ be the ordered set $J$ on which $1\in\Z$ acts by $x\mapsto x+k$. It is a
parasimplex, the identity map of $J$ belongs to $\M_k(kJ,J)$, and
$\M_l(I,kJ)=\M_{kl}(I,J)$ as sets of maps. For $t_0\in\R$ let
$c=[\id_J,t_0]:kJ\to J$; then $c\circ[\phi,t]=[\phi,t_0+kt]$. In the square
\[
 \begin{array}{ccc}
 \bigl(\M_l(I,kJ)\times\R\bigr)/\Z&\xrightarrow{\ c\,\circ\ }&
 \bigl(\M_{kl}(I,J)\times\R\bigr)/\Z\\[2pt]
 \downarrow&&\downarrow\\[2pt]
 \R/\Z&\xrightarrow{\ t\mapsto t_0+kt\ }&\R/\Z
 \end{array}
\]
the vertical maps are coverings with fibers $\M_l(I,kJ)$ and $\M_{kl}(I,J)$, and the
map between the fibers is bijective. The square is homotopy cartesian for all $I$
and $l$, and this means that $c$ is $\kappa_0$-cartesian
\cite[Proposition 2.4.1.10]{HTT}, whose hypothesis holds because the spaces of
arrows of $\cX$ are coverings of unions of components of $\mathscr W$. Every arrow $(\theta,k)$ of $B\mathscr W$ has such a lift with
target $J$, so that $\kappa_0$ is a cartesian fibration. Its fiber is obtained by
taking the homotopy fibers of the spaces of arrows over the unit of $\mathscr W$, which are
the sets $\M_1(I,J)$, and is therefore $\para$. Over the groupoid $B\T$, the
groupoid completion of $\Lambda$ is the colimit of the groupoid completions of the
fibers, and these are contractible \cite[Corollary B.4]{NS}.
\end{proof}

\begin{remark}
Lemma~\ref{lem:kappa} expresses that $\epi$ is the lax quotient of the paracyclic
category by $\mathscr W$, which is proved in \cite[Lemma 2.1.13]{McCandless} by another route. We have given
a direct proof.
\end{remark}

\subsection{The projection of \texorpdfstring{$\Pi$}{Pi} to
\texorpdfstring{$\SRF$}{S'RF}}
Let $\Fr:\RF\to B\N$ be the functor $f_{r,s}\mapsto s$. In \eqref{eq:Pi} the
category $\Pi$ is the fiber product for $\Mod$ and $\Fr$
\cite[Definition 7.4]{CC8}; we use the identification of $B\N$ with its
opposite. The only isomorphism of $B\N$ is the identity, and thus this fiber
product is also the fiber product of $\infty$-categories. Comparing \eqref{eq:law}
with \eqref{eq:W} one has
\[
 \SRF=(B\mathscr W)^{\op}\times_{B\N}\RF,
\]
since in $(B\mathscr W)^{\op}$ the composite $(\theta,s)\circ(\tau,v)$ is the product
$(\tau,v)(\theta,s)=(v\theta+\tau,vs)$. The functor $\kappa^{\op}$ therefore
induces a functor
\[
 q:\Pi\longrightarrow\SRF,\qquad q(n,a)=a.
\]

\begin{proposition}\label{prop:initial}
The functor $q$ is initial. For every functor $D:\SRF\to\Sp$ one has
$\varprojlim_{\Pi}D\circ q\simeq\varprojlim_{\SRF}D$.
\end{proposition}
\begin{proof}
By Lemma~\ref{lem:kappa} the functor $q$, obtained from $\kappa^{\op}$ by base
change, is a cocartesian fibration with fiber $\para^{\op}$, which is weakly
contractible \cite[Corollary B.4]{NS}. For an object $b$ of $\SRF$, the inclusion
of the fiber $\Pi_b\to\Pi\times_{\SRF}(\SRF)_{/b}$ has a left adjoint, which sends
$(z,u:q(z)\to b)$ to $u_!z$. The two categories have equivalent classifying
spaces, and the second one is weakly contractible.
\end{proof}

\begin{definition}\label{def:coefficient}
For a genuine cyclotomic spectrum $X$, the \emph{pericyclic coefficient} of $X$ is
the functor $\cP_X=D_X\circ q:\Pi\to\Sp$, where $D_X$ is the restriction to $\SRF$
of the functor of Lemma~\ref{lem:DX}.
\end{definition}

One has $\cP_X(n,a)\simeq X^{C_a}$. Theorem~\ref{thm:gen} follows from
Theorem~\ref{thm:SRF} and Proposition~\ref{prop:initial}.

\section{Topological cyclic homology}\label{sec:TC}

\begin{proof}[Proof of Theorem~\ref{thm:pericyclic}]
Let $\Cyc$ be the $\infty$-category of cyclotomic spectra of \cite{NS}: a
cyclotomic spectrum is a spectrum $X$ with an action of $\T$ and maps
$\varphi_p:X\to X^{tC_p}$ for all primes $p$, equivariant for the action of
$\T\simeq\T/C_p$ on the target. By
definition $\TC(X)=\map_{\Cyc}(\Sph,X)$ \cite[Definition II.1.8]{NS}. There is a forgetful functor $\Cycgen\to\Cyc$ \cite[Proposition II.3.4]{NS}. It sends the genuine cyclotomic sphere of Section~\ref{sec:limit} to the
cyclotomic sphere of \cite[Example II.1.2]{NS}. Indeed, the map from $E\F$ to a
point is an $\F$-equivalence which commutes with the functors $r_*$, so that
the section $\sigma$ is equivalent to the one defined by
$\Sph=\Sus(\mathrm{pt})$ and the maps \eqref{eq:eta} for a point. Its
underlying spectrum is $\Sph$ with the trivial action of $\T$, and by the
construction of the forgetful functor
\cite[Propositions II.3.2 and II.3.4]{NS} its image in $\Cyc$ has the Frobenius
\[
 \varphi_p:\Sph\xrightarrow{\ \eqref{eq:eta}\ }\Phi^{C_p}\Sph
 \longrightarrow\Sph^{tC_p}.
\]
The map \eqref{eq:eta} for a point is the unit $\Sph\to\Sph^{C_p}$ of the
adjunction between the inflation along $\T\to\T/C_p$ and the genuine fixed
points, followed by the map from the genuine to the geometric fixed points.
The latter, followed by $\Phi^{C_p}\Sph\to\Sph^{tC_p}$, is the composite
$\Sph^{C_p}\to\Sph^{hC_p}\to\Sph^{tC_p}$ \cite[Section II.2]{NS}. All these
maps are maps of spectra with an action of $\T/C_p$, being values of natural
transformations between functors to $\F$-genuine $\T/C_p$-spectra. Maps of
spectra with $\T/C_p$-action from $\Sph$ to $\Sph^{hC_p}$ correspond by
adjunction to maps of spectra with $\T$-action from $\Sph$ to $\Sph$, and
$\Sph\to\Sph^{C_p}\to\Sph^{hC_p}$ corresponds to the identity, since the
genuine fixed points of a Borel complete object are its homotopy fixed points,
compatibly with the two adjunctions \cite[Theorem II.2.7 and the paragraph after Definition II.2.15]{NS}. Hence
$\varphi_p$ is, as a map of spectra with an action of $\T\simeq\T/C_p$, the
composite $\Sph\to\Sph^{hC_p}\to\Sph^{tC_p}$ of \cite[Example II.1.2]{NS}. 

By \cite[Theorem II.6.9]{NS} the forgetful functor is an equivalence between the full subcategories of
the objects whose underlying spectrum is bounded below. We use this theorem for the action of $\N$ on $\cC$ constructed in
Appendix~\ref{app:genuine}, to which its proof applies, as explained there. Since $A$ is connective,
$\THH(A)$ is bounded below. Let $X_A^{\mathrm{gen}}$ be the genuine cyclotomic spectrum which corresponds to $\THH(A)$ under
this equivalence, and let $\THH(A)^{C_a}$ denote its genuine fixed points. In
\cite{NS}, for their form of the action, the classical orthogonal cyclotomic spectrum of $A$ defines a genuine
cyclotomic spectrum which is bounded below and whose image in $\Cyc$ is $\THH(A)$
\cite[Theorem II.3.7 and Section III.6]{NS}; it is therefore, for that form, the object which
corresponds to $\THH(A)$, and its genuine fixed points are the classical fixed
point spectra. This uses the functor from orthogonal cyclotomic spectra to
genuine cyclotomic spectra of \cite[Theorem II.3.7]{NS}, which we do not
construct for the form of the action given in Appendix~\ref{app:genuine}: the
identification of $\THH(A)^{C_a}$ with the classical fixed point spectra is
that of \cite{NS} for their form of the action, and we do not reprove it here. Put $\cP_A=\cP_{X_A^{\mathrm{gen}}}$.
It is natural in $A$: the functor $A\mapsto\THH(A)$ takes its values in $\Cyc$
\cite[Section III.2]{NS}, the equivalence of \cite[Theorem II.6.9]{NS} has an
inverse on the objects which are bounded below, and $D_X$ is natural in $X$ by
Lemma~\ref{lem:DX}. By Theorem~\ref{thm:gen},
\[
 \varprojlim_{\Pi}\cP_A\simeq\map_{\Cycgen}(\Sph,X_A^{\mathrm{gen}})
 \simeq\map_{\Cyc}(\Sph,\THH(A))=\TC(A).
\]

The composite of $\Lambda^{\op}\to\Pi$, $n\mapsto(n,1)$, with $q$ is
$\kappa^{\op}:\Lambda^{\op}\to(B\T)^{\op}$ followed by the inclusion of the
object $1$ of $\SRF$ with its automorphisms. As $\kappa^{\op}$ is a groupoid
completion on $\Lambda^{\op}$, the limit over $\Lambda^{\op}$ is
\[
 \map(O_1,X_A^{\mathrm{gen}})^{h\T}=\THH(A)^{h\T}=\TCm(A).
\]
In the proof of Theorem~\ref{thm:SRF}, the map from the limit over $\SRF$ to this
one is induced by the $\T$-equivariant family of the maps $O_1\to E\F$. It is the
map $\map_{\cC}(\Sph,X_A^{\mathrm{gen}})\to\map_{\Fun(B\T,\Sp)}(\Sph,\THH(A))$ given by the
forgetful functor from $\cC$ to spectra with an action of $\T$, composed with the
map from $\map_{\Cycgen}(\Sph,X_A^{\mathrm{gen}})$ to $\map_{\cC}(\Sph,X_A^{\mathrm{gen}})$. This is the
canonical map $\TC(A)\to\TCm(A)$.
\end{proof}

\begin{proof}[Proof of Proposition~\ref{prop:cyclic-restriction}]
Let $X_A^{\mathrm{gen}}$ be the genuine cyclotomic spectrum attached to
$\THH(A)$ in the preceding proof. By Definition~\ref{def:coefficient},
$\cP_A=D_{X_A^{\mathrm{gen}}}\circ q$. The composite $q\circ i$ is the
groupoid-completion functor of Lemma~\ref{lem:kappa} followed by the
inclusion of the rotations of $O_1$ in $\SRF$. On these rotations,
$D_{X_A^{\mathrm{gen}}}$ is the spectrum $\THH(A)$ with its circle action:
the rotation by $\theta$ of $O_1$ acts on $\map(O_1,X)$ as the element
$\theta$ of $\T$. By Lemma~\ref{lem:kappa}, the groupoid completion
$\kappa^{\op}$ of $\Lambda^{\op}$, where $(B\T)^{\op}$ is identified with
$B\T$ by the identity, sends the cyclic operator of the object $n$ to the
rotation $-\frac1{n+1}$. By Lemma~\ref{app:lem:orientation} it is therefore
the functor $j$ of \eqref{app:eq:cyclic-coefficient}, for which $E_A=j_!Y_A$
is $\THH(A)$ with the circle action of \cite{NS}. Hence the restricted coefficient is the
pullback $j^*E_A=X_A$ of the realized circle spectrum $E_A$.

The comparison of the limiting cones in the proof of
Theorem~\ref{thm:pericyclic} identifies restriction along $i$ with the
canonical map $\TC(A)\to\TCm(A)$. All the constructions are natural in
$A$. Finally, for any small category $\mathscr I$ and functor
$V:\mathscr I\to\Sp$, the derived completion defined in \eqref{pcompl}
satisfies
\[
 \left(\varprojlim_{\mathscr I}V\right)^\wedge_p
 \simeq \varprojlim_{\mathscr I}(V^\wedge_p).
\]
Indeed, $\Sph/p^n$ is dualizable for every $n$, so that tensoring with it
preserves limits, and the remaining inverse limits commute. This gives
the assertion about completion, with the same restriction map.
\end{proof}

\begin{remark}\label{rem:pullback}
For a cyclotomic spectrum $X$, the spectrum $\TC(X)$ is the fiber of the map
\[
 X^{h\T}\xrightarrow{\ (\varphi_p^{h\T}-\can)_p\ }\prod_p(X^{tC_p})^{h\T}
\]
\cite[Proposition II.1.9]{NS}. As in Section~\ref{app:sec:comparison}, we use
elsewhere the opposite sign, $\can-\varphi$, which has the same fiber. For a genuine cyclotomic spectrum $X$ which is bounded below, the homotopy between $\varphi_p$ and
$\can$ which a point of $\TC(X)$ carries is visible on $\Pi$. At a prime $p$ the genuine fixed points are a homotopy pullback
\[
 X^{C_p}\simeq X\times_{X^{tC_p}}X^{hC_p}
\]
formed with $\varphi_p$ and the canonical map \cite[Lemma II.4.5]{NS}. The
restriction $R_p$ is the first projection, and the Frobenius $F_p$ is the second
one followed by $X^{hC_p}\to X$. A section over $\Pi$ has a value $y$ at level $p$ whose images under $R_p$ and
$F_p$ are both identified with its value $x$ at level $1$. The second component
of $y$ is then a lift $z$ of $x$ to $X^{hC_p}$, and the pullback provides a
homotopy between $\varphi_p(x)$ and $\can(z)$.
\end{remark}

\subsection{Fontaine coefficients and pericyclic sections}
We return to the scalar coefficients of Part~I and use the notation
$R=\mathcal O_C$, $F=C^\flat$, $A_F=W(\mathcal O_F)$.

\begin{corollary}\label{cor:fontaine-pericyclic}
Let $C$ be as in Section~\ref{sec:statement} and set $A=HR$. Then
restriction along $i$ induces the fiber sequence
\[
 R\Gamma_{\Pi}\bigl((\cP_{HR})^\wedge_p\bigr)
 \longrightarrow \mathcal T_R
 \xrightarrow{\ \mathrm{can}-\varphi_{\mathrm{cyc}}\ }
 \TP(R;\Z_p).
\]
On degree-zero homotopy groups its first arrow identifies with the
inclusion
\[
 \Z_p=A_F^{\varphi=1}\ \,\lhook\joinrel\longrightarrow\ A_F.
\]
The ring $A_F$ carries the specialization map and the Witt Frobenius of
Theorem~\ref{thm:main}, and its specialization ideals enter the local-point
comparison of Theorem~\ref{thm:intro}.
\end{corollary}

\begin{proof}
Proposition~\ref{prop:cyclic-restriction}, with derived $p$-completion,
identifies the left-hand term and its map to $\mathcal T_R$ with
$\TC(R;\Z_p)\to\TCm(R;\Z_p)$. The completed fiber sequence is the one
of Section~\ref{app:sec:comparison}. By Proposition~\ref{prop:frobenius}
and the perfectoid calculation, the maps induced by $\mathrm{can}$ and $\varphi_{\mathrm{cyc}}$ in degree zero correspond
to the identity and Witt Frobenius on $A_F$, and
$\pi_1\TP(R;\Z_p)=0$. Consequently the first arrow identifies in degree
zero with the kernel of $1-\varphi$ on $A_F$. In the unique Witt expansion
$\sum_{n\geq0}p^n[a_n]$, being fixed by $\varphi$ is equivalent to having
$a_n^p=a_n$ for all $n$, hence $a_n\in\mathbb F_p$. The kernel is therefore
$W(\mathbb F_p)=\Z_p$, with the indicated inclusion. The remaining
assertions are those of Part~I under the identification of the cyclic
coefficient in Proposition~\ref{prop:cyclic-restriction}.
\end{proof}

We now apply the same comparison to the ring of Section~\ref{sec:points}, on
which the local points act. Let $M=M_p$, let $S=R\langle T^{1/p^\infty}\rangle$
be the $p$-adic completion of $R[M]$, and for a unital monoid homomorphism
$\chi:M\to(R,\cdot)$ let $\operatorname{ev}_\chi$ and $x$ be as in
Proposition~\ref{prop:local}.

\begin{proposition}\label{prop:local-pericyclic}
\begin{enumerate}
\item[\textup{(i)}] Restriction along $i$ induces the fiber sequence
\[
 R\Gamma_{\Pi}\bigl((\cP_{H(R[M])})^\wedge_p\bigr)
 \longrightarrow \TCm(R[M];\Z_p)
 \xrightarrow{\ \mathrm{can}-\varphi_{\mathrm{cyc}}\ }
 \TP(R[M];\Z_p),
\]
whose first term is $\TC(R[M];\Z_p)\simeq\TC(S;\Z_p)$.
\item[\textup{(ii)}] On degree-zero homotopy groups its first arrow identifies
with the inclusion
\[
 \Z_p=W(S^\flat)^{\varphi=1}\ \,\lhook\joinrel\longrightarrow\ W(S^\flat).
\]
\item[\textup{(iii)}] For every $\chi$, the map induced by
$\operatorname{ev}_\chi$ on the degree-zero completed sections over $\Pi$ is
the identity of $\Z_p$. In particular it does not depend on $\chi$, whereas
the map $W(\operatorname{ev}_\chi^\flat)$ which $\operatorname{ev}_\chi$ induces on the degree-zero
completed sections over $\Lambda^{\op}$ determines $x$.
\end{enumerate}
\end{proposition}

\begin{proof}
Proposition~\ref{prop:cyclic-restriction}, with derived $p$-completion,
identifies the first term and its map with $\TC(R[M];\Z_p)\to\TCm(R[M];\Z_p)$,
and the fiber sequence is the one of Section~\ref{app:sec:comparison} for the
connective ring spectrum $H(R[M])$. By the proof of
Proposition~\ref{prop:local}, the map $\THH_\Sph(H(R[M]))\to\THH_\Sph(HS)$ is an
equivalence modulo $p$; it is a map of cyclotomic spectra, and it therefore
identifies the three terms of the sequence, and the two maps, with those of $S$:
homotopy fixed points and the Tate construction are exact and thus preserve
equivalences modulo $p$, and the equivalence on $\TC$ follows from the fiber
sequence. This proves~(i).

The ring $S$ is integral perfectoid. The calculation of
\cite[Propositions 6.2--6.3]{BMS} gives $\pi_0\TCm(S;\Z_p)\cong W(S^\flat)$ and
$\pi_1\TP(S;\Z_p)=0$, and, \cite[Section 6]{BMS} being written for an arbitrary
perfectoid ring, the maps
induced by $\mathrm{can}$ and $\varphi_{\mathrm{cyc}}$ in degree zero correspond
to the identity and to the Witt Frobenius of $W(S^\flat)$. The first arrow
therefore identifies in degree zero with the kernel of $1-\varphi$ on
$W(S^\flat)$, which consists of the Witt vectors $\sum_{n\geq0}p^n[a_n]$ with
$a_n^p=a_n$ for all $n$. The ring
$S^\flat\cong\mathcal O_F\langle t^{1/p^\infty}\rangle$ is an integral domain,
the Gauss norm being multiplicative (two nonzero elements of
$\mathcal O_F[t^{1/p^\infty}]$ lie in a common $\mathcal O_F[t^{1/p^r}]$, and the
norm extends to the completion by continuity), so that the elements $a$ with $a^p=a$ are
those of $\mathbb F_p$. The kernel is thus $W(\mathbb F_p)=\Z_p$, which
proves~(ii).

The map $\operatorname{ev}_\chi:S\to R$ induces a map from the fiber sequence
of~(i) to that of Corollary~\ref{cor:fontaine-pericyclic}. By
Proposition~\ref{prop:local} it is $W(\operatorname{ev}_\chi^\flat)$ on the
degree-zero completed cyclic sections, and hence its restriction to the
kernels of $1-\varphi$ on the degree-zero completed sections over $\Pi$. This
restriction is the identity of $W(\mathbb F_p)$. Finally
$W(\operatorname{ev}_\chi^\flat)$ sends $[t]$ to $[x]$.
\end{proof}

Thus the local points are seen by the cyclic direction of the pericyclic
coefficient and not by its degree-zero sections over $\Pi$: the classes on
which the evaluations differ, such as $[t]$ and the element $\eta$ of
Section~\ref{sec:points}, are
not fixed by Frobenius. We do not examine here the other homotopy groups of
these sections.

The coefficient $\cP_{HR}$ thus contains a cyclic direction from which one
extracts the Fontaine coefficient, and further arrows expressing the
cyclotomic compatibilities. For the geometric construction one retains
the cyclic sections, their multiplication, and the cyclotomic comparison
maps, as in Part~I. The sections over the entire pericyclic category
perform the additional operation of imposing those compatibilities. Part~I uses
the two maps $\mathrm{can}$ and $\varphi_{\mathrm{cyc}}$ out of the completed
cyclic sections; Corollary~\ref{cor:fontaine-pericyclic} and
Proposition~\ref{prop:local-pericyclic} identify the fiber of their difference
with the completed sections over $\Pi$.\vspace{.08in}

\noindent\textbf{A final optimistic note.}
This paper was finalized at the close of a year that witnessed the transformative power of artificial intelligence in scientific research. We hope that this paper will inspire in the reader a renewed sense of optimism about the future of human creativity and discovery in mathematics.

\appendix

\section{Spectral realization and cyclic coefficients}\label{app:spectral}
\numberwithin{equation}{subsection}
\numberwithin{theorem}{subsection}

This appendix supplies the general constructions used in
the Introduction, in
Sections~\ref{sec:dictionary}--\ref{sec:fontaine}, and in Part~II.
Here $R$ denotes a general ring or semiring as specified in each
statement, and $\THH(A)$ means absolute topological Hochschild
homology $\THH_{\Sph}(A)$. The subgroup $C_p\subset\T$ of order
$p$ used below is the group denoted $G_p$ in
Section~\ref{sec:fontaine}.

\subsection{Arithmetic data before realization}\label{app:sec:data}

The combinatorial approach to arithmetic over $\Fone$ developed
in \cite{CC1} uses $\Gamma$-sets, reduced functors
on finite pointed sets, as its basic objects. It has led to a
description of the Gromov norm through homology with such
coefficients \cite{CC2}, with exact agreement in all dimensions
established in \cite{LMNormalized}, and to an integer-valued
Riemann--Roch formula for the ring $\Z$ \cite{CC3}.

These results illustrate a guiding purpose of absolute arithmetic:
to uncover the combinatorial structures underlying geometric
and arithmetic invariants. Spectral realization brings additional
tools to this theory. It sends its unit to the sphere spectrum
$\Sph$ and the $\Gamma$-ring of integers to $H\Z$, giving
\begin{equation}\label{app:eq:sphere-integers}
 \Sph\longrightarrow H\Z.
\end{equation}
This is the precise sense in which the integers form an algebra
over the sphere, in the language of \emph{brave new rings}.

For a unital associative $\Gamma$-ring $\mathcal A$, the passage
studied here is
\[
 \mathcal A\longmapsto A=\spfun(\mathcal A)
 \longmapsto E_A=\THH(A)\longmapsto X_A,
\]
where $E_A$ retains its circle action and $X_A$ is its presentation
as a cyclic local system. Its derived cyclic sections recover
$\TCm(A)$, and the Tate diagonal supplies the Frobenius needed
for the comparison with $\TP(A)$. The following subsections give
the general constructions used in the main text.

\subsubsection{Finite pointed sets and arithmetic examples}
Write $k_+=\{*,1,\ldots,k\}$ and let $\Fin$ be the category of
finite pointed sets. We use the convention $\Gamma^{\op}=\Fin$,
with a skeleton understood. A $\Gamma$-set is a reduced functor
$G:\Fin\to\mathrm{Set}_*$, so $G(0_+)=\{*\}$; its values carry
no topology. The unit is the identity functor $\Fone(K)=K$,
denoted $\Sph$ in \cite{CC1}. We distinguish this functor
from its spectral realization $\Sph$.

For an unpointed discrete monoid $M$, put
$\Fone[M](K)=M_+\wedge K$, with an absorbing basepoint adjoined
to $M$. An ordinary ring or semiring $R$ gives
\[
 \HG R(K)=\bigoplus_{k\in K\setminus\{*\}}R,
\]
pointed by zero. A pointed map $f:K\to L$ acts by
\begin{equation}\label{app:eq:pushforward}
 \bigl(\HG R(f)(x)\bigr)_\ell
   =\sum_{f(k)=\ell}x_k,\qquad \ell\ne *.
\end{equation}
Thus the fold $2_+\to1_+$ records addition. Coordinates sent
to the basepoint are discarded.

No specialness condition is imposed: the maps
$G(k_+)\to G(1_+)^k$ need not be bijective. For $\Fone$,
already the map at $k=2$ misses $(1,1)$.

\subsubsection{The Day product}
The smash product of finite pointed sets induces the closed
symmetric monoidal Day product $\wedge_\Gamma$, with unit $\Fone$.
Its universal property identifies maps $G\wedge_\Gamma H\to J$
with natural families
\[
 G(K)\wedge H(L)\longrightarrow J(K\wedge L).
\]
The internal Hom is
$\underline{\Hom}_\Gamma(H,J)(K)=\Nat_*(H,J(K\wedge-))$;
see \cite[Theorem 2.1.2.4]{DGM} and
\cite[Theorem 2.2]{Lydakis}.

A unital $\Gamma$-ring is a monoid for this product.
Its external multiplication is associative and unital;
commutativity means compatibility with interchanging $K$ and $L$.
The monoid law of $M$ and multiplication of $R$ give these
structures on $\Fone[M]$ and $\HG R$. In the latter case the
external product is $(x_k),(y_\ell)\mapsto(x_ky_\ell)$.

\subsubsection{Norm constraints}\label{app:subsec:why-combinatorial}
The framework also accommodates the subfunctor
\begin{equation}\label{app:eq:ball}
 \mathcal B(K)=
 \left\{(x_k)_{k\ne *}:\sum_{k\ne *}|x_k|\le1\right\}
 \subset\HG\R(K).
\end{equation}
These are pointed sets. The triangle inequality preserves
them under \eqref{app:eq:pushforward}, and
$\sum_{k,\ell}|x_ky_\ell|=(\sum_k|x_k|)(\sum_\ell|y_\ell|)$
preserves them under the external product. The basis vectors supply the
unit, so $\mathcal B$ is a commutative $\Gamma$-ring
\cite[Proposition 6.1(i)]{CC1}.
Although $\mathcal B(1_+)=[-1,1]$ is not closed under ordinary
addition, the functor records the admissible finite sums.
This norm information is lost under spectral realization,
as shown below.

\subsection{From \texorpdfstring{$\Gamma$}{Gamma}-sets to spectra}\label{app:sec:realization}

\subsubsection{The Dold--Kan analogy and stable localization}
\label{app:subsec:dold-kan}
Write $\Sp$ for the $\infty$-category of spectra and $\Sp_{\ge0}$
for its full subcategory of connective spectra.
Spectral realization can be understood as a passage from
combinatorial arithmetic to a spectral form of homological
algebra. The guiding analogy is the Dold--Kan correspondence
\[
 s\mathrm{Ab}\simeq\mathrm{Ch}_{\ge0}(\Z),
\]
where the left side consists of simplicial abelian groups and
the right side of chain complexes in nonnegative homological
degrees \cite[Theorem 14.24.3, Tag 019G]{Stacks}.
After inverting weak equivalences, respectively quasi-isomorphisms,
these categories model connective $H\Z$-modules
\cite[Theorem 4.4]{Schwede}. Thus simplicial objects provide
an alternative to introducing chain complexes directly.

For $\Gamma$-sets, passing to simplicial objects gives precisely
$\Gamma$-spaces:
\[
 s(\GSet)\cong\GSp
 =\Fun_*(\Fin,s\mathrm{Set}_*).
\]
Here $s\mathrm{Set}_*$ denotes pointed simplicial sets, and
$\Fun_*$ means reduced functors, sending $0_+$ to the one-point
simplicial set. The identification simply interchanges the
simplicial and finite-pointed-set variables
\cite[\S2.1.1.3, p.~66]{DGM}.
An additional localization is essential. A map of $\Gamma$-spaces
is a \emph{stable equivalence} if it induces isomorphisms on the
stable homotopy groups of the associated spectra. Localizing at
these maps gives the homotopy theory of connective spectra;
in particular, there is an equivalence of homotopy categories
\[
 \operatorname{Ho}_{\mathrm{st}}(\GSp)
 \simeq\operatorname{Ho}(\Sp_{\ge0}).
\]
See \cite[Definition 2.2.1.5, Theorem 2.2.1.6,
and \S2.2.1.5, pp.~84--87]{DGM}.
Inverting only the objectwise weak equivalences would retain
a larger homotopy theory. Unlike Dold--Kan itself, the spectral
comparison is therefore a statement after the specified
homotopy localization, not an equivalence of the original
combinatorial categories.

The fibrant representatives for this stable model structure are
the pointwise fibrant, \emph{very special} $\Gamma$-spaces. Specialness means
that the Segal maps, induced by the projections $k_+\to1_+$,
\[
 X(k_+)\longrightarrow X(1_+)^k
\]
are weak equivalences. The fold $2_+\to1_+$ then induces
addition on $\pi_0X(1_+)$; very specialness requires this
commutative monoid to be a group
\cite[Definition 2.1.2.2 and Corollary 2.2.1.7]{DGM}.
Every $\Gamma$-space admits a stable equivalence to such a
representative. These conditions concern the replacement;
they are not imposed on the original $\Gamma$-set.

A discrete $\Gamma$-set $G$ enters this framework as the
constant simplicial $\Gamma$-set $cG$. Its spectral realization
is the composite
\[
 \GSet\xrightarrow{\ c\ }\GSp
 \xrightarrow{\ \spfun\ }\Sp_{\ge0}.
\]
No choice of simplicial resolution is needed merely to define
this functor: the prolongation and assembly below give its
associated spectrum \cite[Definition 2.2.1.8]{DGM}.
For instance, $\Fone(K)=K$ prolongs to the identity on pointed
simplicial sets, so its values on spheres give $\Sph$.
Being constant in the added simplicial variable does not
force its realization to have homotopy only in degree zero.
By contrast, $\HG\Z$ realizes to $H\Z$, as recalled below.
The parallel is thus between homological algebra over $H\Z$
and a spectral theory over the sphere, whose modules are spectra.

For the cyclic constructions we work in the full stable
$\infty$-category $\Sp$, or an equivalent model retaining
homotopy coherences. Its connective subcategory is not stable:
desuspension and homotopy limits can leave it. The ordinary
stable homotopy category alone does not retain the coherences
used in derived cyclic diagrams and circle actions.
Multiplicative structures supply the cyclic bar construction
of Section~\ref{app:sec:cyclic}; cyclotomic Frobenius supplies
the additional structure of Section~\ref{app:sec:frobenius}.
In particular, $\THH(A)$ is connective for connective $A$,
whereas its homotopy fixed points $\TCm(A)$ need not be.
The negative homotopy groups are essential to the multiplication
formula of Corollary~\ref{cor:ideal}.

\subsubsection{Prolongation and assembly}
Extend $G$ to a pointed set $U$ by
\[
 \widehat G(U)=
 \operatorname*{colim}_{K\subset U,\ K\ \mathrm{finite\ pointed}}G(K),
\]
and to pointed simplicial sets degreewise. There are natural
assembly maps
\[
 U\wedge\widehat G(V)\longrightarrow\widehat G(U\wedge V),
 \qquad u\wedge z\longmapsto\widehat G(i_u)(z),
 \quad i_u(v)=u\wedge v.
\]
Reducedness makes the formula well defined at the basepoint.
It extends degreewise to simplicial sets
\cite[\S2.2.1.1--\S2.2.1.2]{DGM}.

With $S^1=\Delta[1]/\partial\Delta[1]$ and $S^n=(S^1)^{\wedge n}$,
a model for the associated spectrum has $n$-th space
$\widehat G(S^n)$ and structure maps supplied by assembly.
Natural transformations commute with these maps, giving
\begin{equation}\label{app:eq:realization}
 \spfun:\GSet\longrightarrow\Sp_{\ge0}.
\end{equation}
This is the discrete case of the associated-spectrum functor
of \cite[Definition 2.2.1.8]{DGM}; connectivity follows from
its Lemma 2.2.1.3. Specialness is unnecessary.

\subsubsection{Examples and loss of information}\label{app:subsec:unit-rings}
Prolongation of the identity is the identity. Consequently
\[
 \spfun(\Fone)=\Sph,\qquad
 \spfun(\Fone[M])=\Sigma^\infty_+M=:\Sph[M].
\]
For an ordinary ring $R$, prolongation of $\HG R$ is the reduced
free simplicial $R$-module. Its homotopy groups compute reduced
homology; on $S^n$, $n\ge1$, they equal $R$ in degree $n$ and
vanish otherwise. Assembly therefore gives
\[
 \spfun(\HG R)\simeq HR
\]
\cite[Examples 2.1.2.1 and 2.1.4.3]{DGM}.
In particular, $\Fone\to\HG\Z$ realizes to
\eqref{app:eq:sphere-integers}. The spectra $\Sph$ and $H\Z$
have the same $\pi_0$, while only the former retains the
higher stable homotopy groups of spheres.

\begin{remarkx}[Realization forgets combinatorial information]
Assembly gives a stable equivalence
\[
 \spfun(G)\vee\spfun(G)\simeq\spfun\bigl(G(2_+\wedge-)\bigr)
\]
\cite[Lemma 2.2.1.3(3)]{DGM}, under which the two projections
and the fold become projections and addition.
For $\mathcal B$, the natural map $x\mapsto(x/2,x/2)$ has
fold the identity and projections $m:x\mapsto x/2$.
Hence $1=2\,\spfun(m)$ in the stable homotopy category,
so $\spfun(m)$ is invertible. The balls of radii $2^n$,
whose union is $\HG\R$, are identified with $\mathcal B$
by scaling; their inclusions correspond to $m$.
Prolongation commutes with filtered colimits by construction,
and homotopy groups do so by \cite[Proposition A.2.5.3]{DGM}.
Hence spectral realization preserves these colimits, and
the inclusion induces
\[
 \spfun(\mathcal B)\simeq H\R,
\]
with $\R$ discrete, although $\mathcal B\ne\HG\R$.
The inclusion preserves the external products and unit, so this
is an equivalence of commutative ring spectra. The scaling
and halving maps used in its proof are only maps of $\Gamma$-sets.

For a semiring $R$ with idempotent addition, the diagonal
$x\mapsto(x,x)$ has fold and both projections equal to
the identity. Thus $1=1+1$ on $\spfun(\HG R)$, and this
spectrum is zero. This also follows from
$\spfun(\HG R)\simeq H(R^{\mathrm{gp}})$, where
$R^{\mathrm{gp}}$ is the additive group completion
\cite[Example A6]{Schwede}.
\end{remarkx}

\subsubsection{Multiplication and derived tensor products}
An external multiplication prolongs to
$\widehat G(S^m)\wedge\widehat G(S^n)\to\widehat G(S^{m+n})$.
With associativity and the unit it gives, after geometric realization,
an orthogonal ring spectrum.
The functor $\spfun$ is lax symmetric monoidal, from $\Gamma$-sets with the
product $\wedge_\Gamma$ to $\Sp$ with $\otimes_\Sph$: geometric realization,
prolongation, and restriction to orthogonal spectra are lax symmetric monoidal
\cite[Propositions 3.3 and 3.4 and Section 19]{MMSS}, and so is the functor from orthogonal
spectra to $\Sp$ \cite[Section II.2 and Theorem A.7]{NS}.
A unital associative $\Gamma$-ring therefore realizes to an
$E_1$-ring spectrum, and a commutative $\Gamma$-ring to an
$E_\infty$-ring spectrum; for $\Gamma$-rings see
\cite[Definition 2.1.4.1 and Remark 2.1.4.2]{DGM},
\cite[pp.~337--338]{Schwede}.

Throughout, $\otimes_\Sph$ denotes the \emph{derived} smash
product, the homotopy-invariant tensor product of spectra.
In a concrete model it is computed using suitable replacements.
The raw Day product has a coherent comparison map
\[
 \spfun(G)\otimes_\Sph\spfun(H)
 \longrightarrow\spfun(G\wedge_\Gamma H).
\]
This need not be an equivalence for arbitrary discrete
$\Gamma$-sets. Deriving the Day product in $\Gamma$-spaces gives
\begin{equation}\label{app:eq:derived-day}
 \spfun(G\wedge_\Gamma^{\mathbf L}H)
 \simeq\spfun(G)\otimes_\Sph\spfun(H).
\end{equation}
See \cite[Proposition 2.2.1.9 and Corollary 2.2.1.10]{DGM}
and \cite[Theorems 5.11--5.12]{Lydakis}.
The construction of multiplication uses the coherent comparison
map, without requiring an inverse to the raw comparison.

\begin{proposition}\label{app:prop:monoid}
For an ordinary commutative ring $R$ and an unpointed discrete
commutative monoid $M$, there is a natural equivalence of
commutative $HR$-algebras
\[
 HR\otimes_\Sph\Sph[M]\simeq H(R[M]).
\]
\end{proposition}
\begin{proof}
The equality $\Fone[M]=\bigvee_{m\in M}\Fone$ realizes to
$\Sph[M]=\bigvee_{m\in M}\Sph$.
Tensoring gives $\bigvee_{m\in M}HR$, with only homotopy group
$R[M]$ in degree zero. Multiplication sends the summands
indexed by $m,n$ to that indexed by $mn$, multiplying
coefficients. This is the ordinary monoid-algebra product.
\end{proof}

At the combinatorial level,
$\Fone[M]\wedge_\Gamma\HG R=\bigvee_{m\in M}\HG R$
is generally not $\HG(R[M])$. Their realizations are equivalent.
Spectral realization thus connects the two arithmetic
frameworks without identifying their original objects.

\subsection{The cyclic bar and cyclic local systems}\label{app:sec:cyclic}

\subsubsection{The cyclic bar}
Let $A$ be a unital associative ring spectrum. Its cyclic bar is
\begin{equation}\label{app:eq:cyclic-bar}
 Y_A:\Lambda^{\op}\longrightarrow\Sp,\qquad
 Y_A([n])=A^{\otimes_\Sph(n+1)}.
\end{equation}
Faces multiply neighboring factors, degeneracies insert the
unit, and cyclic operators rotate factors. The last face
multiplies after moving the last factor next to the first.
Neither commutativity nor connectivity is required.
For commutative $A$ these are maps of commutative ring spectra;
for connective $A$ the terms and realization are connective
\cite[Definition III.2.3 and Construction IV.2.1]{NS}.

The realization of the underlying simplicial diagram is
\[
 |Y_A|_{\Delta^{\op}}
 =\operatorname*{colim}_{[n]\in\Delta^{\op}}
       A^{\otimes_\Sph(n+1)}
 =\THH(A).
\]
Its cyclic structure supplies a circle action. The full colimit
over $\Lambda^{\op}$ will instead give homotopy orbits.

\subsubsection{The reflector onto local systems}
A cyclic local system is a functor $X:\Lambda^{\op}\to\Sp$
sending every arrow to an equivalence.
Equivalently, all faces and degeneracies are equivalences,
or its underlying simplicial diagram is equivalent to a constant
one. The equivalence follows from the iterated degeneracies
$X_0\to X_n$; cyclic operators are already invertible.
The cyclic diagram itself need not be constant: its coherences
can retain a nontrivial circle action.

The $\infty$-groupoid completion of the cyclic category is
$B\Lambda\simeq B\T\simeq K(\Z,2)$, where $\T=S^1$.
Let $j:\Lambda^{\op}\to B\T$ be the localization functor, with the
orientation fixed by Lemma~\ref{app:lem:orientation} below.
Restriction $j^*:\Fun(B\T,\Sp)\to\Fun(\Lambda^{\op},\Sp)$ is fully faithful,
with essential image the local systems.
Its left adjoint is left Kan extension $j_!$
\cite[Section 1]{Hoyois}. Thus
\begin{equation}\label{app:eq:reflector}
 P=j^*j_!,\qquad \eta_Y:Y\longrightarrow PY
\end{equation}
is an idempotent reflector. For every local system $Z$,
\begin{equation}\label{app:eq:universal}
 \Map_{\Fun(\Lambda^{\op},\Sp)}(PY,Z)\simeq\Map_{\Fun(\Lambda^{\op},\Sp)}(Y,Z).
\end{equation}
If $U$ forgets the circle action, the realization theorem
\cite[Proposition 1.1 and Corollary 1.2]{Hoyois} gives
\begin{equation}\label{app:eq:hoyois}
 Uj_!Y\simeq |Y|_{\Delta^{\op}}.
\end{equation}
\begin{lemma}\label{app:lem:orientation}
Let $\tau_n:x\mapsto x+\frac1{n+1}$ be the cyclic operator of the object $n$;
it generates the group $C_{n+1}$ of the automorphisms of $n$ in $\Lambda$ and
in $\Lambda^{\op}$.
\begin{enumerate}
\item[\textup{(i)}] For a groupoid completion $j:\Lambda^{\op}\to B\T$ there
is a sign $\operatorname{sgn}(j)=\pm1$ such that, for all $n$, the map
$BC_{n+1}\to B\T$ induced by $j$ is given by the character
$\tau_n\mapsto\frac{\operatorname{sgn}(j)}{n+1}$ of $C_{n+1}$ with values in
$\T=\R/\Z$. Two groupoid completions with the same sign are homotopic as functors
to $B\T$, and
the inversion of $\T$ changes the sign.
\item[\textup{(ii)}] If $\operatorname{sgn}(j)=-1$, the functor $j_!$ is the realization of
cyclic objects with the circle action of \cite{NS}, normalized by its comparison
with the topological realization \cite[Proposition B.5 and Corollary B.14]{NS}.
\end{enumerate}
\end{lemma}

\begin{proof}
Two groupoid completions of $\Lambda^{\op}$ differ by an equivalence of
$B\T=K(\Z,2)$, which is homotopic to the identity or to the map induced by the
inversion of $\T$; the latter replaces each character by its inverse. The
functor $\kappa^{\op}$ of Lemma~\ref{lem:kappa}, restricted to
$\Lambda^{\op}$, is a groupoid completion, where $(B\T)^{\op}$ is identified
with $B\T$ by the identity of the commutative group $\T$, and by the proof of
that lemma its characters are $\tau_n\mapsto-\frac1{n+1}$. This proves (i),
since $\frac13\neq-\frac13$ in $\T$.

The functor of \cite[Proposition B.5]{NS} is the colimit over the opposite of
the paracyclic category with its residual action of $B\Z=\T$; it is the left
Kan extension along a groupoid completion $j_0$ of $\Lambda^{\op}$, the quotient
by $B\Z$ of the functor from the opposite of the paracyclic category to a point. For the
cyclic set $h_n$ represented by the object $n$, the object $(j_0)_!h_n$ is
the $\T$-torsor corepresented by the object of $B\T$, on which $C_{n+1}$ acts
through $j_0$. By \cite[Corollary B.14]{NS} it is the topological realization
of $h_n$, which is $|\Delta^n|\times\R/\Z$ with $\T$ acting by translation of
the last coordinate and $\tau_n$ acting by
\[
 (x_0,\ldots,x_n,\alpha)\longmapsto(x_n,x_0,\ldots,x_{n-1},\alpha-x_n)
\]
\cite[Remark B.11]{NS}. The orbit of the barycenter under $\T$ is stable under
$C_{n+1}$, and $\tau_n$ acts on it as the translation by $-\frac1{n+1}$; its
inclusion is an equivalence of $\T$-spaces which commutes with the action of
$C_{n+1}$. Hence
$\operatorname{sgn}(j_0)=-1$, and (ii) follows from (i).
\end{proof}

\begin{proposition}\label{app:prop:reflection}
The unit $\eta_Y$ has local target and induces an equivalence
on simplicial realizations. If $u:Y\to Z$ has these two
properties, its factorization through $\eta_Y$ is an equivalence
$PY\simeq Z$. A map of cyclic diagrams is inverted by $P$
exactly when its simplicial realization is an equivalence.
\end{proposition}
\begin{proof}
The target of $\eta_Y$ is local. Applying $j_!$ to the unit
gives an equivalence because the counit $j_!j^*\to\mathrm{id}$
is an equivalence. Equation~\eqref{app:eq:hoyois} therefore shows
that $\eta_Y$ preserves simplicial realization.
The factorization follows from \eqref{app:eq:universal}.
For a local system, the underlying simplicial diagram is
constant up to equivalence and $B\Delta$ is contractible.
Its degree-zero value therefore agrees with its realization.
The factorization is an equivalence at degree zero, hence in
every degree. The last assertion follows from \eqref{app:eq:hoyois},
since forgetting a circle action detects equivalences.
\end{proof}

The contractibility of $B\Delta$ does not trivialize the realization
of a varying diagram. In particular, $j_!Y$ uses the whole
simplicial realization and its circle action, not the value of
$Y$ at a single object. The reflector changes the presentation
while preserving that realized circle spectrum.

\subsubsection{The cyclic coefficient}
Define
\begin{equation}\label{app:eq:cyclic-coefficient}
 E_A=j_!Y_A,\qquad X_A=j^*E_A=PY_A.
\end{equation}
Then, by Lemma~\ref{app:lem:orientation}, $E_A$ is $\THH(A)$ with its circle
action \cite[Definition III.2.3]{NS}, and every value
of $X_A$ is equivalent to $\THH(A)$.
In contrast, $(Y_A)_0=A$, and the faces of $Y_A$ need not be
equivalences.

For a circle spectrum $E$, write
$E_{h\T}=\operatorname*{colim}_{B\T}E$ and
$E^{h\T}=\operatorname*{lim}_{B\T}E$.
Transitivity of Kan extension and the universal property of
groupoid completion give
\begin{equation}\label{app:eq:limits}
 \operatorname*{colim}_{\Lambda^{\op}}Y_A\simeq(E_A)_{h\T},
 \qquad
 \operatorname*{lim}_{\Lambda^{\op}}j^*E\simeq E^{h\T}.
\end{equation}
The second identity holds for every circle spectrum $E$; for $E=E_A$
it uses the local coefficient $X_A=j^*E_A$.

\subsection{A common cyclic coefficient}\label{app:sec:coefficient}

The coefficient $X_A$ precedes the choice of an invariant.
From the corresponding circle spectrum one obtains homotopy
orbits, negative topological cyclic homology
$\TCm(A)=E_A^{h\T}$, and topological periodic cyclic homology
$\TP(A)=E_A^{t\T}$. The Tate construction is recalled in the
next section. These are constructions in a stable category;
they do not identify rings with cyclic objects or recover a
ring from its Hochschild homology.

For commutative ring spectra $A,B$ there are natural equivalences
\begin{equation}\label{app:eq:cyclic-monoidal}
 E_{A\otimes_\Sph B}\simeq E_A\otimes_\Sph E_B,\qquad
 X_{A\otimes_\Sph B}\simeq X_A\otimes_{\mathbf1}X_B.
\end{equation}
These are equivalences of commutative ring spectra with
circle action, respectively of local systems of commutative
ring spectra. The circle action on the right is diagonal, and
local systems use pointwise tensor product, written
$\otimes_{\mathbf1}$ after its unit $\mathbf1\simeq X_{\Sph}$.
Indeed, the cyclic bars agree degreewise after rearranging
factors. Tensoring preserves colimits separately, and the
diagonal of $\Delta^{\op}$ is final, so realization preserves
this tensor product with its circle action
\cite[Construction IV.2.1]{NS}. The equivalences respect
associativity, symmetry, and units coherently; the unit coefficient
$X_{\Sph}\simeq\mathbf1$ is the constant sphere local system.
Thus, for an ordinary commutative ring $R$ and a commutative
ring spectrum $A$, extension of scalars gives
\[
 X_{HR\otimes_\Sph A}\simeq X_{HR}\otimes_{\mathbf1}X_A.
\]

Combining \eqref{app:eq:cyclic-monoidal} with Proposition~\ref{app:prop:monoid}
gives
\[
 X_{H(R[M])}\simeq X_{HR}\otimes_{\mathbf1}X_{\Sph[M]}.
\]
This is the compatibility with extension of scalars needed
for monoid algebras. It concerns the coefficient; $\TCm$
is not asserted to preserve tensor products.

Write $R\Gamma_\Lambda(X)=\lim_{\Lambda^{\op}}X$.
For any prime $p$, derived completion gives
\[
 R\Gamma_\Lambda\bigl((X_A)^\wedge_p\bigr)
 \simeq\bigl(E_A^{h\T}\bigr)^\wedge_p
 \simeq\TCm(A;\Z_p).
\]
Indeed, completion is the limit of tensoring with the finite
Moore spectra $\Sph/p^n$. Their dualizability implies that
these tensor products, and hence completion, preserve limits.

\subsection{Cyclotomic Frobenius}\label{app:sec:frobenius}

\subsubsection{The Tate construction}
For an action of a finite group $G$ on a spectrum $E$, put
\[
 E^{tG}=\operatorname{cofib}
       \bigl(E_{hG}\xrightarrow{\mathrm{Nm}_G}E^{hG}\bigr).
\]
For a circle action the norm sequence has a suspension:
\[
 \Sigma(E_{h\T})\xrightarrow{\mathrm{Nm}_{\T}}
       E^{h\T}\longrightarrow E^{t\T}
\]
\cite[Corollary I.4.3]{NS}.
It defines the canonical map
$\mathrm{can}:\TCm(A)\to\TP(A)$.

A cyclotomic structure supplies further maps, one for each prime
$p$. Set $C_p=\{z\in\T:z^p=1\}$, and let
$\rho_p:\T\xrightarrow{\sim}\T/C_p$ be inverse to
$[z]\mapsto z^p$. The cyclotomic Frobenius of $\THH$ is
\[
 \varphi_p:E_A\longrightarrow\rho_p^*(E_A^{tC_p}),
\]
a map of circle spectra. The pullback normalizes the residual
$\T/C_p$-action. The circle action by itself does not specify
this map.

\subsubsection{The Tate diagonal and cyclic subdivision}
For a spectrum $V$, the Tate diagonal is a natural map
\[
 \Delta_p:V\longrightarrow(V^{\otimes_\Sph p})^{tC_p},
\]
where $C_p$ permutes the factors
\cite[Definition III.1.4]{NS}.
The Tate target is essential: in $(V\oplus W)^{\otimes p}$,
mixed words occur in free $C_p$-orbits, whose induced spectra
have zero Tate construction. This explains the additivity
mechanism behind the diagonal.

In cyclic degree $n$ it gives
\[
 A^{\otimes_\Sph(n+1)}
 \longrightarrow
 \bigl(A^{\otimes_\Sph p(n+1)}\bigr)^{tC_p}.
\]
The target uses degree $n$ of the $p$-fold edgewise subdivision
$\operatorname{sd}_pY_A$: the string consists of $p$ blocks
rotated by $C_p$.
The equivariant multivariable naturality of the Tate diagonal
supplies compatibility with the cyclic structure
\cite[Section III.2 and Corollary III.3.8]{NS}.
On simplicial realization, the construction is
\[
 E_A\longrightarrow
 \bigl|(\operatorname{sd}_pY_A)^{tC_p}\bigr|_{\Delta^{\op}}
 \longrightarrow
 \bigl|\operatorname{sd}_pY_A\bigr|_{\Delta^{\op}}^{tC_p}
 \simeq E_A^{tC_p}.
\]
The second arrow is a comparison map, not an asserted
equivalence. With the residual action normalized by $\rho_p$,
this is $\varphi_p$.
For commutative $A$, it is multiplicative
\cite[Construction IV.2.1]{NS}.

\subsection{The canonical and Frobenius maps}\label{app:sec:comparison}

Assume now that $A$ is connective, so $E_A$ is bounded below.
For each prime $p$, put $Q_p=\rho_p^*(E_A^{tC_p})$.
The bounded-below Tate comparison
\cite[Lemma II.4.2]{NS} gives
\[
 Q_p^{h\T}\simeq(E_A^{t\T})^\wedge_p.
\]
Completing the canonical map and the homotopy fixed points of $\varphi_p$
therefore produces two maps with the same target:
\[
 \mathrm{can},\ \varphi_{\mathrm{cyc}}:
 \TCm(A;\Z_p)\rightrightarrows
 \TP(A;\Z_p):=(E_A^{t\T})^\wedge_p.
\]
The first comes from the circle norm sequence; the second
uses the cyclotomic structure. For commutative $A$, both are
maps of commutative ring spectra.

Their homotopy equalizer is completed topological cyclic homology.
More precisely, if $\mathrm{TC}(A;\Z_p)=\mathrm{TC}(A)^\wedge_p$
denotes the derived completion of integral $\mathrm{TC}$, then
\[
 \mathrm{TC}(A;\Z_p)\longrightarrow\TCm(A;\Z_p)
 \xrightarrow{\ \mathrm{can}-\varphi_{\mathrm{cyc}}\ }
 \TP(A;\Z_p)
\]
is a fiber sequence of spectra.
To see this directly, the integral formula
\cite[Proposition II.1.9(i)]{NS} is
\[
 \mathrm{TC}(A)\longrightarrow E_A^{h\T}
 \xrightarrow{(\mathrm{can}_\ell-\varphi_\ell^{h\T})_\ell}
 \prod_{\ell\ \mathrm{prime}}Q_\ell^{h\T},
\]
where $\mathrm{can}_\ell$ is induced by the finite-group
fixed-point-to-Tate comparison.
The second map is written with the sign opposite
to that of \cite{NS}, to agree with $\mathrm{can}-\varphi_{\mathrm{cyc}}$; the fiber is the same.
The Tate comparison identifies each target with
$(E_A^{t\T})^\wedge_\ell$.
Derived $p$-completion preserves this fiber and product.
For $\ell\ne p$, multiplication by $p$ is invertible on an
$\ell$-complete spectrum, so only the $p$-factor remains.
Under this identification, the two maps are the completed
circle comparison and the map induced by $\varphi_p$.
This is the completed formula; the uncompleted $p$-typical
convention involving $C_{p^\infty}$ is distinct
\cite[Proposition II.1.9(ii) and Theorem II.4.10]{NS}.

The local Fontaine comparison starts with the cyclic coefficient,
its multiplicative structure, and these two comparison maps.
Taking their homotopy equalizer is a further operation.
The combinatorial presentation, its spectral cyclic coefficient,
and the invariants extracted from that coefficient have distinct
roles throughout this passage.

\section{The action of the positive integers on genuine spectra}\label{app:genuine}
\numberwithin{equation}{section}
\numberwithin{theorem}{section}

We make precise the action of $\N$ on $\cC$ and prove
Proposition~\ref{prop:susp}. We use the orthogonal $\T$-spectra and the geometric fixed point functors of
\cite[Sections II.2 and II.3]{NS}, for the complete $\T$-universe
$\mathcal U=\bigoplus_{k\in\Z,\,i\geq1}\mathbb C_{k,i}$ and the isomorphisms
$\mathcal U^{C_r}\simeq\mathcal U$ of \cite[Section II.3]{NS}, which are
compatible with the products of the integers $r$. For an orthogonal $\T$-spectrum $X$, the $n$-th space of
$\Phi_rX$ is
\begin{equation}\label{eq:Phi}
 \operatorname*{hocolim}_{V}X(\R^n\oplus V)^{C_r},
\end{equation}
where $V$ runs over the partially ordered set of the finite-dimensional
$\T$-subrepresentations of $\mathcal U$ with $V^{C_r}=0$, and $\T$ acts through
$\T\simeq\T/C_r$. The direct sum of representations defines natural transformations
\begin{equation}\label{eq:mu}
 \Phi_s\Phi_r\longrightarrow\Phi_{rs},
\end{equation}
which are $\F$-equivalences \cite[Proposition II.2.12 and Section II.3]{NS}. The functor $\Phi_1$ is canonically isomorphic to the identity, and we
identify them.

\begin{lemma}\label{lem:mu}
The transformations \eqref{eq:mu} are isomorphisms of orthogonal
$\T$-spectra, and they are strictly unital and associative.
\end{lemma}

\begin{proof}
For $r\geq1$ let $P_r$ be the partially ordered set of the finite-dimensional
$\T$-subrepresentations $V$ of $\mathcal U$ with $V^{C_r}=0$, over which the
homotopy colimit \eqref{eq:Phi} is taken. A subrepresentation is the sum of
its isotypic parts, so that $V$ belongs to $P_r$ if and only if it is contained
in the sum of the $\mathbb C_{k,i}$ with $r\nmid k$, which is the orthogonal
complement of $\mathcal U^{C_r}$. Let $s_r:\mathcal U\to\mathcal U^{C_r}$ be the
inverse of the isomorphism $\mathcal U^{C_r}\simeq\mathcal U$: it sends
$\mathbb C_{k,i}$ identically to $\mathbb C_{rk,i}$, and $s_rs_s=s_{rs}$.

The $n$-th space of $\Phi_s\Phi_rX$ is the homotopy colimit, over $W\in P_s$,
of the $C_s$-fixed points of $(\Phi_rX)(\R^n\oplus W)$. Evaluation at a
representation commutes with homotopy colimits, and so do fixed points
\cite[Appendix C]{NS}; the iterated homotopy colimit is the realization of a
bisimplicial space, which is the realization of its diagonal. Since $\T$ acts
on $\Phi_rX$ through $\T\simeq\T/C_r$, the representation $W$ becomes
$s_r(W)$, and we obtain a natural homeomorphism
\[
 (\Phi_s\Phi_rX)_n\cong
 \operatorname*{hocolim}_{(W,V)\in P_s\times P_r}
 X(\R^n\oplus s_r(W)\oplus V)^{C_{rs}} .
\]
Consider the map
\[
 \sigma_{r,s}:P_s\times P_r\longrightarrow P_{rs},\qquad
 (W,V)\longmapsto s_r(W)+V .
\]
The sum is orthogonal, since $s_r(W)$ is contained in $\mathcal U^{C_r}$. The
weights of $s_r(W)$ are the integers $rk$ with $s\nmid k$, and those of $V$ are
not divisible by $r$; none is divisible by $rs$, so that $s_r(W)+V$ belongs to
$P_{rs}$. The map $\sigma_{r,s}$ is an isomorphism of partially ordered sets:
its inverse sends $Y$ to the pair formed by $s_r^{-1}(Y^{C_r})$ and the
orthogonal complement of $Y^{C_r}$ in $Y$. The transformation \eqref{eq:mu} is
the map of homotopy colimits induced by $\sigma_{r,s}$, and it is therefore an
isomorphism.

For three integers $r$, $s$, $t$, the same identifications present the $n$-th
space of $\Phi_t\Phi_s\Phi_rX$ as a homotopy colimit over
$P_t\times P_s\times P_r$, and the two composites
$\Phi_t\Phi_s\Phi_r\to\Phi_{rst}$ are induced by the maps
\[
 (Z,W,V)\longmapsto s_{rs}(Z)+\bigl(s_r(W)+V\bigr),\qquad
 (Z,W,V)\longmapsto s_r\bigl(s_s(Z)+W\bigr)+V ,
\]
which are equal because $s_r$ is linear and $s_rs_s=s_{rs}$. Finally $P_1$ is
reduced to $V=0$, and with the identification of $\Phi_1$ with the identity
one has $\sigma_{1,s}(W,0)=W$ and $\sigma_{r,1}(0,V)=V$, so that \eqref{eq:mu}
is the identity when $r=1$ or $s=1$. The identifications used are given on
representatives by evident formulas; they commute with the actions of the
orthogonal groups and of $\T$ and with the structure maps, and they do not
depend on the order in which they are made.
\end{proof}

The functors $\Phi_r$ preserve $\F$-equivalences
\cite[Proposition II.2.12 and Section II.3]{NS}.

\emph{The action on $\cC$.} Let $\cE$ be the following category over $B\N$. Its
objects are the orthogonal $\T$-spectra, and its arrows $X\to X'$ over $r$ are the
maps $X'\to\Phi_rX$, composed by means of \eqref{eq:mu}. By Lemma~\ref{lem:mu} the category $\cE$ is itself a cocartesian fibration over
$B\N$. We do not use this, and we replace $\cE$ by the free
cocartesian fibration $\cE^+$, for which the verifications below are direct. The objects of
$\cE^+$ are the pairs $(X,f)$ with $f\in\N$, and its arrows $(X,f)\to(X',f')$ over
$h$ are the arrows $X\to X'$ of $\cE$ over an integer $g$ such that $hf=f'g$.
Then $\cE^+\to B\N$ is a cocartesian fibration, in which $h\in\N$ acts on the fiber
by $h_!(X,f)=(X,hf)$.

The fiber $\cE_1$ of $\cE$ is the opposite of the category of orthogonal
$\T$-spectra. It is contained in the fiber $\cE^+_1$ of $\cE^+$ by
$X\mapsto(X,1)$, and this inclusion has the left adjoint
\[
 \lambda(X,f)=\Phi_fX,
\]
since the arrows $(X,f)\to(X',1)$ in the fiber are the maps $X'\to\Phi_fX$. Let $\mathcal V$ be the class of the arrows of $\cE^+_1$ which $\lambda$ sends to
$\F$-equivalences. The unit $(X,f)\to(\Phi_fX,1)$ belongs to $\mathcal V$ and
$\lambda(X,1)=X$. The localization of $\cE^+_1$ at $\mathcal V$ is thus the localization of
$\cE_1$ at the $\F$-equivalences, which is $\cC^{\op}$.

The functors $h_!$ preserve $\mathcal V$. Indeed, let $v:(X,f)\to(X',f')$ be an arrow of
$\cE^+_1$. In the commutative square
\[
 \begin{array}{ccc}
 \Phi_{hf}X&\longleftarrow&\Phi_{hf'}X'\\[2pt]
 \uparrow&&\uparrow\\[2pt]
 \Phi_h\Phi_fX&\longleftarrow&\Phi_h\Phi_{f'}X'
 \end{array}
\]
the horizontal maps represent $\lambda(h_!v)$ and $\Phi_h(\lambda(v))$, and the
vertical maps are the $\F$-equivalences \eqref{eq:mu}. If $\lambda(v)$ is an
$\F$-equivalence then so is $\Phi_h(\lambda(v))$, and hence $\lambda(h_!v)$.

\begin{lemma}\label{lem:saturated}
The class $\mathcal V$ is a saturated marking of $\cE^+$ in the sense of
\cite[Section 1.1.2]{Hinich}: there is a functor defined on $\cE^+$ which
sends to isomorphisms the arrows of $\mathcal V$ and no others.
\end{lemma}

\begin{proof}
Let $\mathscr H$ be the following category over $B\N$. Its objects are the
orthogonal $\T$-spectra, and its arrows $X\to X'$ over $r$ are the maps
$X'\to\Phi_rX$ in the homotopy category of $\cC$, composed by means of
\eqref{eq:mu}. This is a category: the functors $\Phi_r$ preserve
$\F$-equivalences and thus act on the homotopy category of $\cC$, and the
transformations \eqref{eq:mu} are strictly unital and associative. An arrow of
$\mathscr H$ over $r\neq1$ is not an isomorphism, since $r$ is not invertible
in $\N$.

We define a functor $G:\cE^+\to\mathscr H$ over $B\N$ by $G(X,f)=\Phi_fX$. Let
$v:(X,f)\to(X',f')$ be an arrow over $h$, given by a map $u:X'\to\Phi_gX$ with
$hf=f'g$. In the diagram
\[
 \Phi_{f'}X'\xrightarrow{\ \Phi_{f'}(u)\ }\Phi_{f'}\Phi_gX
 \longrightarrow\Phi_{hf}X\longleftarrow\Phi_h\Phi_fX ,
\]
whose last two maps are given by \eqref{eq:mu}, the last map is an
$\F$-equivalence and hence an isomorphism in the homotopy category of $\cC$.
We let $G(v)$ be the composite of the first two maps with its inverse: it is a
map $\Phi_{f'}X'\to\Phi_h\Phi_fX$, that is, an arrow $G(X,f)\to G(X',f')$ over
$h$. Since \eqref{eq:mu} is strictly unital, $G$ preserves identities. Let
$v':(X',f')\to(X'',f'')$ be an arrow over $h'$, given by $u':X''\to\Phi_{g'}X'$
with $h'f'=f''g'$. The arrows $G(v'v)$ and $G(v')G(v)$ are maps
$\Phi_{f''}X''\to\Phi_{h'h}\Phi_fX$, and since
$\Phi_{h'h}\Phi_fX\to\Phi_{h'hf}X$ is an isomorphism it suffices to compare
them after composition with it. By the naturality and the associativity of
\eqref{eq:mu}, both composites are equal to
\[
 \Phi_{f''}X''\xrightarrow{\ \Phi_{f''}(u')\ }\Phi_{f''}\Phi_{g'}X'
 \xrightarrow{\ \Phi_{f''}\Phi_{g'}(u)\ }\Phi_{f''}\Phi_{g'}\Phi_gX
 \longrightarrow\Phi_{f''g'g}X ,
\]
where $f''g'g=h'hf$. Thus $G$ is a functor.

An arrow of $\cE^+$ over $h\neq1$ is sent by $G$ to an arrow over $h$, which is
not an isomorphism. Let $v$ be an arrow of the fiber $\cE^+_1$, so that
$f=f'g$. Then $G(v)$ is the class of the composite
$\Phi_{f'}X'\to\Phi_{f'}\Phi_gX\to\Phi_fX$, which is the map $\lambda(v)$. It is
an isomorphism of $\mathscr H$ if and only if $\lambda(v)$ is an isomorphism in
the homotopy category of $\cC$, that is, if and only if $\lambda(v)$ is an
$\F$-equivalence: the $\F$-equivalences are the maps which induce
isomorphisms on the homotopy groups of the geometric fixed points
$\Phi^{C_a}$ for all $a\geq1$ \cite[Section II.2]{NS}, and these groups are
functors on the homotopy category of $\cC$. Hence $G$ sends to isomorphisms
exactly the arrows of $\mathcal V$.
\end{proof}

We mark in $B\N$ the identity only. The class $\mathcal V$ contains the isomorphisms of
$\cE^+_1$, which are the cocartesian arrows over the identity; it is preserved by
the functors $h_!$, and it is saturated by
Lemma~\ref{lem:saturated}. Thus $(\cE^+,\mathcal V)\to B\N$ is a
marked cocartesian fibration in the sense of \cite[Definition 2.1.1]{Hinich}, and
by \cite[Proposition 2.1.4]{Hinich} the localization of $\cE^+$ at $\mathcal V$ is a
cocartesian fibration over $B\N$, whose fiber is the localization $\cC^{\op}$ of
the fiber. The integer $h$ acts on it by
$\lambda h_!(X,1)=\Phi_hX$. We define the action of $\N$ on $\cC$ by this
cocartesian fibration $\cC^{\op}_{\N}$. The definition of $\Cycgen$ in \cite[Section II.3]{NS} uses the action obtained
by inverting the $\F$-equivalences from the functors $\Phi_r$ and the
transformations \eqref{eq:mu}; we take the cocartesian fibration
$\cC^{\op}_{\N}$ as the precise form of this action. The action so defined is given on the generators by the functors $\Phi^{C_p}$,
with the commutation equivalences induced by \eqref{eq:mu}, as in the description
before \cite[Definition II.3.3]{NS}. Proposition II.3.4 of \cite{NS} uses the action
one prime at a time. The proof of \cite[Theorem II.6.9]{NS} treats the functors
$\Phi^{C_p}$ as commuting endofunctors, that is, as an action of $\N$ \cite[Section II.5]{NS}, and uses beyond this properties of these functors, of their
right adjoints, and of their composites
\cite[Lemma II.5.12, Theorem II.5.13, and Lemma II.6.8]{NS}. Both results therefore apply to it.
Another construction of an action of $\N$ by geometric fixed points, with spectral
Mackey functors, is given in \cite{BG}.\vspace{.05in}

\emph{Proof of Proposition~\ref{prop:susp}.} We perform the same construction
with $\T$-spaces and the functors $r_*$, for which $s_*r_*=(rs)_*$: we obtain a
category $\cE_{\cS}$ over $B\N$, the free cocartesian fibration
$\cE^+_{\cS}$, its class $\mathcal V$, and the localization
$\cS^{\op}_{\N}$. Let $Y$ be a $\T$-space. For a representation $V$ with
$V^{C_r}=0$ one has
\[
 (Y_+\wedge S^{\R^n\oplus V})^{C_r}=(Y^{C_r})_+\wedge S^n .
\]
The diagram \eqref{eq:Phi} for $X=\Sus Y$ is thus constant, on a partially ordered
set with least element $V=0$. The inclusion of the term $V=0$ is a natural map
\begin{equation}\label{eq:eta}
 \Sus(r_*Y)\longrightarrow\Phi_r\Sus Y,
\end{equation}
which is an $\F$-equivalence. The maps \eqref{eq:eta} are strictly compatible with
\eqref{eq:mu}, because the sum of the representations $0$ and $0$ is $0$. Hence an
arrow $Y\to Z$ over $r$, that is, a map $Z\to r_*Y$, gives by composition with
\eqref{eq:eta} a map $\Sus Z\to\Phi_r\Sus Y$, and this defines a functor over
$B\N$ to $\cE$ and, by $(Y,f)\mapsto(\Sus Y,f)$, a functor to $\cE^+$. The latter
commutes with the functors $h_!$. It preserves the classes $\mathcal V$, because
\eqref{eq:eta} is an $\F$-equivalence and $\Sus$ preserves $\F$-equivalences. We
obtain on the localizations the functor $\Sus:\cS^{\op}_{\N}\to\cC^{\op}_{\N}$,
which preserves cocartesian arrows. Finally, the map from $E\F$ to a point is an
$\F$-equivalence, and thus $\Sus E\F\simeq\Sph$. \qed

\subsection*{Methodology}
The LLMs Claude  and ChatGPT were used in the preparation
of this paper, in the following ways.

\emph{Part~I.} They were used for the search and verification of references,
for the drafting and linguistic revision of parts of the text, and for the
verification of some of the proofs. 

\emph{Part~II.} The question whether derived sections over $\Pi$ give $\TC(A)$
was raised by the authors. The proof of the description of
$\SRF$ by orbits (Lemma~\ref{lem:orbits}), was found  by Claude.  Further sessions of Claude supplied arguments,
including those in Appendix~\ref{app:genuine}, Lemmas~\ref{lem:full}
and~\ref{lem:kappa}, and the proof of Theorem~\ref{thm:SRF}. 

The assembled paper was proofread by sessions of
Claude and ChatGPT working independently.

\end{document}